\documentclass[12pt]{amsart}

\usepackage[T1]{fontenc}
\usepackage[utf8]{inputenc}
\usepackage{lmodern}
\usepackage[final]{microtype}

\usepackage{amssymb,amsmath,amsthm}
\usepackage{tikz}
\usepackage{float}
\usepackage[hidelinks]{hyperref}
\hypersetup{pdftitle={Maximal operators over convex bases in the plane},
            pdfauthor={Alexey Solyanik}}

\theoremstyle{plain}
\newtheorem{theorem}{Theorem}
\newtheorem{lemma}{Lemma}
\newtheorem{corollary}{Corollary}
\theoremstyle{definition}
\newtheorem*{definition}{Definition}
\theoremstyle{plain}
\newtheorem*{theoremHS}{Theorem (Hagelstein--Stokolos)}

\numberwithin{equation}{section}

\newcommand{\R}{\mathbb R}
\newcommand{\Z}{\mathbb Z}
\newcommand{\ind}{\chi}
\newcommand{\PP}{\mathcal P}

\newcommand{\dd}{\,d}
\newcommand{\ms}{M_{\mathrm{str}}}
\newcommand{\ep}{\varepsilon}

\begin{document}

\title[Maximal operators over convex bases in the plane]{Maximal
operators over convex bases in the plane}

\author{Alexey Solyanik}
\address{Odesa Polytechnic National University, Odesa, Ukraine}
\email{solyanik@op.edu.ua}

\dedicatory{To my friends Paul Hagelstein and Alexander Stokolos,
as a Christmas present.}

\date{December 17, 2026}

\begin{abstract}
We study maximal operators associated with homothecy invariant bases of
convex sets in the plane.

We give a proof of the theorem of Hagelstein and Stokolos independent
of the work of Bateman. For bases of infinite rank we give a deterministic
construction of sets of Kakeya type, in which every slope is chosen by
an explicit rule.

For every basis of rank at most $m$ we prove a weak type $L(\log L)^{m+1}$
estimate, with a constant depending only on $m$. The exponent $m+1$ is
best possible for every $m$. For characteristic functions and certain
families of rectangles this exponent was already suggested by Str\"omberg
in 1977.

For the maximal operator over all rectangles with a side of slope
$2^{-j}$, $j\geq0$, we obtain the sharp weak type $L(\log L)^2$ estimate.
A covering argument and mixed differences give a geometric proof of the
theorem of Nagel, Stein and Wainger without the Fourier transform.
This answers both questions in Problem~3 of Hagelstein. The $L^p$ norm is of order $(p-1)^{-3}$
as $p\downarrow1$.

We also study the halo conjecture of de Guzm\'an. For every basis of rank
at most $m$ we obtain the estimate predicted by the conjecture with an
additional factor of $(\log\log\log u)^{m+2}$ for large $u$. We prove the
conjecture for several classes of bases of arbitrary finite rank.

If a basis contains sets of arbitrarily large eccentricity, its halo
function is at least $u(1+\log u)$ for every $u>1$, and the norm of its
maximal operator on $L^p$ is at least $(p/(p-1))^2$, $1<p<\infty$.
For parallelograms with vertical sides, all thicknesses and infinitely many
slopes, the smallest possible order of the halo function is
$u\log u\log\log u$.

For parallelograms of slopes $0$ and $2^{-j}$, $j\in\Gamma$, we count
pairs of integers whose difference belongs to $\Gamma$, taking account
of how often each difference occurs. For
$\Gamma=\{10^i+10^j:1\le i<j\}$ the halo function is of order
$u(\log u)^2/\log\log u$.

The rank alone does not determine the sharp exponent. For every integer
$m\geq1$ and every $m<\alpha\leq m+1$ we construct a basis of rank $m$
whose halo function is of order $u(\log u)^\alpha$ and for which the
halo conjecture holds.

Finally, for every $\alpha>1$ we construct a set of directions such that
the basis of all rectangles with a side in one of these directions
differentiates $L(\log L)^\alpha$, but fails to differentiate
$L(\log L)^\beta$ for every $\beta<\alpha$.
\end{abstract}

\maketitle

\section{Introduction}

Let $\mathcal B$ be a collection of convex sets of positive finite
measure in the plane which is invariant under translations and
dilations, and let
\begin{equation}\label{eq:MB}
  M_{\mathcal B}f(x)=\sup_{x\in K\in\mathcal B}\frac1{|K|}\int_K|f|
\end{equation}
be its maximal operator. The basis differentiates the integral of $f$ if,
for almost every $x$, the averages of $f$ over the sets of the basis which
contain $x$ tend to $f(x)$ as the diameters of these sets tend to zero. If
this is so for the characteristic functions of all measurable sets, the
basis is called a density basis.

\medskip
Hagelstein and Stokolos proved the following remarkable theorem.

\begin{theoremHS}[\cite{HS}]
Either $M_{\mathcal B}$ is bounded on $L^p(\mathbb R^2)$ for every
$1<p\le\infty$, or it is unbounded on $L^p(\mathbb R^2)$ for every
$1\le p<\infty$. In particular, a homothecy invariant density basis of
convex sets in the plane differentiates $L^p(\mathbb R^2)$ for every
$1<p\le\infty$.
\end{theoremHS}

Their proof begins with a reduction. A convex set in the plane lies in a
rectangle of comparable area, and a smaller copy of this rectangle lies
in the set. In the same way the rectangle can be replaced by a parallelogram
with two vertical sides. Since both bases are invariant under translations
and dilations, these inclusions give pointwise comparison of the two
maximal operators.

The basis is invariant under translations and dilations. So we may put
the lower left vertex of a parallelogram at the origin and give it
horizontal length one. Two numbers remain: the slope $\theta$ of its
lower side and the length $w$ of its vertical side. We consider the
slopes $0\le\theta<1$; the other directions are treated in the same way.
The number $1/w$ is, up to a bounded factor, the eccentricity of the
rectangle we started from, the ratio of its long side to its short one.

\begin{figure}[ht]
\centering
\begin{tikzpicture}[x=9.55cm,y=9.55cm,line cap=butt,line join=round]
  \draw[->,line width=0.4pt] (-0.1,0)--(1.25,0) node[below] {$x$};
  \draw[->,line width=0.4pt] (0,-0.08)--(0,0.66) node[left] {$y$};
  \node[below left] at (0,0) {$0$};
  \draw[line width=0.9pt] (0,0)--(1,0.25)--(1,0.5)--(0,0.25)--cycle;
  \draw[densely dotted] (1,0)--(1,0.25);
  \draw[line width=0.4pt] (1,0)--(1,-0.015);
  \node[below] at (1,-0.015) {$1$};
  \node[left] at (0,0.25) {$2^{-k}$};
  \node[right] at (1,0.25) {$j2^{-k}$};
  \node[right] at (1,0.5) {$(j+1)2^{-k}$};
  \begin{scope}[shift={(0.1333,0.0433)},rotate=24.228,scale=0.16667]
    \filldraw[fill=black!12,line width=0.6pt,rounded corners=6pt]
      (0,0.2)--(0.9,0.02)--(2.6,0)--(4.2,0.07)--(5,0.27)--(4.2,0.43)
      --(2.4,0.46)--(0.8,0.4)--cycle;
    \node at (2.5,0.23) {$K$};
  \end{scope}
  \node at (0.2,0.215) {$P$};
\end{tikzpicture}
\caption{After a translation and a dilation the convex set $K$ lies in the
dyadic parallelogram $P$ with the vertices $(0,0)$, $(0,2^{-k})$,
$(1,j2^{-k})$ and $(1,(j+1)2^{-k})$. Here $k=2$ and $j=1$.}
\label{fig:convex}
\end{figure}
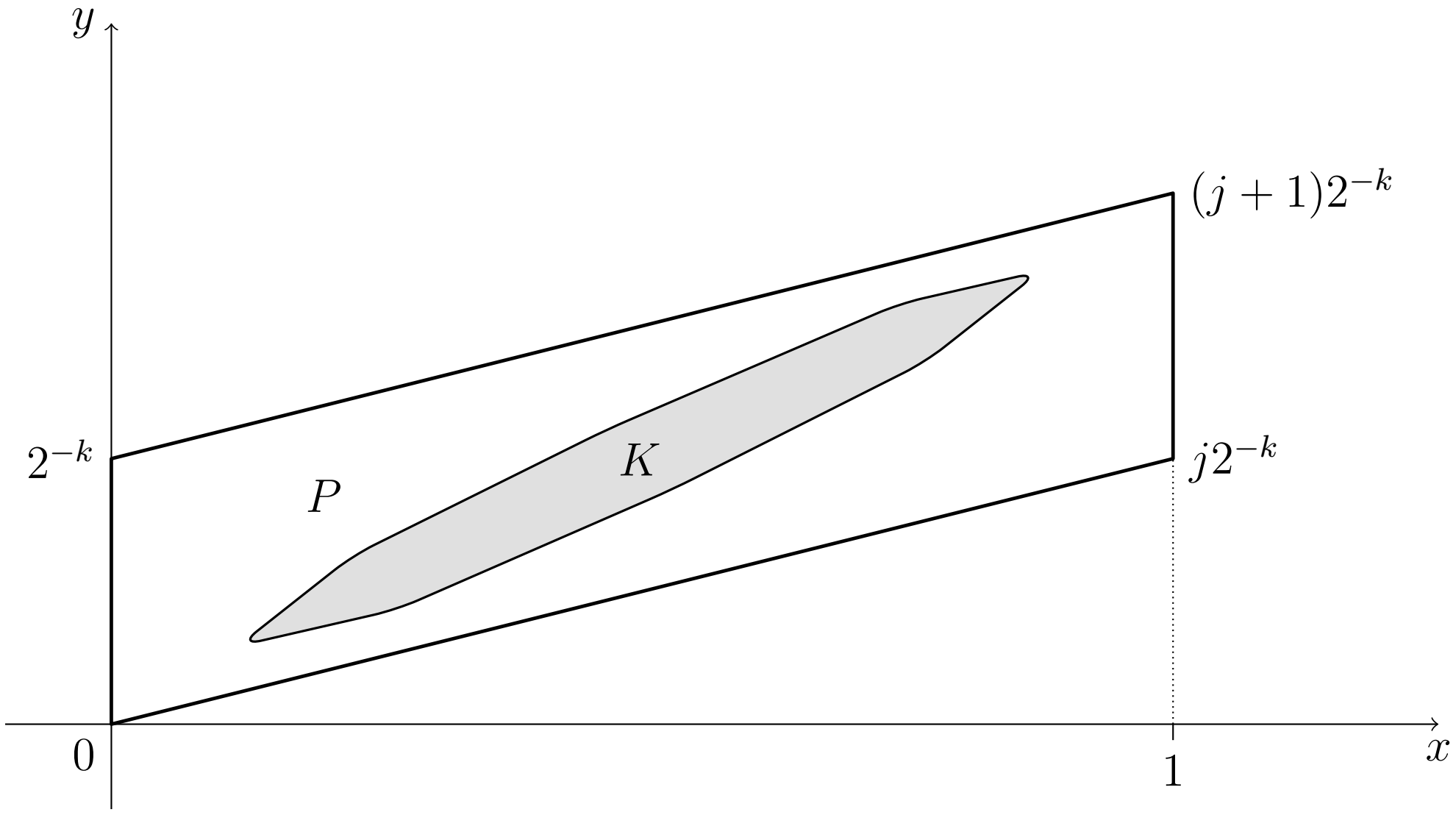

Neither of the two numbers has to be exact. If we round $w$ up to the
nearest power of two, the area changes by a factor of at most two. If the
vertical side is $2^{-k}$, a change of slope by at most $2^{-k}$ moves the
right side of the parallelogram by at most its own length. The old
parallelogram therefore lies in a translate of the new one with its
vertical side doubled. Hence it is enough to take $w=2^{-k}$ and $\theta=j2^{-k}$ with
integers $k\ge0$ and $0\le j<2^k$. These are the dyadic parallelograms
(Figure~\ref{fig:convex}). This step is also~standard.

\medskip
\looseness=1
So far we have spoken of one convex set. A basis contains many of them, of
different shapes, and each is replaced by its own dyadic parallelogram.
If there are finitely many shapes, we get finitely many parallelograms.
Then $M_{\mathcal B}$ is at most a constant times the Hardy--Littlewood
maximal operator, which is of weak type $(1,1)$ \cite[Chapter~II]{G}, and
there is nothing to prove. In general we get an infinite collection of
dyadic parallelograms, and nothing is known about it in advance. Together
with all their translates and dilates these parallelograms form a new
basis, and its maximal operator differs from $M_{\mathcal B}$ by bounded
factors only. From now on this is the basis~we~study.

\pagebreak
Thus we have come to a basis of dyadic parallelograms. Each of them is
given by two integers, $k$ and $j$. The number $k$ corresponds to the
thickness $2^{-k}$, and the number $j$ to the slope $j2^{-k}$. One
vertical side lies on the $y$-axis. It is the segment
from $0$ to $2^{-k}$, and it does not depend on $j$. The other lies on
the line $x=1$; it is the segment from $j2^{-k}$ to $(j+1)2^{-k}$, that
is, a dyadic interval of length $2^{-k}$. When $j$ runs from $0$ to
$2^k-1$, these intervals follow one another and cover the segment from
$0$ to $1$ on the line $x=1$. So a dyadic parallelogram of thickness
$2^{-k}$ and a dyadic interval of length $2^{-k}$ are the same thing.

We now construct the tree of this basis. First we draw a graph in the
plane. Draw vertical lines and number them from left to right,
$k=0,1,2,\dots$ The line with the number $k$ corresponds to the thickness
$2^{-k}$. On it we put $2^k$ points, the vertices of the graph, one for
each dyadic parallelogram of this thickness, from bottom to top in the
order of increasing slope. On the line $k=0$ there is only one vertex,
the root. We join each vertex to two vertices of the next line, those
which correspond to the lower and to the upper half of the right side of
its parallelogram. The result is the complete binary tree. It starts at
the root and grows to the right. This is the tree of all dyadic
parallelograms. The correspondence is one-to-one: to every dyadic
parallelogram there corresponds exactly one vertex, and to every vertex
exactly one parallelogram.

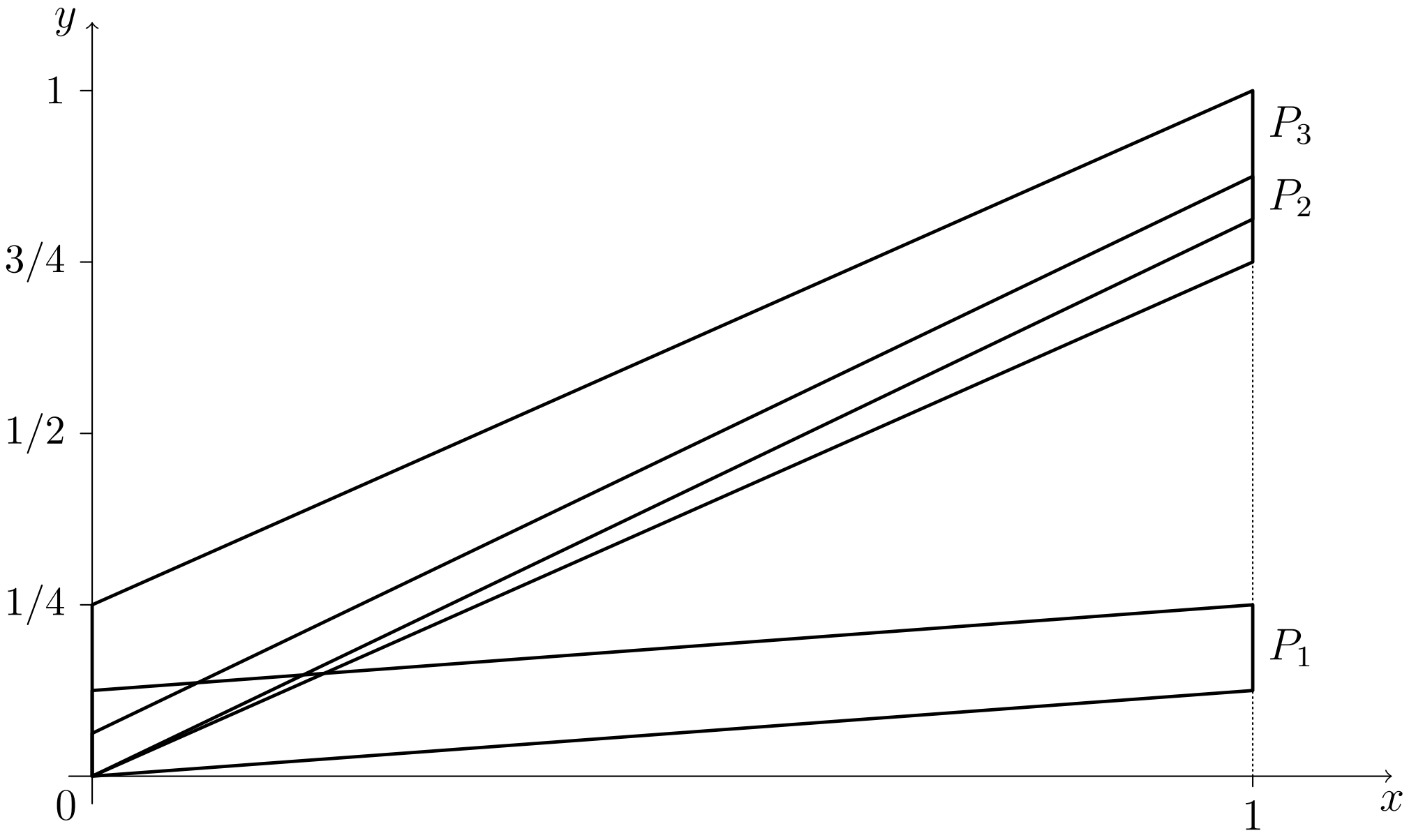
\begin{figure}[!ht]
\centering
\begin{tikzpicture}[x=11cm,y=6.5cm,line cap=round,line join=round]
  \draw[->,line width=0.4pt] (-0.02,0)--(1.12,0) node[below] {$x$};
  \draw[->,line width=0.4pt] (0,-0.04)--(0,1.1) node[left] {$y$};
  \draw[densely dotted,line width=0.4pt] (1,0)--(1,1);
  \draw[line width=0.4pt] (1,0)--(1,-0.015);
  \node[below] at (1,-0.015) {$1$};
  \node[below left] at (0,0) {$0$};
  \foreach \y/\t in {0.25/{1/4},0.5/{1/2},0.75/{3/4},1/1} {
    \draw[line width=0.4pt] (0,\y)--(-0.01,\y);
    \node[left] at (-0.01,\y) {\small $\t$};
  }
  \draw[line width=0.9pt] (0,0)--(1,0.125)--(1,0.25)--(0,0.125)--cycle;
  \draw[line width=0.9pt] (0,0)--(1,0.75)--(1,1)--(0,0.25)--cycle;
  \draw[line width=0.9pt] (0,0)--(1,0.8125)--(1,0.875)--(0,0.0625)--cycle;
  \node[right] at (1,0.1875) {$P_1$};
  \node[right] at (1,0.84375) {$P_2$};
  \node[right] at (1,0.95) {$P_3$};
\end{tikzpicture}
\caption{Three dyadic parallelograms: $P_1$ with $k=3$, $j=1$, $P_2$ with
$k=4$, $j=13$, and $P_3$ with $k=2$, $j=3$. The scales on the two axes are
different.}
\label{fig:three}
\end{figure}

\begin{figure}[!ht]
\centering
\begin{tikzpicture}[x=2.6cm,y=5.6cm,line cap=round,line join=round]
  \draw[->,line width=0.4pt] (0,0)--(4.4,0) node[below] {$k$};
  \draw[line width=0.4pt] (0,0)--(0,1);
  \foreach \k in {1,2,3,4} \draw[densely dotted,line width=0.4pt] (\k,0)--(\k,1);
  \foreach \k in {0,1,2,3,4} {
    \draw[line width=0.4pt] (\k,0)--(\k,-0.015);
    \node[below] at (\k,-0.015) {$\k$};
  }
  \foreach \y/\t in {0/0,0.25/{1/4},0.5/{1/2},0.75/{3/4},1/1} {
    \draw[line width=0.4pt] (0,\y)--(-0.04,\y);
    \node[left] at (-0.04,\y) {\small $\t$};
  }
  \node[below] at (2,-0.11) {thickness $2^{-k}$};
  \foreach \k/\n in {0/0,1/1,2/3,3/7}
    \foreach \j in {0,...,\n} {
      \pgfmathsetmacro{\yo}{(\j+0.5)/2^\k}
      \pgfmathsetmacro{\ya}{(2*\j+0.5)/2^(\k+1)}
      \pgfmathsetmacro{\yb}{(2*\j+1.5)/2^(\k+1)}
      \draw[line width=0.4pt] (\k,\yo)--(\k+1,\ya);
      \draw[line width=0.4pt] (\k,\yo)--(\k+1,\yb);
    }
  \foreach \k/\n in {0/0,1/1,2/3,3/7,4/15}
    \foreach \j in {0,...,\n}
      \fill (\k,{(\j+0.5)/2^\k}) circle (0.8pt);
  \draw[line width=1.3pt] (0,0.5)--(1,0.25)--(2,0.125)--(3,0.1875);
  \draw[line width=1.3pt] (0,0.5)--(1,0.75)--(2,0.875)--(3,0.8125)--(4,0.84375);
  \node[above=3pt,fill=white,inner sep=1pt] at (3,0.1875) {$P_1$};
  \node[above=3pt,fill=white,inner sep=1pt] at (2,0.875) {$P_3$};
  \fill (3,0.1875) circle (2.6pt);
  \fill (2,0.875) circle (2.6pt);
  \fill (4,0.84375) circle (2.6pt) node[right=3pt] {$P_2$};
\end{tikzpicture}
\caption{The vertices corresponding to the parallelograms in
Figure~\ref{fig:three} and the paths from the root to these vertices.
We draw each vertex at the midpoint of the corresponding dyadic interval.
The lower endpoint of the interval gives the slope. The line numbered
$k$ corresponds to the thickness $2^{-k}$.}
\label{fig:cross}
\end{figure}
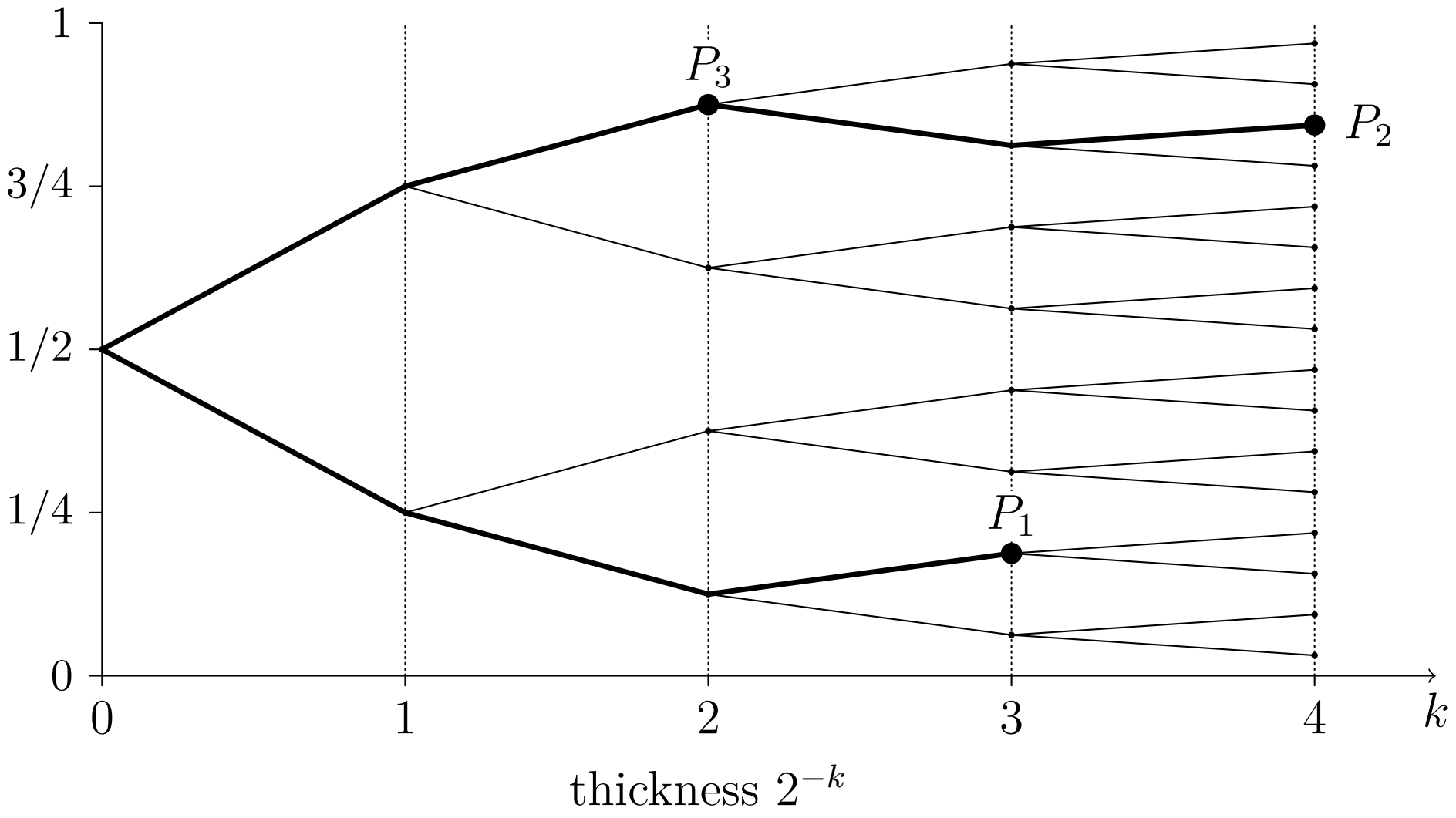

Our basis contains, in general, only some of them. We mark the vertices
which correspond to the parallelograms of the basis, and from the root we
draw the path along the edges to each marked vertex
(Figures~\ref{fig:three} and~\ref{fig:cross}).

Other marked vertices may also lie on this path, as $P_3$ lies on the path
to $P_2$. Note that in Figure~\ref{fig:three} the parallelogram $P_2$ lies
inside $P_3$. This is always so: one of two dyadic parallelograms lies in
the other if and only if their vertices lie on one path from the root.

The vertices and the edges of all these paths form the tree of
the basis. This description of a basis is due to Gauvan \cite{Ga}.
We shall use this description in the whole paper: for us a basis of convex
sets in the plane is a set of vertices of the binary tree.

We now come to the definition of the \emph{rank of a basis}. The rank
shows how the tree of the basis branches. Hagelstein and Stokolos
\cite{HS} call it the \emph{splitting number} of the tree. Throughout
these examples the rank refers to the dyadic representation shown in
the figure.

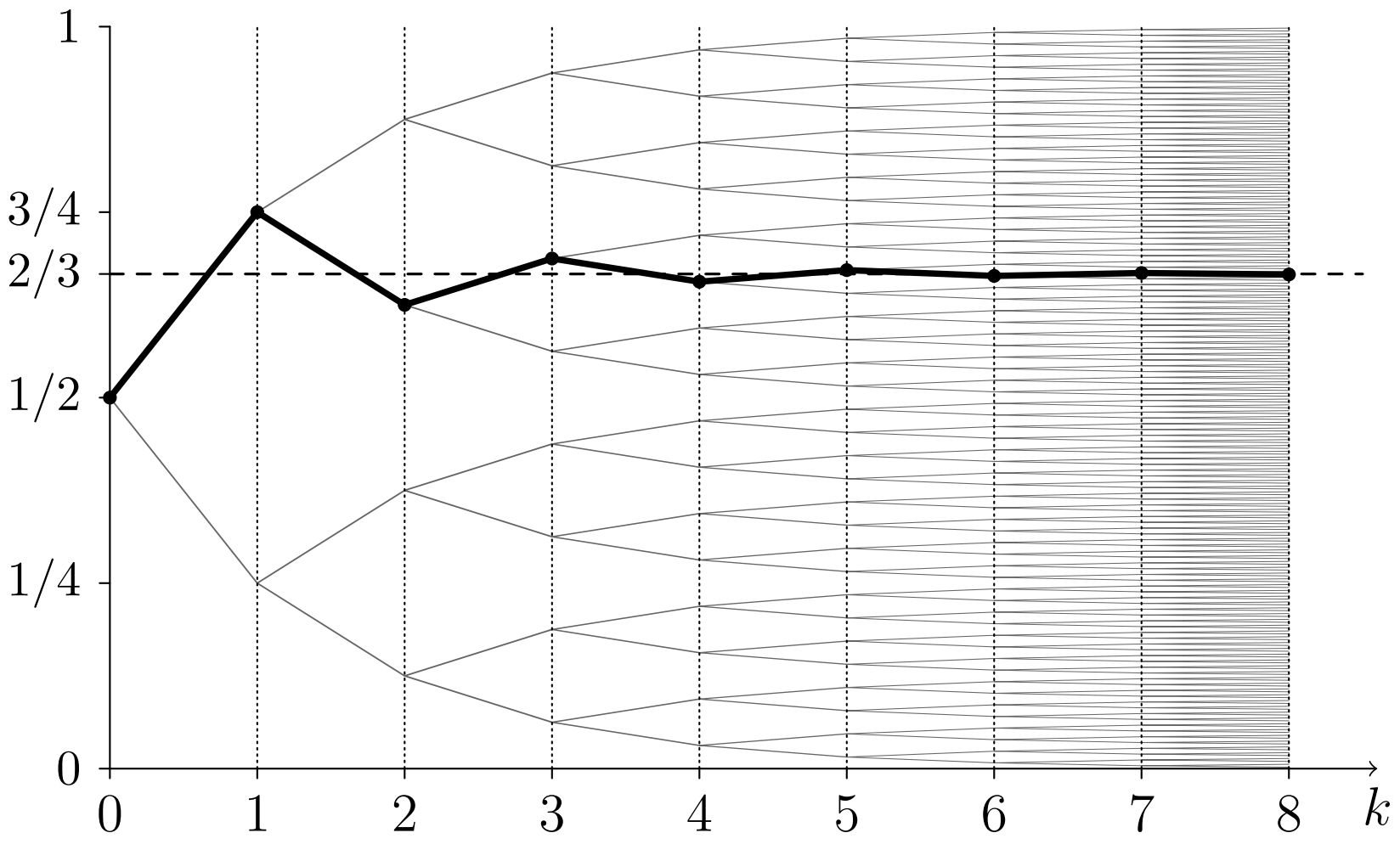
\begin{figure}[H]
\centering
\begin{tikzpicture}[scale=0.85,x=1.35cm,y=6.8cm,line cap=round,line join=round]
  \foreach \k/\n/\w in {0/0/0.35,1/1/0.35,2/3/0.35,3/7/0.3,4/15/0.25,5/31/0.2,6/63/0.15,7/127/0.12}
    \foreach \j in {0,...,\n} {
      \pgfmathsetmacro{\yo}{(\j+0.5)/2^\k}
      \pgfmathsetmacro{\ya}{(\j+0.25)/2^\k}
      \pgfmathsetmacro{\yb}{(\j+0.75)/2^\k}
      \draw[line width=\w pt,black!60] (\k+1,\ya)--(\k,\yo)--(\k+1,\yb);
    }
  \foreach \k in {1,...,8} \draw[densely dotted,line width=0.4pt] (\k,0)--(\k,1);
  \draw[->,line width=0.4pt] (0,0)--(8.6,0) node[below] {$k$};
  \draw[line width=0.4pt] (0,0)--(0,1);
  \foreach \k in {0,...,8} {
    \draw[line width=0.4pt] (\k,0)--(\k,-0.013);
    \node[below] at (\k,-0.013) {$\k$};
  }
  \foreach \y/\t in {0/0,0.25/{1/4},0.5/{1/2},0.66667/{2/3},0.75/{3/4},1/1} {
    \draw[line width=0.4pt] (0,\y)--(-0.07,\y);
    \node[left] at (-0.07,\y) {\small $\t$};
  }
  \draw[dashed,line width=0.6pt] (0,0.66667)--(8.5,0.66667);
  \draw[line width=1.4pt] (0,0.5)--(1,0.75)--(2,0.625)--(3,0.6875)
    --(4,0.65625)--(5,0.671875)--(6,0.6640625)--(7,0.66796875)--(8,0.666015625);
  \foreach \p in {{(0,0.5)},{(1,0.75)},{(2,0.625)},{(3,0.6875)},
    {(4,0.65625)},{(5,0.671875)},{(6,0.6640625)},{(7,0.66796875)},{(8,0.666015625)}}
    \fill \p circle (1.8pt);
\end{tikzpicture}
\caption{The tree of a basis of rank zero. The path approaches one slope,
here $2/3$.}
\label{fig:rankzero}
\end{figure}

If all marked vertices lie on one path, the tree does not branch at all.
In this case we say that the rank of the basis is zero. This happens, for
example, when all the parallelograms have the same slope, whatever their
thickness. The slopes may also vary along the path. The closures of the
dyadic intervals along an infinite path are nested, and their lengths
tend to zero. Their common point is the limiting slope
(Figure~\ref{fig:rankzero}).

As we shall see, the rank is closely related to the differentiation of
integrals, although it does not determine the exact class of functions.
Let us begin with rank zero. Here only two cases are possible.

If the number of marked vertices is finite, the maximal operator is at
most a constant times the Hardy--Littlewood operator, and the basis
differentiates the integrals of all locally integrable functions.

If the number of marked vertices is infinite, let $\theta$ be the limiting
slope. At level $k$ the slope differs from $\theta$ by at most $2^{-k}$,
the thickness of the parallelogram. By the comparison above we may
replace every slope by $\theta$. The shear $(x,y)\mapsto(x,y-\theta x)$
then gives rectangles with sides parallel to the axes. By the theorem of
Jessen, Marcinkiewicz and Zygmund \cite{JMZ} this basis differentiates
the integrals of the functions of $L\log L$. Alexander Stokolos showed in 1988 \cite{St} that
nothing better is true, however rare the thicknesses are.

So in rank zero the class is either $L$ or $L\log L$, and there is nothing
between them.

Suppose now that the tree branches and has a main path such that no path
leaving it branches again. We say that the basis has rank one.

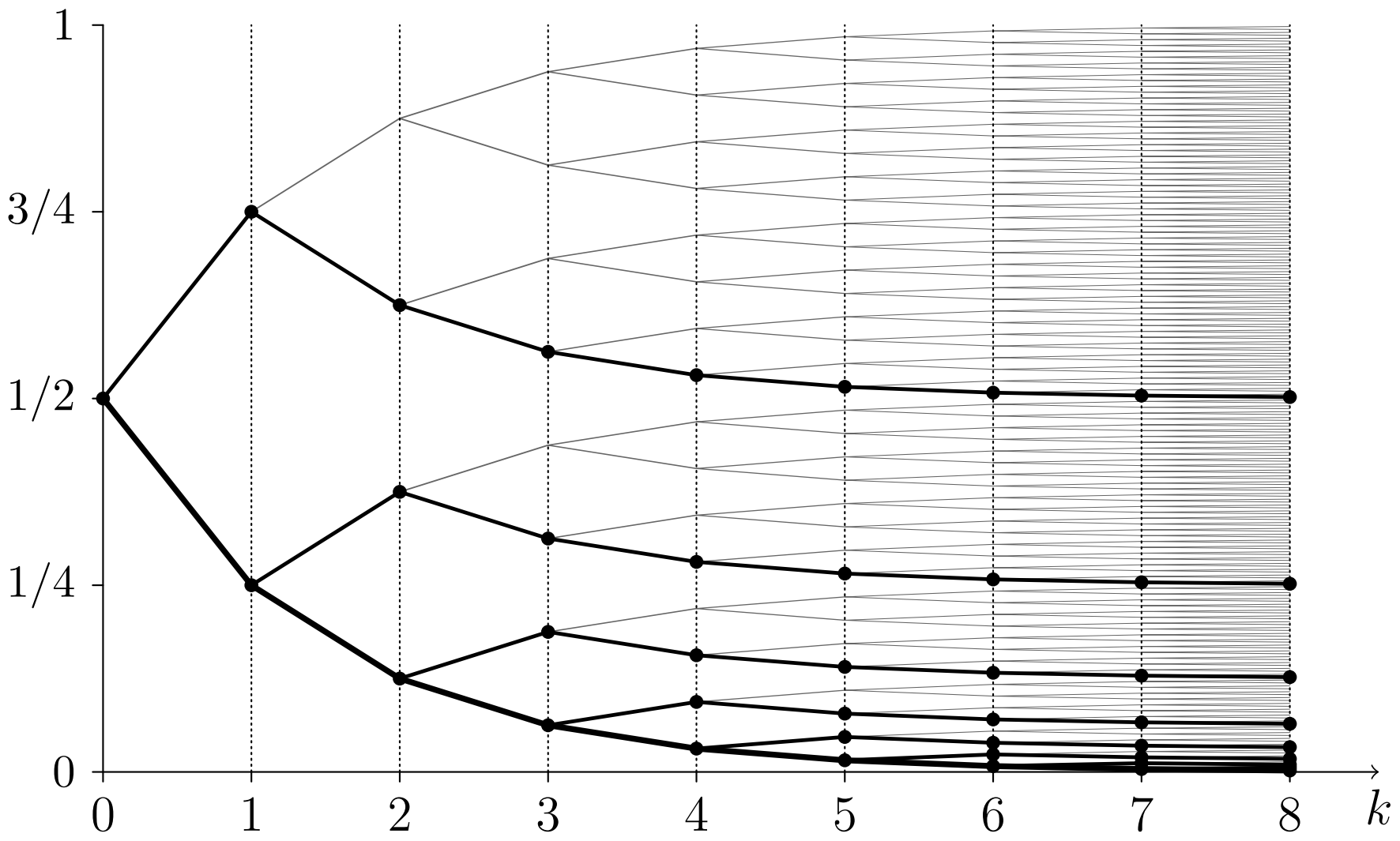
\begin{figure}[H]
\centering
\begin{tikzpicture}[scale=0.92,x=1.35cm,y=6.8cm,line cap=round,line join=round]
  \foreach \k/\n/\w in {0/0/0.35,1/1/0.35,2/3/0.35,3/7/0.3,4/15/0.25,5/31/0.2,6/63/0.15,7/127/0.12}
    \foreach \j in {0,...,\n} {
      \pgfmathsetmacro{\yo}{(\j+0.5)/2^\k}
      \pgfmathsetmacro{\ya}{(\j+0.25)/2^\k}
      \pgfmathsetmacro{\yb}{(\j+0.75)/2^\k}
      \draw[line width=\w pt,black!60] (\k+1,\ya)--(\k,\yo)--(\k+1,\yb);
    }
  \foreach \k in {1,...,8} \draw[densely dotted,line width=0.4pt] (\k,0)--(\k,1);
  \draw[->,line width=0.4pt] (0,0)--(8.6,0) node[below] {$k$};
  \draw[line width=0.4pt] (0,0)--(0,1);
  \foreach \k in {0,...,8} {
    \draw[line width=0.4pt] (\k,0)--(\k,-0.013);
    \node[below] at (\k,-0.013) {$\k$};
  }
  \foreach \y/\t in {0/0,0.25/{1/4},0.5/{1/2},0.75/{3/4},1/1} {
    \draw[line width=0.4pt] (0,\y)--(-0.07,\y);
    \node[left] at (-0.07,\y) {\small $\t$};
  }
  \foreach \j in {1,...,8} {
    \pgfmathsetmacro{\s}{2^(-\j)}
    \draw[line width=0.9pt] (\j-1,\s)
      \foreach \k in {\j,...,8} { -- (\k,{\s+2^(-\k-1)}) };
    \foreach \k in {\j,...,8} \fill (\k,{\s+2^(-\k-1)}) circle (1.8pt);
  }
  \draw[line width=1.4pt] (0,0.5) \foreach \k in {1,...,8} { -- (\k,{2^(-\k-1)}) };
  \foreach \k in {0,...,8} \fill (\k,{2^(-\k-1)}) circle (1.8pt);
\end{tikzpicture}
\caption{The basis of Str\"omberg. Its rank is one. The
slopes are $1/2$, $1/4$, $1/8$, \dots, and the main path leads to the
slope $0$.}
\label{fig:rankone}
\end{figure}

Our main example is the dyadic model of the lacunary directions
$2^{-j}$, $j=1,2,\dots$. At each step a path to one of these slopes
leaves the main path, which leads to zero (Figure~\ref{fig:rankone}).
We shall call this model the basis of Str\"omberg. We give its precise
definition in Section~\ref{sec:halo}.

Jan-Olov Str\"omberg \cite{Str} prescribed the angle of the long side
of a rectangle and proved boundedness on $L^p$ for $p>2$. C\'ordoba and
R.~Fefferman \cite{CF} obtained the weak type estimate in $L^2$, and
Nagel, Stein and Wainger \cite{NSW} the boundedness for all $p>1$.
For the angles $2^{-j}$, Str\"omberg \cite[Section~8]{Str} showed that
even for characteristic functions one needs at least two logarithms.
He knew no example for which two would not suffice.

In these results the ratio of the sides of the rectangle is arbitrary.
A dilation leaves this ratio unchanged. Thus a single direction gives
a whole path in the tree.

Let us return to the basis of Str\"omberg. After the work of Nagel, Stein
and Wainger one question remained: what is the exact class of functions for
this basis? The answer is $L(\log L)^2$. We prove the weak type
estimate in Section~\ref{sec:lac} and show in Section~\ref{sec:halo}
why the same exponent is sharp both for the slopes $2^{-j}$ and
for the angles $2^{-j}$.

\begin{figure}[H]
\centering
\begin{tikzpicture}[scale=0.92,x=1.35cm,y=6.8cm,line cap=round,line join=round]
  \foreach \k/\n/\w in {0/0/0.35,1/1/0.35,2/3/0.35,3/7/0.3,4/15/0.25,5/31/0.2,6/63/0.15,7/127/0.12}
    \foreach \j in {0,...,\n} {
      \pgfmathsetmacro{\yo}{(\j+0.5)/2^\k}
      \pgfmathsetmacro{\ya}{(\j+0.25)/2^\k}
      \pgfmathsetmacro{\yb}{(\j+0.75)/2^\k}
      \draw[line width=\w pt,black!60] (\k+1,\ya)--(\k,\yo)--(\k+1,\yb);
    }
  \foreach \k in {1,...,8} \draw[densely dotted,line width=0.4pt] (\k,0)--(\k,1);
  \draw[->,line width=0.4pt] (0,0)--(8.6,0) node[below] {$k$};
  \draw[line width=0.4pt] (0,0)--(0,1);
  \foreach \k in {0,...,8} {
    \draw[line width=0.4pt] (\k,0)--(\k,-0.013);
    \node[below] at (\k,-0.013) {$\k$};
  }
  \foreach \y/\t in {0/0,0.25/{1/4},0.5/{1/2},0.75/{3/4},1/1} {
    \draw[line width=0.4pt] (0,\y)--(-0.07,\y);
    \node[left] at (-0.07,\y) {\small $\t$};
  }
  \draw[line width=1.2pt] (0,0.5)--(1,0.75)--(2,0.625)--(3,0.5625);
  \draw[line width=1.2pt] (0,0.5)--(1,0.25)--(2,0.125)--(3,0.0625);
  \draw[line width=1.2pt] (1,0.25)--(2,0.375)--(3,0.3125);
  \draw[line width=1.2pt] (2,0.125)--(3,0.1875);
  \foreach \y in {0.5625,0.3125,0.1875,0.0625} \fill (3,\y) circle (2.4pt);
\end{tikzpicture}
\caption{One and the same rectangle in all the lacunary directions, here of
thickness $1/8$. Only four vertices are marked, all on the line $k=3$.}
\label{fig:same}
\end{figure}
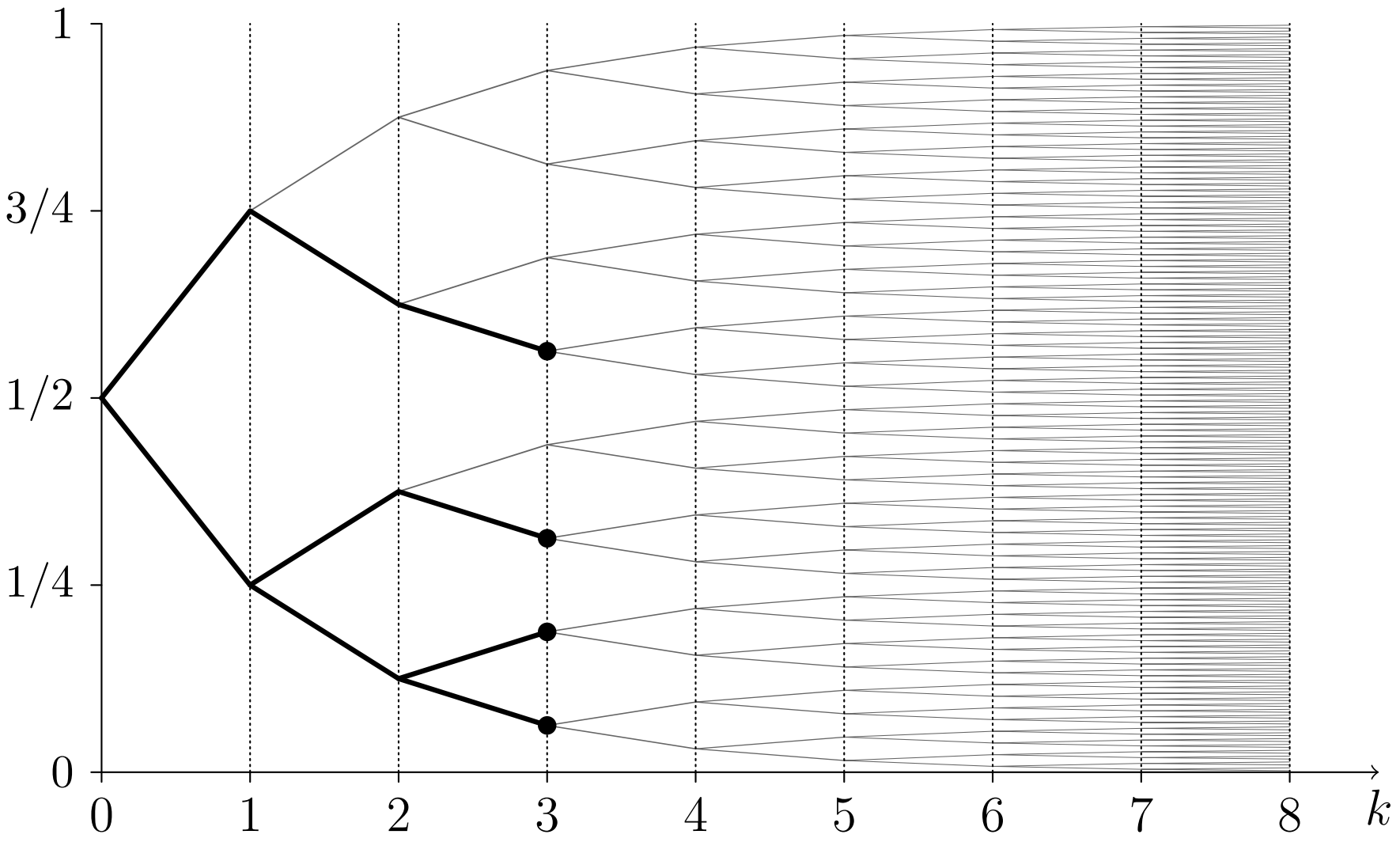

One should not think, however, that every basis of rank one is as bad as
this. There are even bases of rank one which differentiate the integrals of
all functions of $L$. To get such a basis it is enough to take in all the
lacunary directions one and the same rectangle with its dilations. The tree
branches, and the rank is one, but the number of marked vertices is finite,
and the maximal operator is at most a constant times the Hardy--Littlewood
operator. The tree of this basis is shown in Figure~\ref{fig:same}.

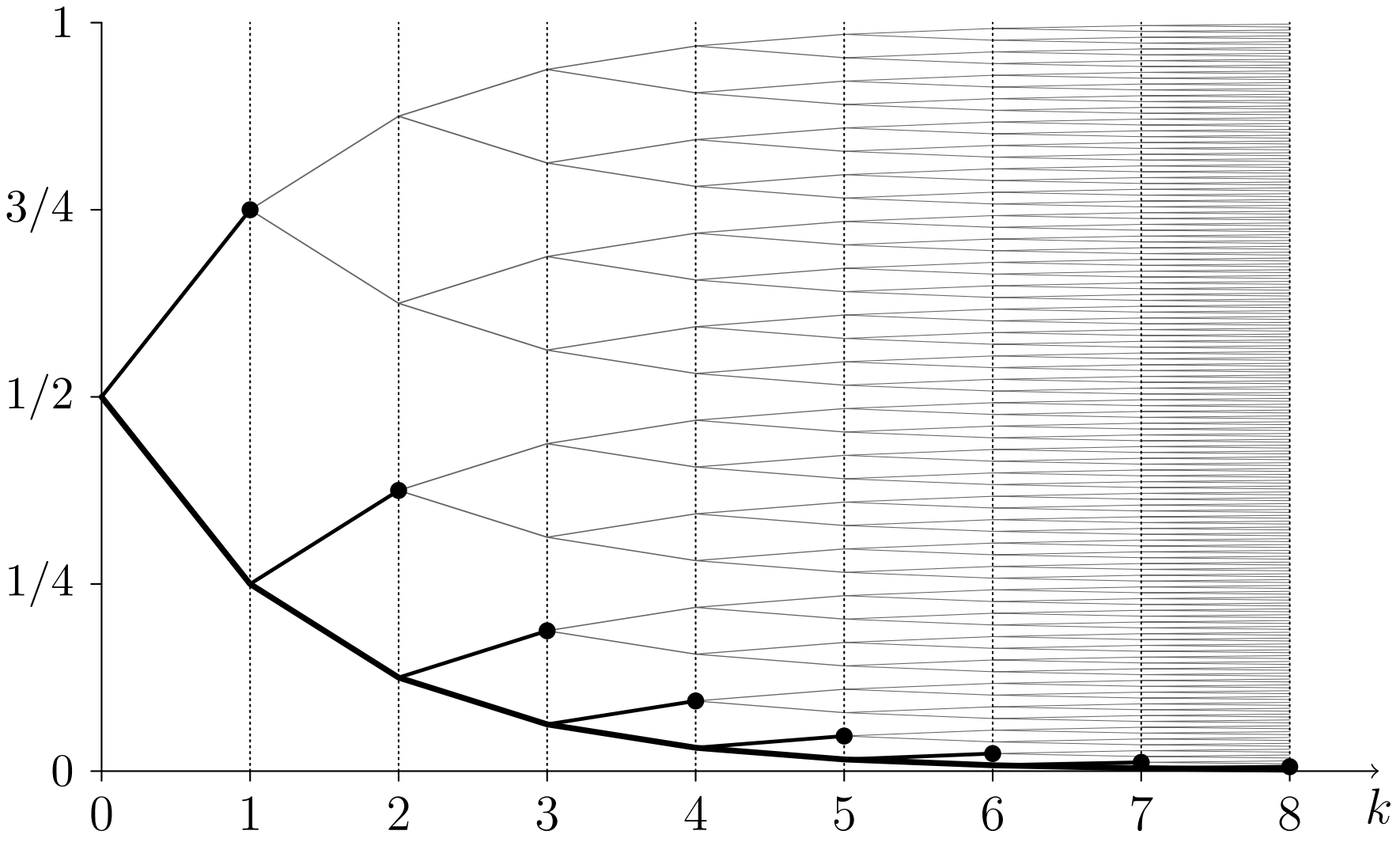
\begin{figure}[H]
\centering
\begin{tikzpicture}[scale=0.92,x=1.35cm,y=6.8cm,line cap=round,line join=round]
  \foreach \k/\n/\w in {0/0/0.35,1/1/0.35,2/3/0.35,3/7/0.3,4/15/0.25,5/31/0.2,6/63/0.15,7/127/0.12}
    \foreach \j in {0,...,\n} {
      \pgfmathsetmacro{\yo}{(\j+0.5)/2^\k}
      \pgfmathsetmacro{\ya}{(\j+0.25)/2^\k}
      \pgfmathsetmacro{\yb}{(\j+0.75)/2^\k}
      \draw[line width=\w pt,black!60] (\k+1,\ya)--(\k,\yo)--(\k+1,\yb);
    }
  \foreach \k in {1,...,8} \draw[densely dotted,line width=0.4pt] (\k,0)--(\k,1);
  \draw[->,line width=0.4pt] (0,0)--(8.6,0) node[below] {$k$};
  \draw[line width=0.4pt] (0,0)--(0,1);
  \foreach \k in {0,...,8} {
    \draw[line width=0.4pt] (\k,0)--(\k,-0.013);
    \node[below] at (\k,-0.013) {$\k$};
  }
  \foreach \y/\t in {0/0,0.25/{1/4},0.5/{1/2},0.75/{3/4},1/1} {
    \draw[line width=0.4pt] (0,\y)--(-0.07,\y);
    \node[left] at (-0.07,\y) {\small $\t$};
  }
  \draw[line width=1.4pt] (0,0.5) \foreach \k in {1,...,8} { -- (\k,{2^(-\k-1)}) };
  \foreach \k in {1,...,8} {
    \draw[line width=0.9pt] (\k-1,{2^(-\k)})--(\k,{3*2^(-\k-1)});
    \fill (\k,{3*2^(-\k-1)}) circle (2.2pt);
  }
\end{tikzpicture}
\caption{The basis with one rectangle in every direction $2^{-k}$, with the
ratio of the sides $2^{-k}$. On every line only one vertex is marked, next
to the path which leads to the slope $0$.}
\label{fig:onerect}
\end{figure}

There are also bases of rank one for which the class is $L\log L$, as in
rank zero. In every direction $2^{-k}$ take its own rectangle, with the
ratio of the sides $2^{-k}$, and all its dilations. The tree of this basis
is shown in Figure~\ref{fig:onerect}. Now there are infinitely many marked
vertices, one on every line, and all of them stand next to the main path.
Therefore the basis hardly differs from a basis of rectangles with sides
parallel to the axes: up to constant factors the maximal operator is the
same.

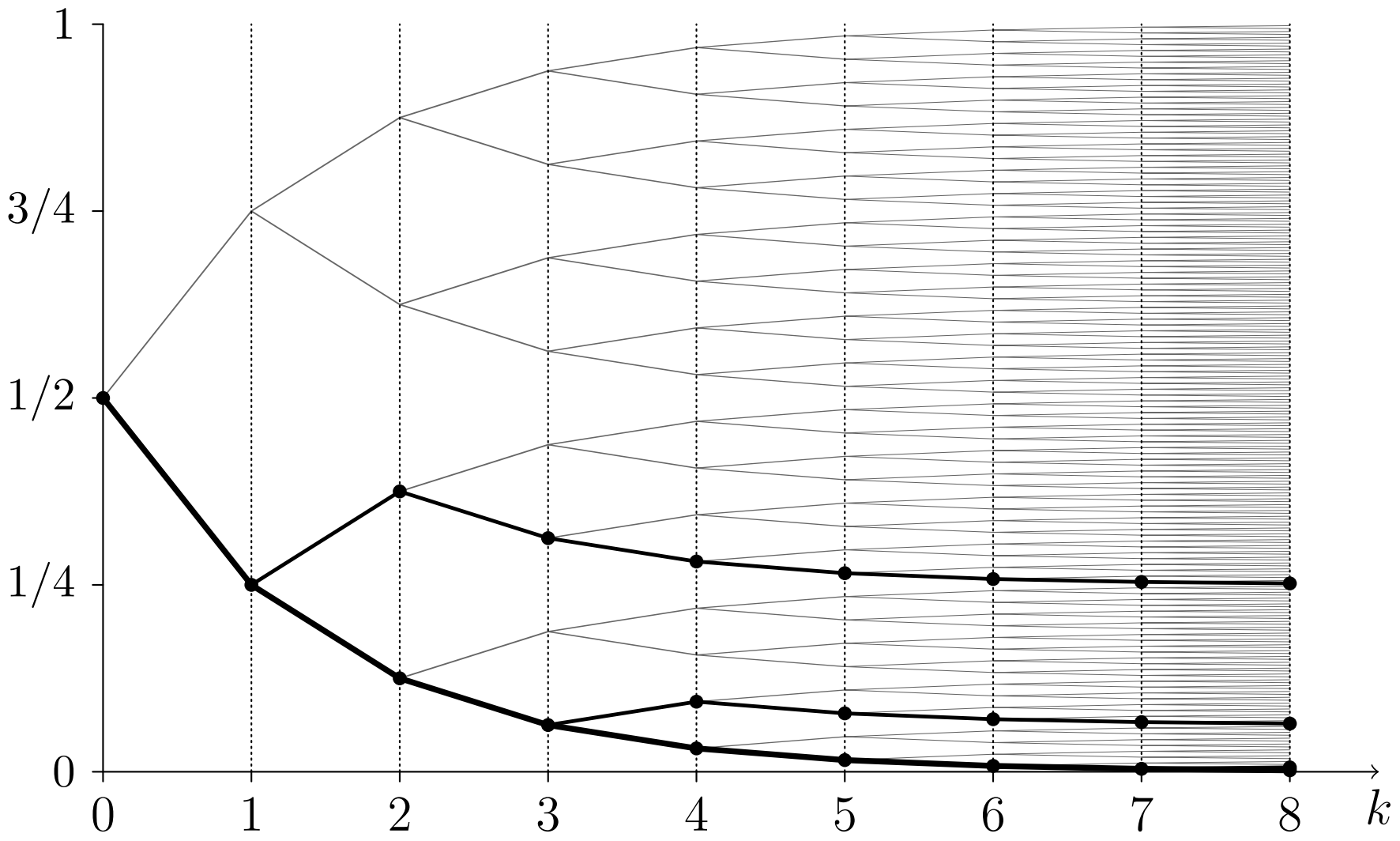
\begin{figure}[H]
\centering
\begin{tikzpicture}[scale=0.92,x=1.35cm,y=6.8cm,line cap=round,line join=round]
  \foreach \k/\n/\w in {0/0/0.35,1/1/0.35,2/3/0.35,3/7/0.3,4/15/0.25,5/31/0.2,6/63/0.15,7/127/0.12}
    \foreach \j in {0,...,\n} {
      \pgfmathsetmacro{\yo}{(\j+0.5)/2^\k}
      \pgfmathsetmacro{\ya}{(\j+0.25)/2^\k}
      \pgfmathsetmacro{\yb}{(\j+0.75)/2^\k}
      \draw[line width=\w pt,black!60] (\k+1,\ya)--(\k,\yo)--(\k+1,\yb);
    }
  \foreach \k in {1,...,8} \draw[densely dotted,line width=0.4pt] (\k,0)--(\k,1);
  \draw[->,line width=0.4pt] (0,0)--(8.6,0) node[below] {$k$};
  \draw[line width=0.4pt] (0,0)--(0,1);
  \foreach \k in {0,...,8} {
    \draw[line width=0.4pt] (\k,0)--(\k,-0.013);
    \node[below] at (\k,-0.013) {$\k$};
  }
  \foreach \y/\t in {0/0,0.25/{1/4},0.5/{1/2},0.75/{3/4},1/1} {
    \draw[line width=0.4pt] (0,\y)--(-0.07,\y);
    \node[left] at (-0.07,\y) {\small $\t$};
  }
  \foreach \j in {2,4,8} {
    \pgfmathsetmacro{\s}{2^(-\j)}
    \draw[line width=0.9pt] (\j-1,\s)
      \foreach \k in {\j,...,8} { -- (\k,{\s+2^(-\k-1)}) };
    \foreach \k in {\j,...,8} \fill (\k,{\s+2^(-\k-1)}) circle (1.8pt);
  }
  \draw[line width=1.4pt] (0,0.5) \foreach \k in {1,...,8} { -- (\k,{2^(-\k-1)}) };
  \foreach \k in {0,...,8} \fill (\k,{2^(-\k-1)}) circle (1.8pt);
\end{tikzpicture}
\caption{The basis with the slopes $2^{-2^h}$. The paths to the slopes
$1/4$, $1/16$, $1/256$, \dots\ leave the main path more and more rarely.}
\label{fig:double}
\end{figure}

For the parallelograms with the slopes $2^{-2^h}$, $h=1,2,\dots$, of any
thickness, the class is $L\log L\log\log L$. We prove this in
Section~\ref{sec:integers}. The tree of this basis is shown in
Figure~\ref{fig:double}.

So the rank gives only a bound, and the exact class depends on the tree
itself.

The basis of Str\"omberg is the worst one in rank one. We prove in
Section~\ref{sec:finite} that the weak type estimate for $L(\log L)^2$
holds for every basis of rank one. Hence every such basis differentiates
the integrals of the functions of $L(\log L)^2$, and the basis of
Str\"omberg shows that in general nothing better can be said.

We now define the rank of a tree and the rank of a basis. Every basis has its tree, and every tree has a certain rank.
This rank we also call the rank of the basis. To define the rank of a tree,
we begin with its vertices.

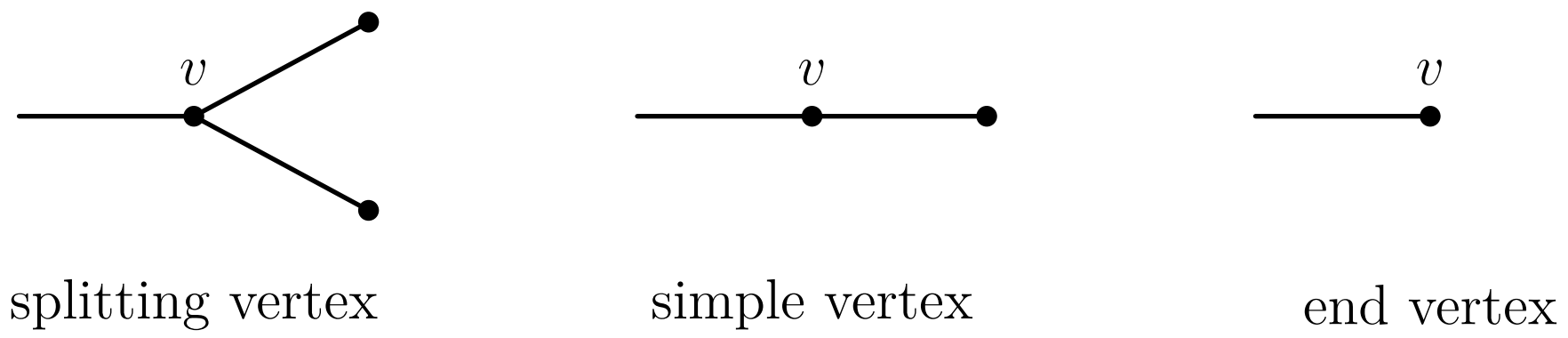
\begin{figure}[H]
\centering
\begin{tikzpicture}[line cap=round,line join=round,line width=1pt]
  \begin{scope}
    \draw (0,0)--(1.3,0) (2.6,0.7)--(1.3,0)--(2.6,-0.7);
    \foreach \p in {{(1.3,0)},{(2.6,0.7)},{(2.6,-0.7)}} \fill \p circle (2.2pt);
    \node[above] at (1.3,0.08) {$v$};
    \node at (1.3,-1.4) {splitting vertex};
  \end{scope}
  \begin{scope}[shift={(4.6,0)}]
    \draw (0,0)--(2.6,0);
    \foreach \p in {{(1.3,0)},{(2.6,0)}} \fill \p circle (2.2pt);
    \node[above] at (1.3,0.08) {$v$};
    \node at (1.3,-1.4) {simple vertex};
  \end{scope}
  \begin{scope}[shift={(9.2,0)}]
    \draw (0,0)--(1.3,0);
    \fill (1.3,0) circle (2.2pt);
    \node[above] at (1.3,0.08) {$v$};
    \node at (1.3,-1.4) {end vertex};
  \end{scope}
\end{tikzpicture}
\caption{Three kinds of vertices.}
\label{fig:vertices}
\end{figure}

Every vertex of the tree, except the root, has exactly one
\emph{predecessor}. The vertices which follow it immediately are its
\emph{direct descendants}. There may be two of them, one or none, and
nothing else is possible. A vertex with two direct descendants is called a
\emph{splitting} vertex, a vertex with one direct descendant a
\emph{simple} vertex, and a vertex without descendants an \emph{end} vertex
(Figure~\ref{fig:vertices}).

So far we have followed the tree from the root. We now go back from the
ends of the branches to the root and assign to every vertex a number,
its \emph{order}. Let the tree first be finite.

The order is a nonnegative integer. An end vertex has the order
$0$. A simple vertex has the same order as its direct descendant. For a
splitting vertex there are two cases. If its two direct descendants have
the same order, the order of the vertex is larger by one. If their orders
are different, the vertex has the larger of them.

It is interesting to note that the order of a river is defined by the same
rule. Where two rivers of the same order meet, the order becomes larger by
one. Where the orders are different, the larger one remains. This rule goes
back to Horton \cite[pp.~281--282]{Ho}, and in this form it was given by
Strahler \cite[p.~914]{Sr}. They begin the count with one.

\medskip
Consider Figure~\ref{fig:same}. The path to the lowest marked vertex
splits three times. At the last split both children have order zero, so
their parent has order one. At each of the two preceding splits the
orders are zero and one. The order therefore stays one all the way to
the root.

The order first increases from one to two when both children have
order one. The simplest example is a vertex which splits into two,
each of which splits again into two end vertices.

In this way, going back, we find the order of every vertex, and at last we
come to the root. The order of the root is called the \emph{rank of the
tree}. So far this is the rank of a finite tree.

\medskip
Now let the tree be infinite. We cannot begin with the ends, because there
may be none. Therefore we cut the tree at the line with the number $k$ and
keep only the part to the left of it, together with the vertices on this
line. This part is a finite tree, and we know its rank. Now let $k$
increase. The rank of the part can only increase. If from some $k$ on it
does not change any more, this number is the \emph{rank of the infinite
tree}. If it increases without end, we say that the rank is infinite. This
is so, for example, for the basis of all directions.

We now give the formal definitions.

\begin{definition}
Let $T$ be a finite tree. To every vertex of $T$ we assign a nonnegative
integer, the \emph{order} of the vertex, as follows. The order of an end
vertex is $0$. The order of a simple vertex is equal to the order of its
direct descendant. The order of a splitting vertex whose two direct
descendants have the same order $n$ is $n+1$. The order of a splitting
vertex whose two direct descendants have different orders is the larger of
these orders. The \emph{rank} of $T$ is the order of its root.
\end{definition}

This rule gives the splitting number of \cite{HS}. Indeed, if the
two children have orders $a,b$, we may keep either branch alone or
both together. The largest number of splittings we can thus guarantee
on every maximal path of the retained subtree is
$\max\{a,b,1+\min(a,b)\}$.

\begin{definition}
Let $T$ be an infinite tree. For $k=0,1,2,\dots$ let $T_k$ be the finite
tree formed by the vertices of $T$ which lie on the lines with the numbers
$0,1,\dots,k$. The \emph{rank} of $T$ is the largest of the ranks of the
trees $T_k$. If there is no largest one, the rank of $T$ is infinite.
\end{definition}

The \emph{rank of a basis} is the rank of its tree. So far the slopes were between $0$ and $1$. If the basis
contains sets of other directions, we divide it into four parts, so that after a rotation by a right angle and a reflection, if they are needed, the slopes in
each part lie between $0$ and $1$. Each part has its own tree, and the rank of the basis is the largest of the
four ranks.

A convex set can be compared with more than one dyadic parallelogram.
We require the constants in the two inclusions to be absolute, as in
Section~\ref{sec:finite}. The rank can depend on the choice, but its
finiteness does not. Our estimates hold for every such choice.

\medskip
The larger the rank, the worse the basis may differentiate. In rank one
the basis of Str\"omberg gives the sharp exponent two. In rank two
the slopes $2^{-i}+2^{-j}$, $i<j$, give the sharp exponent three. In
general every basis of rank $m$ differentiates $L(\log L)^{m+1}$.

Section~\ref{sec:finite} gives the upper estimate. In Section~\ref{sec:halo}
we show that it is sharp for every $m\ge1$ by taking zero and all sums
of at most $m$ distinct powers $2^{-j}$, $j\ge1$. Str\"omberg
\cite[Section~8]{Str} already anticipated the extra logarithm at each step.

\medskip
Now that the rank is defined, we return to the paper of Hagelstein and
Stokolos of 2024 \cite{HS}. Its result consists of two parts.

\medskip
For finite rank the maximal operator \eqref{eq:MB} is bounded on $L^p$
for every $p>1$. Hagelstein and Stokolos \cite[Lemma~2]{HS} deduce this
from Bateman's theorem \cite{B}. The positive result for lacunary
directions of finite order goes back to Sj\"ogren and Sj\"olin \cite{SS}.
To see the induction behind it, take a finite truncation of rank $r\ge1$
and delete all vertices of order zero. The order of each remaining
vertex decreases by one. The deleted parts are paths without splitting.
Putting back such paths amounts to adjoining lacunary sequences of
directions. The estimates in \cite{SS}, like those of Nagel, Stein and
Wainger \cite{NSW}, use the Fourier transform and the Littlewood--Paley
decomposition. In Section~\ref{sec:finite} we give a direct proof.

\medskip
For infinite rank the operator is unbounded on $L^p$ for every
$p<\infty$. For every $n$ we can select a finite subtree in which
each path from the root to an end splits exactly $n$ times.
The larger $n$ is, the more freedom there is in the
choice of the slopes. Using this, Hagelstein and Stokolos
construct sets of Kakeya type, that is, a small set $E$ and a much larger
set on which the averages of $\chi_E$ are not small. The construction is
random, in the manner of Bateman and Katz \cite{BK}: the slopes of the
parallelograms are chosen at random along the tree. The estimate of the
measure of the resulting set is taken from a paper of Bateman \cite{B}; it
is Claim~7(B) there, Claim~3.1(B) in the preprint version.

\medskip
Later Hagelstein, Radillo-Murguia and Stokolos themselves found a gap in
the proof of this estimate \cite{H}, \cite{HRS}. They regard the
theorem as provisional \cite[Section~5]{HRS}. Their own construction
requires the tree to be separated with a fixed ratio at all levels, which a
tree of infinite rank need not be. They give a set of directions of
infinite rank without such a separation and ask whether the maximal
operator over rectangles in these directions is bounded on $L^p$
for every $p>1$ \cite[Section~5]{HRS}. Our construction needs no such
separation. The operator is unbounded for every finite $p\ge1$.
Indeed, for each dyadic interval of their tree we can choose a direction
of the set in that interval. The corresponding dyadic parallelogram
then lies in a rectangle of this direction and of comparable area.

Kroc, Lee and Pramanik \cite{KLP} revised Bateman's framework.
There is a gap in the decomposition (10.27) of the cited preprint.
It starts at generation one, while two intersecting tubes can have
the spatial root as their last common ancestor.\footnote{In the
notation of \cite[Sections~7--10]{KLP}, take two terminal slopes
$\omega_+>\omega_-$ in different first branches and put
$\Delta=\omega_+-\omega_-$. By (7.10), $\Delta\ge cM^{-\lambda_1}$.
Fix a sufficiently large admissible $r$. Since $J-\lambda_1\ge N-1$,
for large $N$ there is a multiple of $M^{-J}$ strictly between
$M^{-r}\Delta$ and $M^{1-r}\Delta$. Choose two terminal spatial
intervals with their centres this distance apart, on opposite sides
of a first generation boundary near the middle of $[0,1]$. By (8.19)
we may assign $\omega_+$ to the lower one and $\omega_-$ to the
upper one. Their centre lines cross inside the strip (10.1), but
their common ancestor is of generation zero.}
Our proof does not use this decomposition.

\medskip
This work has two aims. The first is to put the theorem of Hagelstein and
Stokolos on firm ground. In Section~\ref{sec:HS} we prove the unboundedness
assertion by an explicit construction, independently of the work of
Bateman~\cite{B} and of Kroc, Lee and Pramanik~\cite{KLP}.

Our proof of the second part is completely new. The former proofs are
probabilistic. The slopes are chosen at random, and it is shown that a
suitable choice exists. Our~proof~is~deterministic. We give a concrete
construction in which every slope is determined by a simple explicit rule.
We have also tried to make the argument easier to follow. Whether we have
succeeded, the reader will judge.

For bases of finite rank we go on to ask how close one can get to $L^1$.
Let $M$ be the maximal operator over all rectangles with a side of
slope $2^{-j}$, $j\ge0$. The analogue of Str\"omberg's question
\cite[Section~8, (17)]{Str} for these slopes is whether
\begin{equation}\label{eq:stromberg}
  |\{x:M\chi_E(x)>\alpha\}|\le\frac C\alpha
  \Bigl(1+\log\frac1\alpha\Bigr)^2|E|,\qquad 0<\alpha<1,
\end{equation}
for every measurable set $E$. Hagelstein \cite[Definition~3 and Problem~3]{H2}
asked for a proof of the $L^p$ bound for all $p>1$ by covering methods and
for the weak type $L(\log L)^2$ estimate for general functions.
We obtain both from the same argument (Theorems~\ref{main}
and~\ref{th:NSW}). It begins with the covering argument of C\'ordoba and
Fefferman, and then it uses mixed differences of the function and a
convexity inequality. This gives a geometric proof of the theorem of Nagel,
Stein and Wainger \cite{NSW} without using the Fourier transform.

D'Aniello and Moonens \cite[pp.~3, 9]{DM} asked which classes
$L(\log L)^l$, $l\ge1$, are differentiated by all rectangles with a
side making an angle $2^{-j}$ with the horizontal. For this sequence
the answer is exactly $l\ge2$ (Section~\ref{sec:halo}).

\medskip
Then we pass to any finite rank. The maximal operator over a basis of rank
at most $m$ is of weak type $L(\log L)^{m+1}$ (Theorem~\ref{th:finite}),
and the exponent $m+1$ cannot be made smaller.

At the end we collect what these estimates give for the halo conjecture of de
Guzm\'an. It is true for every basis of rank zero, for the basis of
Str\"omberg, for the basis whose slopes are the sums of at most $m$ different
powers of $1/2$, for every $m$, and for the basis with the slopes $2^{-2^h}$
(Theorem~\ref{th:halo}). For every basis of finite rank it is true up to a power
of a triple logarithm (Theorem~\ref{th:triple}).

No basis of convex sets in the plane has a class strictly between $L$ and
$L\log L$: the halo function is either of order $u$ or at least $c\,u\log u$
(Theorem~\ref{th:jump}). In rank zero this is the theorem of Stokolos. As soon as the basis contains
arbitrarily thin sets, we have an estimate without any unknown constant: the halo function is at least $u(1+\log u)$, and the norm of the
maximal operator on $L^p$ is at least $(p/(p-1))^2$ (Theorem~\ref{th:strong}).

The slopes $2^{-2^h}$ have an extremal property. For parallelograms
with vertical sides, all thicknesses and infinitely many slopes, the
halo function is at least $c\,u\log u\log\log u$ for large $u$
(Theorem~\ref{th:gap}). For finitely many slopes it is of order
$u\log u$. There is nothing between.

\medskip
In Section~\ref{sec:integers} we count pairs of integers whose difference
belongs to a prescribed set $\Gamma$. This count enters the upper estimate
for the slopes $2^{-m}$, $m\in\Gamma$, and for sums of distinct powers of
$1/2$ in which only the smallest exponent is required to lie in $\Gamma$
(Theorem~\ref{th:integers}).

For every integer $n\ge1$ and every $0<s\le1$ we construct a basis of
rank $n$ whose halo function is of order $u(\log u)^{n+s}$
(Theorem~\ref{th:exponents}). The same order can be attained with at most
one marked vertex at each height and arbitrarily prescribed lower bounds
on the gaps between successive occupied heights (Theorem~\ref{th:thin}).
For every $\alpha>1$ we find a set of directions for which $L(\log L)^\alpha$
is the exact class for all the rectangles in these directions
(Corollary~\ref{cor:alpha}).

In rank one we describe the growth of the halo function for an arbitrary
set $\Gamma$ in terms of differences alone. Writing
$h(u)=\varphi_{\mathcal B}(u)/u$, we prove the halo conjecture for these
bases whenever $h(u^2)\le C h(u)$ for all large $u$
(Theorem~\ref{th:native}). For $\Gamma=\{10^i+10^j:1\le i<j\}$
we can choose two sets of $N$ integers each so that all $N^2$
differences are distinct and belong to $\Gamma$. The halo function is
of order $u(\log u)^2/\log\log u$ (Corollary~\ref{cor:decimal}).
Theorem~\ref{th:norms} gives the order of the $L^p$ norm for several
of our bases. For the basis of Str\"omberg it is $(p-1)^{-3}$ as $p\downarrow1$.

\section{The second part of the theorem of Hagelstein and
Stokolos}\label{sec:HS}

Let $\mathcal B$ be a basis of dyadic parallelograms, and let the rank of its
tree be infinite. We prove that the maximal operator $M_{\mathcal B}$ is
unbounded on $L^p(\mathbb R^2)$ for every $1\le p<\infty$.

We first explain the idea. For every $n$ we construct a set $E$ such that
$M_{\mathcal B}\chi_E\ge1/2$ on a set whose area is at least $c\log n$ times larger than
the area of $E$. The number $c>0$ does not depend on $n$. If the operator were bounded on
$L^p$, the ratio of these areas would not exceed some number, the same for all sets $E$.
But $\log n$ grows without bound.

Take a segment of the $y$-axis and divide it into small intervals. From every interval draw
to the right a parallelogram of horizontal length one, with a slope taken from the basis.
Let $K$ be the union of these parallelograms, and let $E$ be the right half of $K$, that is,
the part where $1/2\le x\le1$. Every parallelogram has half of its area in $E$. So the
averages of $\chi_E$ are not small on the whole of $K$, and we have to choose the slopes
so that $K$ is much larger than its right half. In other words, the vertical
sections of $K$ must become shorter quickly when we move away from the $y$-axis. We shall
see that at the distance $x$ from the axis the length of the section can be made of the
order $1/(1+nx)$. Then the area of $E$ is of the order $1/n$, and the area of $K$ is of the
order $(\log n)/n$.

\begin{figure}[H]
\centering
\begin{tikzpicture}[x=9cm,y=0.85cm,line join=round]
  \newcommand{\pairs}[1]{%
    #1 (0,0)--(1,0)--(1,1)--(0,1)--cycle;
    \foreach \b in {1,3} {
      #1 (0,\b)--(1,\b+1)--(1,\b+2)--(0,\b+1)--cycle;
      #1 (0,\b+1)--(1,\b+1)--(1,\b+2)--(0,\b+2)--cycle;
    }}
  \begin{scope}
    \clip (0,-0.2) rectangle (0.5,5.2);
    \pairs{\fill[black!14]}
  \end{scope}
  \begin{scope}
    \clip (0.5,-0.2) rectangle (1,5.2);
    \pairs{\fill[black!45]}
  \end{scope}
  \pairs{\draw[line width=0.5pt]}
  \draw[->,line width=0.4pt] (-0.03,0)--(1.12,0) node[below] {$x$};
  \draw[->,line width=0.4pt] (0,-0.2)--(0,5.5) node[left] {$y$};
  \draw[densely dotted,line width=0.5pt] (0.5,0)--(0.5,5.2);
  \draw[densely dotted,line width=0.5pt] (1,0)--(1,5.2);
  \node[below] at (0.5,-0.05) {$\frac12$};
  \node[below] at (1,-0.05) {$1$};
  \node[below left] at (0,0) {$0$};
  \foreach \y in {1,2,3,4,5} \draw[line width=0.4pt] (-0.008,\y)--(0.008,\y);
  \foreach \y/\t in {0.5/even,1.5/odd,2.5/even,3.5/odd,4.5/even} \node[left=3pt] at (0,\y) {\small\t};
  \node[above] at (0.75,5.1) {$E$};
\end{tikzpicture}
\caption{One division. The parallelograms which begin at the odd intervals cover their
upper neighbours more and more. Here the smaller slope is zero, and at $x=1$ every
odd parallelogram coincides with its upper neighbour.}
\label{fig:idea}
\end{figure}
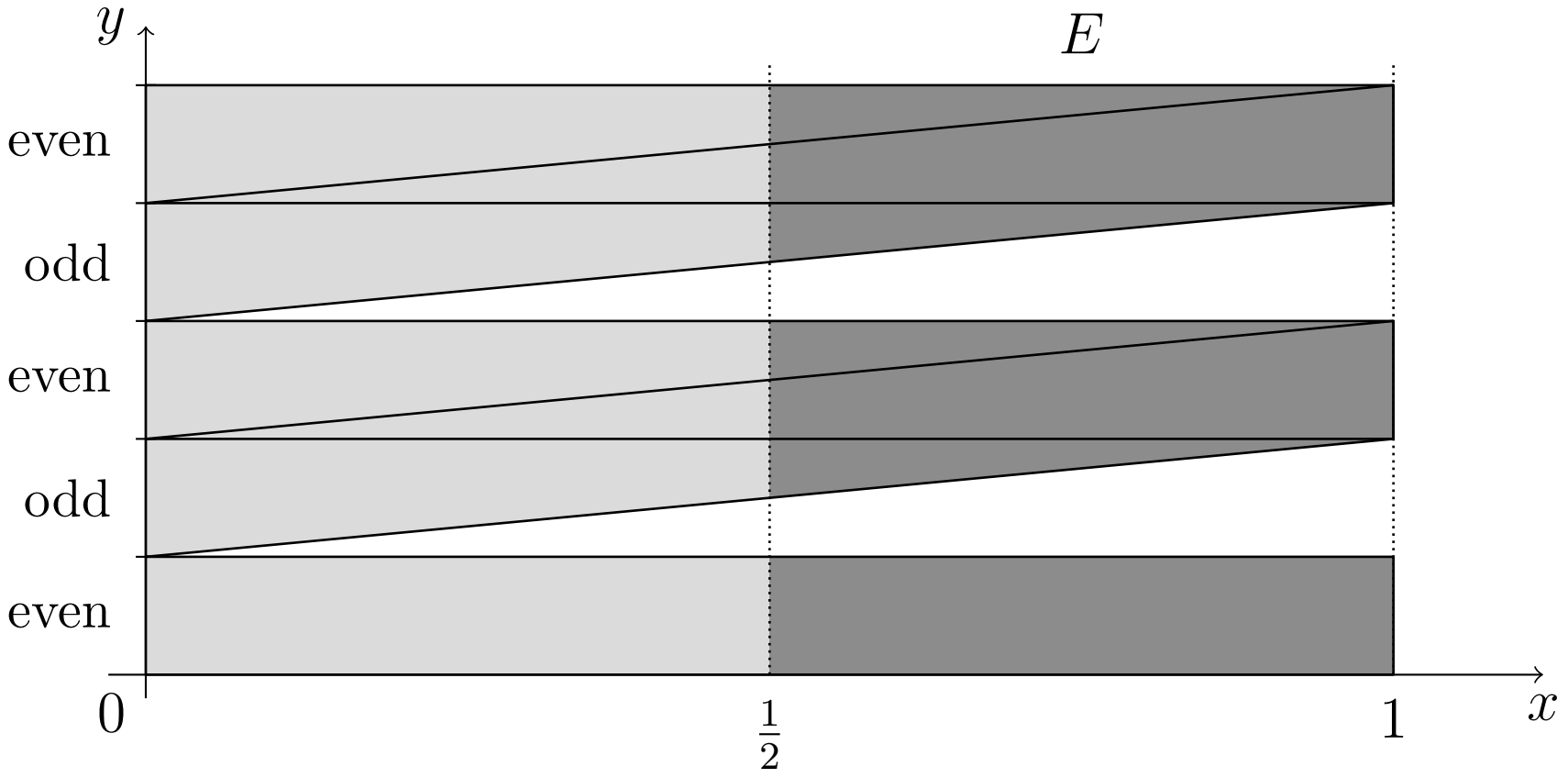

Suppose first that there are only two slopes. Divide the segment into equal intervals and
number them from below. From the intervals with even numbers we draw parallelograms of
the smaller slope, and from those with odd numbers parallelograms of the larger slope. A
parallelogram which begins at an odd interval rises faster than its upper neighbour
(Figure~\ref{fig:idea}). If the length of an interval is at least the difference
of the slopes, the two sections overlap at abscissa $0\le x\le1$ in a segment
of length $x$ times that difference.

One division makes the section shorter at most by one half. But the rank of the tree is
infinite, and the tree contains as many successive branchings as we please. At a branching
the slopes are divided into two groups. We divide the intervals anew, and send the even
ones into the lower group and the odd ones into the upper group. The length of the
intervals is chosen comparable with the distance between the groups. After $n$ such
divisions every small interval has its own slope.

Let us see how the length of the section changes. Consider the parallelograms which
begin at the even intervals of one division. Later divisions leave only a part $a$ of the
place which they would occupy. For the odd intervals let this part be $b$. Suppose that the two sets are situated
independently of one another. Then, where their places overlap, they have in common
the part $ab$. So this division, together with the later ones, leaves the part
\[
  \tfrac12(a+b)-c\,ab ,
\]
where $c$ is proportional to $x$. If $a=b=u$, this is $u-cu^2$, and the number $1/u$
increases approximately by $c$. After $n$ divisions it is of the order $1+nx$. This is what we need.

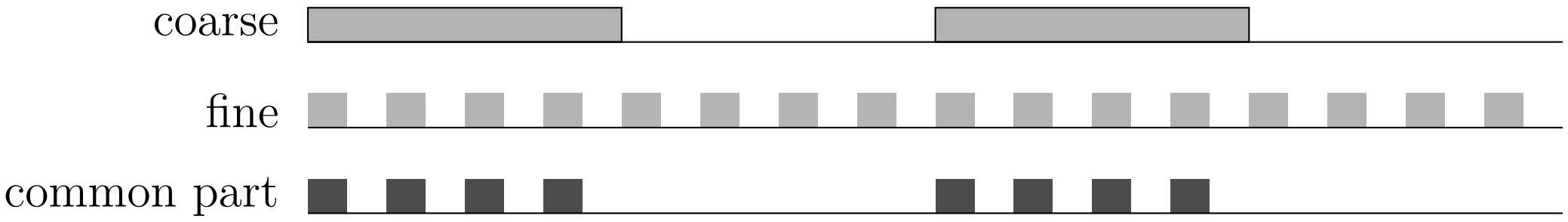
\begin{figure}[H]
\centering
\begin{tikzpicture}[x=11cm,y=0.75cm,line cap=butt]
  \foreach \a/\b in {0/0.25,0.5/0.75} {
    \fill[black!30] (\a,2) rectangle (\b,2.4);
    \draw[line width=0.4pt] (\a,2) rectangle (\b,2.4);
  }
  \foreach \j in {0,...,15} \fill[black!30] ({\j/16},1) rectangle ({\j/16+1/32},1.4);
  \foreach \j in {0,1,2,3,8,9,10,11} \fill[black!70] ({\j/16},0) rectangle ({\j/16+1/32},0.4);
  \foreach \y in {0,1,2} \draw[line width=0.4pt] (0,\y)--(1,\y);
  \node[left] at (-0.01,2.2) {coarse};
  \node[left] at (-0.01,1.2) {fine};
  \node[left] at (-0.01,0.2) {common part};
\end{tikzpicture}
\caption{Two sets on different scales. Each of them occupies one half of the segment, and their
common part one quarter.}
\label{fig:scales}
\end{figure}

It remains to make the two sets independent. For this we make all the divisions on different
scales. Of any two divisions, even if they belong to different branches of the tree, the
intervals of one must be much smaller than those of the other. Then the finer set is repeated many times inside every interval
of the coarser one, and occupies in it the same part as everywhere else
(Figure~\ref{fig:scales}). In a tree of infinite rank the scales can be chosen in this way.
If the length which we meet is close to a length which has already been used, we pass it
over and go farther along the tree. We lose some branchings, but there are as many of them
as we please.

\begin{figure}[H]
\centering
\begin{tikzpicture}[line cap=round,line join=round]
  \begin{scope}[x=1.55cm,y=4.8cm]
    \draw[->,line width=0.4pt] (0,0)--(3.5,0) node[below] {$k$};
    \foreach \k in {0,1,2,3} {
      \draw[densely dotted,line width=0.4pt] (\k,0)--(\k,1);
      \node[below] at (\k,-0.01) {$\k$};
    }
    \foreach \k/\n in {0/0,1/1,2/3}
      \foreach \j in {0,...,\n} {
        \pgfmathsetmacro{\yo}{(\j+0.5)/2^\k}
        \pgfmathsetmacro{\ya}{(2*\j+0.5)/2^(\k+1)}
        \pgfmathsetmacro{\yb}{(2*\j+1.5)/2^(\k+1)}
        \draw[line width=0.4pt] (\k,\yo)--(\k+1,\ya);
        \draw[line width=0.4pt] (\k,\yo)--(\k+1,\yb);
      }
    \foreach \k/\n in {0/0,1/1,2/3,3/7}
      \foreach \j in {0,...,\n}
        \fill (\k,{(\j+0.5)/2^\k}) circle (0.9pt);
    \draw[line width=1.3pt] (0,0.5)--(1,0.75)--(2,0.625);
    \fill (2,0.625) circle (2.6pt);
    \node[below=3pt,fill=white,inner sep=1pt] at (2,0.625) {$v$};
    \draw[<->,line width=0.5pt] (0,-0.17)--(2,-0.17);
    \node[below] at (1,-0.17) {the height of $v$};
  \end{scope}
  \begin{scope}[shift={(7.6cm,0)},x=5.2cm,y=4.8cm]
    \draw[->,line width=0.4pt] (-0.03,0)--(1.2,0) node[below] {$x$};
    \draw[->,line width=0.4pt] (0,-0.03)--(0,1.07) node[left] {$y$};
    \draw[densely dotted,line width=0.4pt] (1,0)--(1,1);
    \node[below] at (1,-0.01) {$1$};
    \node[below left] at (0,0) {$0$};
    \filldraw[fill=black!12,line width=0.9pt]
      (0,0)--(1,0.5)--(1,0.75)--(0,0.25)--cycle;
    \draw[line width=2.2pt,line cap=butt] (1,0.5)--(1,0.75);
    \node[right=2pt] at (1,0.625) {$I_v$};
    \node[right=2pt] at (1,0.47) {$\theta_v$};
    \fill (1,0.5) circle (1.6pt);
    \node[left] at (0,0.125) {$2^{-k}$};
    \node at (0.5,0.375) {$P_v$};
  \end{scope}
\end{tikzpicture}
\caption{A vertex $v$ of height $k=2$, its dyadic interval
$I_v=[\frac12,\frac34)$ and its parallelogram $P_v$. The slope of $P_v$ is
$\theta_v=\frac12$, the lower end of $I_v$.}
\label{fig:notation}
\end{figure}
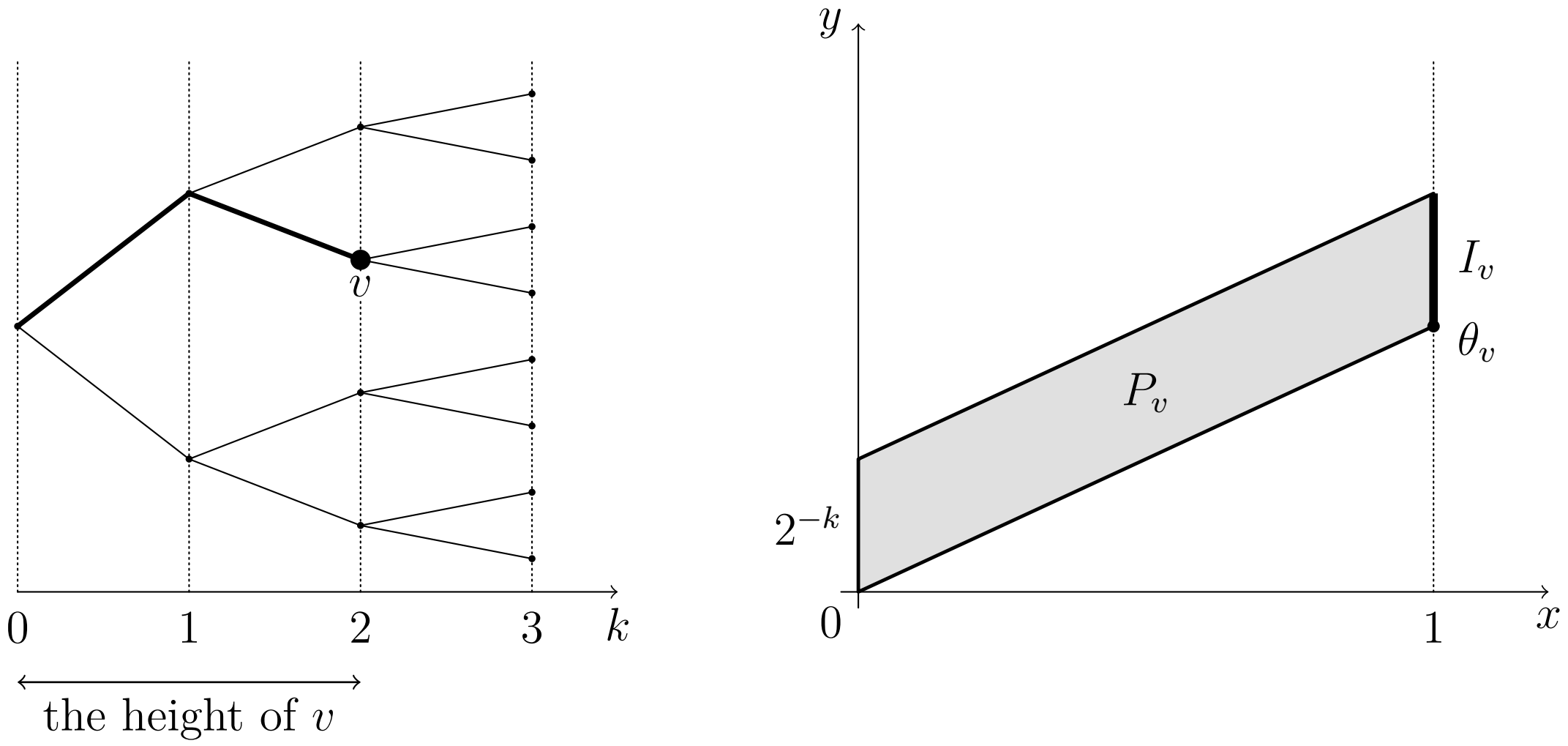

We now begin the proof. If a vertex $v$ lies on the vertical line with the number $k$, we say that its
\emph{height} is $k$. We denote by $P_v$ the dyadic parallelogram of the vertex
$v$, by $I_v$ its dyadic interval, and by $\theta_v$ the lower end of $I_v$, that
is, the slope of $P_v$ (Figure~\ref{fig:notation}).

If we cut the tree at a vertical line, there remains a finite tree, which we denote by $T$.
The rank of our tree is infinite, and so the order of the root in $T$ can be made as large as
we please. The order of a vertex will mean its order in $T$.

On the vertical line with the number $k$ there are $2^k$ vertices of the complete
binary tree. Some of them belong to $T$. We call two vertices on one line
\emph{adjacent} if there are no other vertices of the complete tree between them.

The following lemma separates two branches. Such a separation was made by Kroc, Lee and Pramanik
\cite[Proposition~6.1]{KLP}. We give a short proof for our case.

\begin{lemma}\label{lm:prune}
Let $v$ be a vertex of $T$ of order $m\ge2$. Then among its descendants in $T$
there are two vertices $v_0$ and $v_1$ which lie on one vertical line, have order
at least $m-2$, and are separated on this line by one or two vertices of the
complete tree.
\end{lemma}

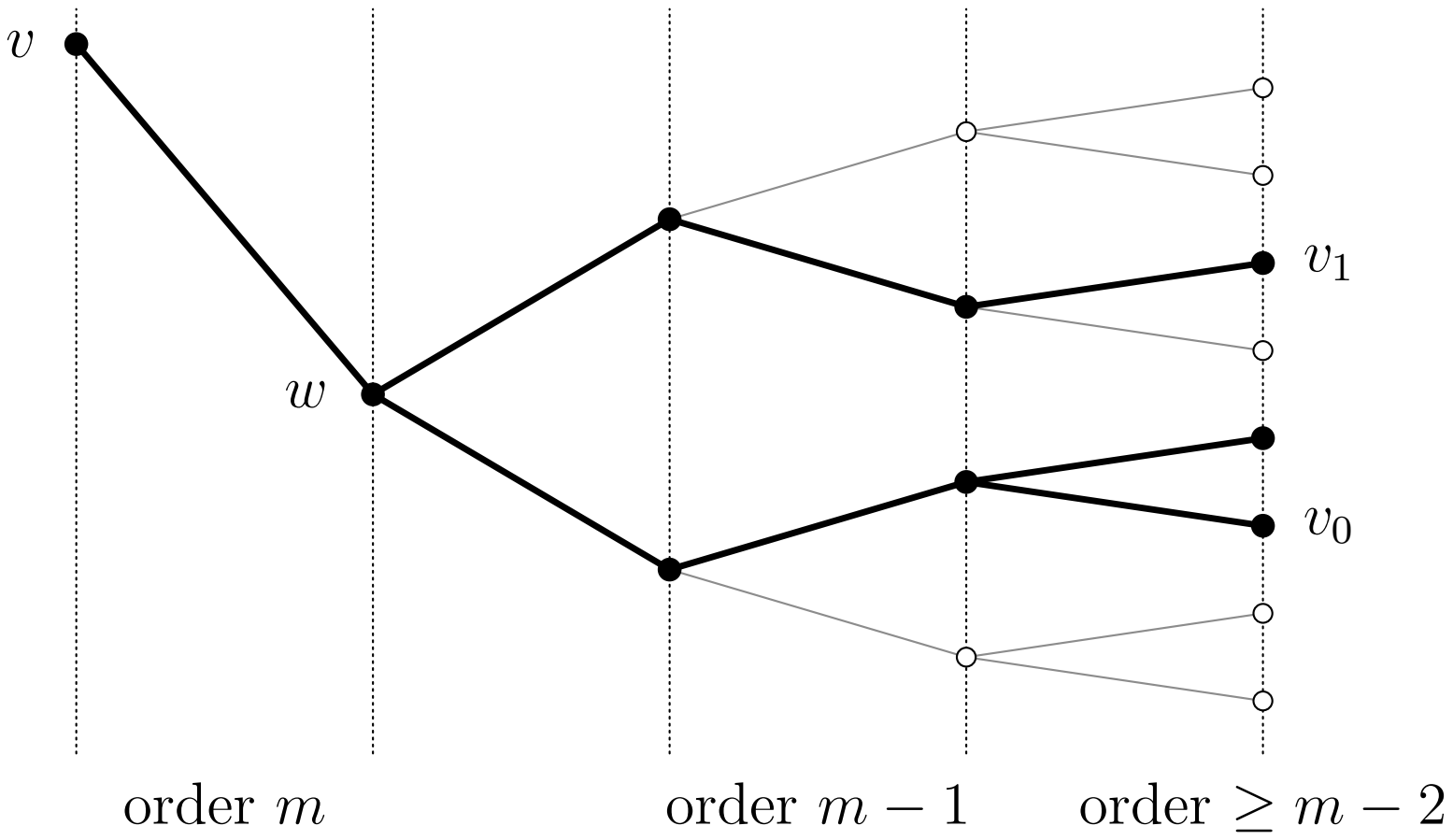
\begin{figure}[H]
\centering
\begin{tikzpicture}[x=2.1cm,y=0.62cm,line cap=round]
  \foreach \x in {0,1,2,3,4} \draw[densely dotted] (\x,-4.1)--(\x,4.4);
  \begin{scope}[black!45,line width=0.4pt]
    \draw (1,0)--(2,2) (1,0)--(2,-2);
    \foreach \y in {-2,2} {\draw (2,\y)--(3,\y+1); \draw (2,\y)--(3,\y-1);}
    \foreach \y in {-3,-1,1,3} {\draw (3,\y)--(4,\y+0.5); \draw (3,\y)--(4,\y-0.5);}
  \end{scope}
  \draw[line width=1.3pt] (0,4)--(1,0);
  \draw[line width=1.3pt] (1,0)--(2,2)--(3,1)--(4,1.5);
  \draw[line width=1.3pt] (1,0)--(2,-2)--(3,-1)--(4,-1.5);
  \draw[line width=1.3pt] (3,-1)--(4,-0.5);
  \foreach \p in {{(3,3)},{(3,-3)},{(4,0.5)},{(4,2.5)},{(4,3.5)},{(4,-2.5)},{(4,-3.5)}}
    \filldraw[fill=white,line width=0.4pt] \p circle (1.9pt);
  \foreach \p in {{(0,4)},{(1,0)},{(2,2)},{(2,-2)},{(3,1)},{(3,-1)},{(4,1.5)},{(4,-0.5)},{(4,-1.5)}}
    \fill \p circle (2.4pt);
  \node[left=4pt] at (0,4) {$v$};
  \node[left=5pt] at (1,0) {$w$};
  \node[right=4pt] at (4,1.5) {$v_1$};
  \node[right=4pt] at (4,-1.5) {$v_0$};
  \node[below] at (0.5,-4.2) {order $m$};
  \node[below] at (2.5,-4.2) {order $m-1$};
  \node[below] at (4,-4.2) {order $\ge m-2$};
\end{tikzpicture}
\caption{The choice of the vertices $v_0$ and $v_1$ after the vertex $v$. The black
vertices are those of the proof, the white ones are the other vertices of the complete
tree after $w$. On the third line from the left our two vertices are adjacent, and on
the fourth one also. On the last line there are two vertices between $v_0$ and $v_1$.}
\label{fig:prune}
\end{figure}

\begin{proof}
We go from $v$ to the right along vertices of order $m$ as long as it is possible.
We stop at a vertex $w$ with two direct descendants of order $m-1$. These two
descendants are adjacent.

From each of them we go to the right along vertices of order $m-1$. We follow the
two paths simultaneously, from one vertical line to the next. It may happen that
on some line our two vertices are for the first time not adjacent. Then we take
them for $v_0$ and $v_1$.

If this does not happen, we come to a line on which our two vertices are still
adjacent, but one of them has no direct descendant of order $m-1$. Then it has
two direct descendants of order $m-2$. The other vertex has at least one direct
descendant of order at least $m-2$. Among the children of order at least
$m-2$, of which there are at least three, we take the lowest one for $v_0$
and the highest one for $v_1$ (Figure~\ref{fig:prune}).

It remains to count the vertices between $v_0$ and $v_1$. In both cases our two
vertices on the previous line were adjacent. In the complete tree they have four
direct descendants, which follow one another on the next line. The vertices $v_0$
and $v_1$ are two of these four, and they are not adjacent. Hence there are one or
two vertices between them.
\end{proof}

The slopes of all the parallelograms whose vertices are descendants of $v$ lie in
$I_v$. Let $v_0$ and $v_1$ be the two vertices of Lemma~\ref{lm:prune}. Their intervals
have the same length; we denote it by $d$. Between them there is room for one or two
intervals of this length. Hence every slope in $I_{v_0}$ is smaller than every slope in
$I_{v_1}$, and their difference is at least $d$ and at most $4d$. This is all that we need
from the choice of the vertices.

Let $n\ge2$. Put
\begin{equation}\label{hs:tau}
  L=\lceil\log_2(64n^2)\rceil,\qquad\tau=2^{-L} .
\end{equation}
We shall apply Lemma~\ref{lm:prune} many times, but keep only some of the pairs which it gives. A
pair which we keep will be called a \emph{fork}. For a fork $v$ we denote its lower vertex by $v_0$ and its upper
vertex by $v_1$, their height by $k_v$, and the length of their intervals by
$d_v=2^{-k_v}$. The next forks are chosen among the descendants of $v_0$ and of $v_1$.
We say that they belong to the lower and to the upper branch of the fork $v$.

\begin{lemma}\label{hs:spacing}
We can arrange the selected forks in a full binary tree with exactly
$n$ forks on every path from its root to a last vertex, so that
\begin{equation}\label{hs:heights}
  k_v\ge3,\qquad|k_v-k_w|\ge L+1
\end{equation}
for any two different forks $v$ and $w$, also if they belong to different branches.
\end{lemma}

\begin{proof}
We need $2^n-1$ forks. Put $B=3+(2L+1)2^n$. The rank of the tree is infinite, and so we
can cut the tree at a vertical line in such a way that the order of the root in the finite tree $T$ which remains
is at least $2n(B+1)$.

We choose the forks one after another, beginning from the root. At each moment we forbid
the heights $0,1,2$ and all the heights which differ by at most $L$ from the height of some
fork already chosen. There are at most $B$ forbidden heights. Apply Lemma~\ref{lm:prune}.
If the height of the pair is not forbidden, we keep this pair. If it is
forbidden, we apply the lemma to the lower vertex of the pair, and so on. The heights
of these pairs increase, and therefore at least one of the first $B+1$ pairs has a height which is not forbidden.

Each application of the lemma decreases the order by at most two. So one fork costs at most
$2(B+1)$. The order of the root therefore suffices for $n$ successive
choices on each branch of the selected tree.
\end{proof}

After $n$ forks we come to $2^n$ vertices, which we call the \emph{last} ones. Each of them
lies on the path from the root to some marked vertex, or is marked itself. For every last
vertex we choose one such marked vertex, that is, a parallelogram of the basis. The slopes
of these $2^n$ parallelograms will be called the \emph{last slopes}.

For a fork $v$ put
\begin{equation}\label{hs:lengths}
  \ell_v=4d_v,\qquad q_v=\tau\ell_v .
\end{equation}
Let $\theta_{v,0}$ and $\theta_{v,1}$ be the smallest of the last slopes in the lower and
in the upper branch of $v$. Then
\begin{equation}\label{hs:slopes}
  \tfrac14\ell_v\le\theta_{v,1}-\theta_{v,0}\le\ell_v,\qquad
  0\le\omega-\theta_{v,i}\le q_v
\end{equation}
for every last slope $\omega$ of the branch $i$, $i=0,1$. The first estimate has been proved
above. To prove the second one, let $w$ be the next fork in this branch. All the last
slopes of the branch lie in the intervals of the two vertices of $w$ and differ by at most
$4d_w$, and by \eqref{hs:heights} $4d_w\le2^{-L-1}\ell_v<q_v$. If there is no next fork, the
branch has only one last slope.

Now we construct the set. To every point $t$ of the segment $[0,2)$ of the $y$-axis we assign
a slope $\omega(t)$. We begin with the first fork. At a fork $v$ we divide the axis into the intervals
$[j\ell_v,(j+1)\ell_v)$ with integers $j$. If the number $j$ of the interval which contains $t$
is even, we go into the lower branch, and if it is odd, into the upper one. After $n$
forks we come to a last slope, and this is $\omega(t)$.

The lengths $\ell_v$ are powers of two, and they decrease along every path. So each division
is a subdivision of the preceding one, and the function $\omega(t)$ is constant on the intervals of
length $\ell_v$, where $v$ is the last fork on the path of $t$. We call them the
\emph{last intervals}. From every point $(0,t)$ draw to the right the segment of slope
$\omega(t)$ up to the line $x=1$. Let $K$ be the union of these segments, and let
\[
  K_x=\{t+x\,\omega(t):0\le t<2\}
\]
be the vertical section of $K$ at the abscissa $x$. Thus $K$ consists of the parallelograms
which begin at the last intervals. We shall prove that
\begin{equation}\label{hs:profile}
  \frac1{2(1+nx)}\le|K_x|\le\frac{27}{1+nx},\qquad0\le x\le1 .
\end{equation}

Fix $x$. Let a point $(x,y)$ lie on the segment which begins at $(0,t)$ and has the last slope
$\omega=\omega(t)$. Then $t=y-x\omega$, and at every fork $v$ on the path to $\omega$ this
number lies in an interval with the right parity. We write this condition for one fork and
omit the index $v$. Put
\[
  P_i=\bigcup_{m\in\Z}\bigl[(2m+i)\ell,(2m+i+1)\ell\bigr),\qquad i=0,1 .
\]
If the path goes into the branch $i$, the condition is $y\in P_i+x\omega$.

This condition depends on the slope $\omega$, and in one branch there are many last slopes.
But they differ very little. We replace the set $P_i+x\omega$ by one set
which is the same for the whole branch. Put
\begin{equation}\label{hs:A}
  b_i=q\lfloor x\theta_i/q\rfloor,\qquad A_i=P_i+b_i,\qquad i=0,1 .
\end{equation}
By \eqref{hs:slopes} $0\le x\omega-b_i<2q$ for all the last
slopes of the branch $i$. So the sets $P_i+x\omega$ and $A_i$ can differ only near the ends
of the intervals of which $A_i$ consists, namely on the set
\begin{equation}\label{hs:B}
  B_i=\bigcup_{m\in\Z}\bigl[b_i+m\ell,\ b_i+m\ell+2q\bigr) .
\end{equation}
It does not depend on $\omega$, and it is very thin.

The sets $A_i$ and $B_i$ have the period $2\ell$ and consist of whole intervals
$[jq,(j+1)q)$ with integers $j$. If a set $F$ has the period one, we denote by $[F]$ the
length of its part in $[0,1)$. Since $k_v\ge3$, the number $2\ell_v=2^{3-k_v}$ divides one. Hence
\begin{equation}\label{hs:half}
  [A_i]=\tfrac12,\qquad[B_i]=2\tau .
\end{equation}
The sets $A_0$ and $A_1$ have in one period the common length $b_1-b_0$, as in
Figure~\ref{fig:idea}; here $0\le b_1-b_0\le\ell$ by \eqref{hs:slopes}, because $\ell/q$ is an integer. The number
$b_1-b_0$ differs from $x(\theta_1-\theta_0)$ by less than $q$. So by \eqref{hs:slopes}
\begin{equation}\label{hs:overlap}
  c_v=[A_0\cap A_1]=\frac{b_1-b_0}{2\ell},\qquad
  \frac x8-\frac\tau2\le c_v\le\frac x2+\frac\tau2,\qquad0\le c_v\le\frac12 .
\end{equation}

The next lemma shows that different forks are independent.

\begin{lemma}\label{hs:grid}
For every fork $v$ let a set be given which has the period $2\ell_v$ and consists of whole intervals
$[jq_v,(j+1)q_v)$. Then the part of the segment $[0,1)$ which belongs to all these sets is
equal to the product of the parts which belong to each of them. Divide the forks into
groups, and for every group form one set by unions and intersections from such sets
belonging to its forks. For the sets formed in this way the same is true.
\end{lemma}

\begin{proof}
Arrange the forks so that the lengths $\ell_v$ decrease. If $w$ comes after $v$, then by
\eqref{hs:heights}
\[
  \frac{q_v}{2\ell_w}=2^{k_w-k_v-L-1}
\]
is an integer. So every interval $[jq_v,(j+1)q_v)$ contains a whole number of periods of the
set of $w$, and this set occupies in it the same part as everywhere else. We take the sets
one after another. The common part of the first sets consists of whole intervals of the last of them, and
the next set leaves the same part of each of these intervals. This proves the first
assertion.

To prove the second one, at every fork divide the period into parts, according to which of the given sets
contain a point. The first assertion is true for these parts. It
remains to add the lengths of all the combinations which belong to the sets in question.
\end{proof}

Let $F$ be the set of those $y$ for which there is a path such that $y$ lies in the sets $A_i$
of all its forks, where $i$ is the branch taken by the path. Let $\widetilde F$ be defined in the same way,
but with the exact sets $P_i+x\omega$, where $\omega$ is the last slope of the path. Both sets have
the period one. The second one gives the section $K_x$,
\begin{equation}\label{hs:bracket}
  \widetilde F\cap[1,2)\subset K_x\subset\widetilde F\cap[0,3).
\end{equation}
Indeed, let $y\in\widetilde F$ and $1\le y<2$. Take the path, its last slope $\omega$, and
$t=y-x\omega$. Since $0\le\omega<1$, we have $0\le t<2$, and the number $t$ has the right parity
at every fork of this path. Hence $\omega(t)=\omega$ and $y\in K_x$. The second inclusion is
obtained in the same way, if we take the path of the point $t$. So
\begin{equation}\label{hs:three}
  [\widetilde F]\le|K_x|\le3\,[\widetilde F] .
\end{equation}

We shall compute $[F]$. But first we show that $F$ and $\widetilde F$ almost coincide,
\begin{equation}\label{hs:errors}
  [F\setminus\widetilde F]+[\widetilde F\setminus F]\le4n\tau .
\end{equation}
Let $y$ belong to one of the two sets and not to the other. Take a path which is good for $y$ in the
set to which $y$ belongs, and go along it from the root to the first fork $v$ at which the two conditions, the exact one and the
replaced one, give different answers. Let this be the fork with the number $j+1$ on the path, and let $i$ be the branch which the path takes there. Then $y$
lies in the sets $A$ of the $j$ preceding forks and in the set $B_i$ of the fork $v$. By
Lemma~\ref{hs:grid} and \eqref{hs:half} the intersection of these sets
has measure $2^{-j}\cdot2\tau$ in a unit interval. This bounds the
measure of the points of first disagreement there. There are $2^j$
forks with the number $j+1$, and each has two branches. So these forks give together at most
$4\tau$, and it remains to add over $j=0,1,\dots,n-1$.

It is essential here that we add over the forks and not over the paths. There are $2^n$ paths, but
only a small part of the line comes to a distant fork.

\begin{lemma}\label{hs:section}
The estimate \eqref{hs:profile} is true for every $0\le x\le1$.
\end{lemma}

\begin{proof}
We go back from the last vertices to the root. For a last vertex let $F_v$ be
the whole line. For a fork $v$ let $F_0$ and $F_1$ be the sets already constructed for
its lower and its upper branch, and put
\begin{equation}\label{hs:recur}
  F_v=(A_0\cap F_0)\cup(A_1\cap F_1) .
\end{equation}
For the first fork we obtain the set $F$. Let $a=[F_0]$ and $b=[F_1]$. The fork
itself, its lower branch and its upper branch are three groups without common forks. By
Lemma~\ref{hs:grid}, \eqref{hs:half} and \eqref{hs:overlap}
\begin{equation}\label{hs:step}
  [F_v]=\tfrac12(a+b)-c_v\,ab .
\end{equation}
This is the formula which we have seen in the idea of the proof.

The right side does not decrease in $a$ and in $b$, because $c_v\le1/2$, and it decreases in
$c_v$. So if we replace all the numbers $c_v$ by one number $c$ which is not larger than any of them,
the result can only increase, and if $c$ is not smaller than any of them, it can only decrease. With one $c$
all the branches with the same number of forks have the same part, and we get the sequence
\begin{equation}\label{hs:u}
  u_0=1,\qquad u_{j+1}=u_j-cu_j^2 .
\end{equation}
Since $0<u_j\le1$ and $0\le c\le1/2$,
\[
  c\le\frac1{u_{j+1}}-\frac1{u_j}=\frac c{1-cu_j}\le2c .
\]
Therefore $1+cn\le1/u_n\le1+2cn$. By \eqref{hs:overlap} we may take
$c=\max(0,\,x/8-\tau/2)$ in the first case and $c=\min(1/2,\,x/2+\tau/2)$ in the second. Hence
\begin{equation}\label{hs:almost}
  \frac1{1+nx+n\tau}\le[F]\le\frac1{1+nx/8-n\tau/2} .
\end{equation}

By \eqref{hs:tau} $n\tau\le1/(64n)\le1/128$, and so $4n\tau(1+nx)\le3/32$. Multiply \eqref{hs:almost} by
$1+nx$. On the left we get at least $128/129$, and on the right at most $8$. By \eqref{hs:errors} we
may pass from $F$ to $\widetilde F$ and lose at most $3/32$, and by
\eqref{hs:three}
\[
  \frac12\le(1+nx)\,|K_x|\le27 .
\]
This is \eqref{hs:profile}.
\end{proof}

Now we can finish the proof. Let $E$ be the part of $K$ where $1/2\le x\le1$. Integrating
\eqref{hs:profile} over $0\le x\le1$ and over $1/2\le x\le1$, we get
\begin{equation}\label{hs:areas}
  |K|\ge\frac{\log(1+n)}{2n},\qquad
  |E|\le\frac{27}n\log\frac{1+n}{1+n/2}\le\frac{27\log2}n .
\end{equation}

Let $Q$ be a last interval with slope $\omega$. The marked parallelogram
of this slope and horizontal length one has vertical side $\delta\le d_v$,
where $v$ is the last fork on the corresponding path. Since $\delta$ and
$|Q|=4d_v$ are powers of two, we can divide $Q$ into intervals of
length $\delta$. From each of them we draw a translate of this
parallelogram. The finitely many parallelograms so obtained cover $K$
up to their boundaries and have their right halves in $E$. Hence
$M_{\mathcal B}\chi_E\ge1/2$ almost everywhere on $K$, and by \eqref{hs:areas}
\begin{equation}\label{hs:ratio}
  \frac{|K|}{|E|}\ge\frac{\log(1+n)}{54\log2} .
\end{equation}
This proves unboundedness on every $L^p$, $1\le p<\infty$.
For the original convex basis the same conclusion follows from the
pointwise comparison of the maximal operators in Section~\ref{sec:finite}.

The construction gives a little more. Fix $0<\alpha<1$ and take for $E$
the part of $K$ with $\eta\le x\le1$, where $0<\eta<1-\alpha$. Each of
the parallelograms just used has the fraction $1-\eta$ of its area in
$E$, and \eqref{hs:profile} gives $|E|\le(27/n)\log(1/\eta)$. Thus for
the dyadic basis the ratio $|\{M_{\mathcal B}\chi_E>\alpha\}|/|E|$ is
unbounded at every such $\alpha$.

In passing to convex sets the comparison of operators may lower the
level. To see why one level still suffices, we give the short argument
in the plane. The passage from one level to all levels for convex sets
in $\R^n$ is due to Hagelstein and Stokolos \cite[Theorem~1]{HST}.

Write $H(F)=\{M_{\mathcal B}\chi_F>\alpha\}$ for the original basis and
fix $\alpha<\alpha'<1$. Suppose $K\in\mathcal B$ and
$0<|F\cap K|\le\alpha|K|$. At almost every $z\in F\cap K$ the fraction
of $F$ in $z+t(K-z)$ tends to one as $t\downarrow0$. At $t=1$ it is
at most $\alpha$. By continuity we can choose a copy with fraction
$\alpha'$. By convexity it lies in $K$, and it also lies in $H(F)$.

Normalize $K$ by an affine map so that it contains the unit disc and
lies in a concentric disc of absolute radius $b$. For instance, send an
inscribed triangle of more than half the supremal area to a fixed
equilateral triangle of inradius one. Replacing one vertex at a time
shows that each barycentric coordinate of any point of $K$ has absolute
value at most two. Cover at least half
of $F\cap K$ by finitely many of the copies and select disjoint ones
in order of decreasing size. Enlarging the selected copies by $4b$
about the images of the centre of the unit disc covers the others. Thus their
total area is at least $c|F\cap K|$ with an absolute $c>0$.
Each adds the fraction $1-\alpha'$ of its area to $F$. Since
$F\subset H(F)$ up to a null set, we have
\[
 |H(F)\cap K|\ge\bigl(1+c(1-\alpha')\bigr)|F\cap K|.
\]
Starting with $|F\cap K|>\beta|K|$, $\beta>0$, we exceed the fraction
$\alpha$ in a number of steps depending only on $\alpha,\alpha'$ and
$\beta$. The next iterate contains $K$. Thus a bound for $|H(F)|/|F|$
gives a bound at every positive level. For infinite rank this contradicts
\eqref{hs:ratio} at the level given by the comparison of operators.
Consequently a bound at a single $\alpha$ implies finite rank and,
by Section~\ref{sec:finite}, boundedness on every $L^p$, $p>1$.

For a homothecy invariant density basis the ratios are bounded at
every positive level by the theorem of Busemann and Feller
\cite[Chapter~III, Theorem~1.2]{G}. We may use interiors throughout.
Indeed, a slightly larger homothetic copy about an interior point
contains the original set in its interior, and the averages converge
as the dilation factor decreases to one. Conversely, boundedness on
$L^p$, $1<p<\infty$, gives differentiation of $L^p$ by approximation,
and in particular the density property. Thus a homothecy invariant
basis of convex sets in the plane is a density basis if and only if
its rank is finite.

This answers the question of de Guzm\'an \cite[pp.~118--120]{G} about
the sequences of rectangles which, together with all their translates
and dilates, form a density basis.

\medskip
For the maximal operator over all rectangles with a side of slope in a
given set $\Omega$, our argument gives a deterministic proof of Bateman's
theorem \cite{B} in terms of the splitting number. As before, we may
suppose that $\Omega\subset[0,1)$. Take as our tree all the dyadic
subintervals of $[0,1)$ which meet $\Omega$.

Suppose first that the tree has infinite rank. For each last vertex $v$
choose the last slope in $I_v\cap\Omega$. The estimates \eqref{hs:slopes}
remain valid. Take again $E=K\cap\{1/2\le x\le1\}$. The right half
of each segment of $K$, extended to three times its length about its
midpoint, contains the whole segment.

Since $E$ is a finite union of parallelograms, we can take an open set
$U$ containing $\overline E$ with $|U|<2|E|$. For each last interval $Q$
take also the segments from its two endpoints with the slope chosen
for $Q$. Surround each right half by a thin open rectangle $R\subset U$
with the same midpoint and direction as the half segment and slightly
greater length. Tripling the length of $R$ about its centre and keeping
its width fixed, we obtain a rectangle $3R$ containing the whole segment.
By compactness, finitely many of the $3R$ cover $\overline K$. For this
family \eqref{hs:ratio} gives
\[
  \frac{|\bigcup 3R|}{|\bigcup R|}
  \ge \frac{|K|}{2|E|}\ge\frac{\log(1+n)}{108\log 2}.
\]
Thus $\Omega$ admits sets of Kakeya type in the sense of Bateman.
The maximal function of $\chi_{\bigcup R}$ is at least $1/3$ on
$\bigcup 3R$.

If the rank is finite, boundedness on $L^p$ for every $p>1$ follows
from Theorem~\ref{th:finite} below and the comparison with dyadic
parallelograms in the Introduction. If the prescribed slope is that
of a short side, we first rotate the plane by a right angle.

On every infinite path of a tree of finite rank the rank of the
vertices is eventually constant. From then on the path is unique,
since at most one child can have the rank of its parent. Thus there
are at most countably many infinite paths. In particular, the tree
of the middle-thirds Cantor set has infinite rank and the corresponding
maximal operator is unbounded on $L^p$
for every $1\le p<\infty$. This was proved by Bateman and Katz \cite{BK}.
Their probabilistic construction gives a better estimate in terms of
the eccentricity.

\section[The basis of Str\"omberg and the theorem of Nagel, Stein and Wainger]{The basis of Str\"omberg and a geometric proof of
the theorem of Nagel, Stein and Wainger}\label{sec:lac}

Figure~\ref{fig:rankone} shows the dyadic model. In this section $M$
is the maximal operator over all rectangles with a side of slope
$2^{-j}$ for some $j\ge0$. Hagelstein \cite{H} calls it the lacunary
maximal operator.

Hagelstein asks \cite[Definition~3 and Problem~3]{H2} for the sharp weak
type estimate for this operator. The answer is the following.

\begin{theorem}\label{main}
There is an absolute constant $C$ such that
\begin{equation}\label{endpoint}
  |\{x:Mf(x)>\alpha\}|\le C\int_{\mathbb R^2}
  \frac{|f|}\alpha\Bigl(\log\Bigl(2+\frac{|f|}\alpha\Bigr)\Bigr)^2,
  \qquad\alpha>0 .
\end{equation}
\end{theorem}

\begin{proof}
We first explain the idea. Let $f$ be nonnegative, and let us look for the set where
$Mf$ is greater than one. Every point of this set lies in a rectangle on which the
average of $f$ is greater than one. After a right angle rotation if needed,
the long side has one of the given slopes. The rectangle then fits into
a parallelogram of that slope with two vertical sides and comparable area. Such
parallelograms are more convenient. If the slope is fixed, a suitable change of the
vertical coordinate turns all of them at once into ordinary rectangles, and vertical
lines remain vertical. By a fixed rescaling of $f$ we can work at level
one for these parallelograms.

So for one slope the problem reduces to the strong maximal theorem in
oblique coordinates. The difficulty is that there are infinitely many slopes. If we take
the known estimate for each of them and add, we obtain infinity. For every slope we need
an estimate of a kind which can be added.

We begin, as C\'ordoba and R.~Fefferman did \cite[Appendix~II]{G}, with a selection. Fix the slope and go
through the parallelograms from the long ones to the short ones. We keep a parallelogram
if it is not covered too much by those which are already kept. The rejected ones are not
lost. They lie where the covering is already dense, and the area of the union of all the
parallelograms is at most a constant times the sum of the areas of those which we have
kept.

The kept parallelograms overlap little. There are points which are covered many times, but
there are very few of them, and their share decreases exponentially with the number of
the coverings. Let us call the \emph{count} the function which is equal at every point to the number of
the kept parallelograms containing it. We may enlarge the original parallelograms
in making the selection. We keep a fixed lower bound for their averages.
So the integral of $f$ against the count controls the sum of their areas.
This is the integral which we shall estimate, for every slope its own.

Now we have to understand what the oblique parallelograms add to the ordinary
rectangles. We apply the strong maximal theorem once, to the rectangles with sides
parallel to the axes, and throw away the points where the average over some of them is
not small. The measure of the set thrown away is estimated, and the set is the same for
all slopes, so that there is nothing to add here.

Take a selected parallelogram which is not contained in this set. Its own average is
bounded below by a fixed positive number, while the average over every ordinary rectangle through one of its remaining points is very
small. It follows at once that the parallelogram is thin. Its vertical side is much
shorter than the height to which it rises. Otherwise it would occupy a considerable part
of an ordinary rectangle, and the average there would not be small either.
The mean of $f$ on the thin strip is therefore much larger than its mean
on the surrounding rectangle. A function which depends only on the abscissa,
or only on the ordinate, cannot behave in this way. These are the oscillations
which we want to separate and to measure.

The oscillations have to be looked for on every scale separately. So we shall look at the
count as if from far away, and come nearer step by step. Let us average it along the
vertical over distances of order $t$. When $t$ is very large, the thin parallelograms
cannot be seen at all. When $t$ decreases, the details appear, and in the limit we have
the count itself. Hence our integral is equal to the sum of the changes which take place
each time the scale is halved.

The changes are of two kinds. First, new parallelograms appear on some scales. We do not
put in a parallelogram at once, but only when $t$ has become a small fraction of the
height to which it rises, while it is still at least as large as its vertical side. At this
moment the parallelogram is spread over the height $t$, and almost everything that is
spread lies in an ordinary rectangle, where the average of $f$ is small, as we know. So
putting in a parallelogram costs only a small part of its area. All these costs together
are a small part of the sum of the areas, and in the end they can be moved to the left
side. Secondly, the parallelograms which have already been put in change their
appearance as the picture becomes sharper. This is the main part.

The count may be very large on a small set. We multiply it by a small
constant, average its exponential and take the logarithm. We average
once more after taking the logarithm. The selection
ensures that this exponential is bounded in the mean.

What averages shall we take? If we use a single interval, moving it even
a little may bring in a very large value from just outside. We use a
succession of interval averages. Average four times at the same length.
Do this at the given length, twice that length, four times that length,
and so on, adding the results with weights one half, one quarter, one
eighth, and so on. In this way a shift by the scale changes the
average of a positive function by at most a fixed factor. And we form
each coarser average from the preceding one, so that there is an exact
identity between successive scales.

Let us see now what happens when the scale is halved. The logarithm of an average is
at least as large as the average of the logarithm, and they are equal only if the function which we
average is constant. Their difference shows how strongly our logarithm oscillates on the
given scale. On an interval of the given scale these oscillations are bounded, so the difference is at least a positive
constant times their mean square. When we write down the change of our integral, this difference enters with the
sign minus. This is our reserve.

Besides it there is one more term, a linear one. It is the difference of two averages of the
logarithm, taken on neighbouring scales. Its sign is not known, and it has to be
estimated. All that follows serves to pay for this linear term from the reserve. But
the reserve is quadratic and the term is linear, so that the reserve alone is not
enough. Something will remain which depends on the function $f$ itself, and it is
important that this remainder can be added over the slopes.

Here the slope plays its part. Away from the ends, moving along the
parallelogram does not change its contribution to the count. We let
the contribution decrease linearly to zero at the ends. Since the scale
is already small compared to the length when we put the parallelogram
in, the resulting error is small.

One can pass from one line to a neighbouring one by moving a little
upwards, or by moving sideways, and then much farther if the slope is
small. For the logarithm the two moves have the same effect up to the
error just described. For $f$ they are quite different. We arrange our
averages so that each move gives the difference of the means over the
two halves of an interval. Indeed, averaging twice over an interval gives
a triangular weight. Its derivative has opposite signs on the two halves.
We use two such triangles. A change of variables then gives the mixed
difference of $f$. Divide a rectangle into four equal parts. Add the means
on two opposite parts and subtract those on the other two. If the function
depends on one variable only, this difference is zero.

Now the linear term contains a product of two factors, the oscillation of the logarithm
and the mixed difference of $f$. We separate them by the Cauchy--Schwarz inequality. The
oscillation of the logarithm then enters with its square, and the reserve absorbs it.
There remains the square of the mixed difference divided by the mean of
$f$ plus a small constant on the same rectangle. This denominator appears
because we average the logarithm over the moves with this very weight.
The constant leaves the mixed differences unchanged and makes the sum
converge even on rectangles of arbitrarily large area. What matters is that the count has
disappeared. There remains a quantity which depends only on $f$ and on the rectangles of one
definite shape.

It remains to add over the slopes. The ratio of the sides of the rectangle on which the
mixed difference is taken is equal to the slope. So rectangles of different shapes
correspond to different slopes, and no rectangle enters the sum more than a bounded number
of times. Therefore it is enough to estimate the sum over all rectangles at once, of all
sizes and all shapes.

If we did not divide by the average, and if the integral of $f^2$ stood on the right, this would
be simply the orthogonality of the Haar functions of two variables. With the division its
place is taken by a convexity inequality on a segment, which is added over all lengths. We apply it
twice, first along the vertical lines and then along the horizontal ones. Each of the two
costs one logarithm, and together they give two.
This is the origin of the square of the logarithm in the theorem. Finally, we move to the left
side the small part of the sum of the areas which was collected when the parallelograms
were put in, and the theorem is proved.

\bigskip

It is convenient to write $\Phi(v)=v(1+\log^+v)^2$ for $v>0$ and $\Phi(0)=0$.
This function is comparable with $v(\log(2+v))^2$, so that the integral in
\eqref{endpoint} may be replaced by $\int\Phi(|f|/\alpha)$.

Put $\omega=1$ on $[-1,0)$, $\omega=-1$ on $[0,1)$ and $\omega=0$
elsewhere. For a nonzero vector $e$ and $s>0$ write
\[
 A_s^e f(P)=\frac12\int_{-1}^1 f(P+sue)\dd u,\qquad
 D_s^e f(P)=\frac12\int_{-1}^1 \omega(u) f(P+sue)\dd u.
\]
The first is the mean of $f$ over the segment from $P-se$ to $P+se$,
of half length $s\|e\|$. The second is one half of the difference
of the means over its two halves. We write
$A_s^x$, $D_s^x$ and $A_r^y$, $D_r^y$ for the directions of the axes.

Take a box with the centre $P$ and the half sides $s$ and $r$, and cut it into
four equal boxes. The number $D_s^xD_r^yf(P)$ is formed from the four means: those of two opposite boxes
are added, the two others are subtracted, and the result is divided by four. It is
zero if $f$ is a function of $x$ plus a function of $y$. It measures
what remains of $f$ on this box after its averages in $x$ and its averages
in $y$ are taken away.

We want to add the squares of these numbers over the boxes of all sizes and all shapes, divided by the
means of $f$. It is enough to do it on a line. Let $h\ge1$ be an integer and $d>0$. For
$z\ge d$ and $0\le j\le h$ put
\begin{equation}\label{Hj}
 \Lambda(z)=h+3+\log\frac zd,\qquad
 H_j(p,z)=\frac{p^2\Lambda(z)^j}{z},\qquad
 \mathcal H_j(G,F)=\int_{\R^2}H_j(G,F).
\end{equation}
In this section $h=2$. In the next one we shall need all $h$.

\begin{lemma}\label{one}
Let $G$ be a bounded function of bounded support, $F$ a bounded function, $F\ge d$, and let $e\ne0$ be a
vector. Then for $1\le j\le h$
\begin{equation}\label{oneline}
 \sum_{s}\mathcal H_{j-1}(D_s^eG,A_s^eF)\le C_h\,\mathcal H_j(G,F),
\end{equation}
where $s$ runs over all powers of two.
\end{lemma}

So all the differences along one direction cost one logarithm. The function $G$ may change its sign,
and it need not be connected with $F$. Because of this the lemma can be applied several times, each time
to the differences which have already been formed.

\begin{proof}[Proof of Lemma~\ref{one}]
The function $H_j$ is convex, and we need to know how much. Write $\Lambda=\Lambda(z)$ and $r=pb/z$. The second derivative of
$H_j$ in the direction $(a,b)$ is equal to
\begin{equation}\label{bend}
 \frac{\Lambda^j}z\left[2\Bigl(a-\Bigl(1-\frac j\Lambda\Bigr)r\Bigr)^2+
 \frac{j(\Lambda-j-1)}{\Lambda^2}\,r^2\right]\ge c_h\frac{\Lambda^{j-1}}z\,a^2 .
\end{equation}
The last estimate is true because $\Lambda\ge h+3$: the coefficient of $r^2$ is at least
$c_h/\Lambda$, and $a^2$ is at most twice the sum of the squares of $a-(1-j/\Lambda)r$ and of $r$.

Take two points $(p_0,z_0)$ and $(p_1,z_1)$, and let $(\bar p,\bar z)$ be the middle of the segment which
joins them. On this segment $z\le2\bar z$, and the function $\Lambda(z)^{j-1}/z$ decreases. Integrating \eqref{bend}
along the segment, we get
\begin{equation}\label{middle}
 \frac{H_j(p_0,z_0)+H_j(p_1,z_1)}2-H_j(\bar p,\bar z)\ge
 c_h\,H_{j-1}\Bigl(\frac{p_0-p_1}2,\bar z\Bigr).
\end{equation}

Apply this to the means of $G$ and $F$ over the two halves of the segment
from $P-se$ to $P+se$. The middle point is formed by the means over the
whole segment, and the half
difference is $D_s^eG(P)$. Integrate in $P$. The means over the halves have the centres $P\pm\frac s2e$, and
a translation does not change the integral. Hence
\[
 c_h\,\mathcal H_{j-1}(D_s^eG,A_s^eF)\le
 \mathcal H_j(A_{s/2}^eG,A_{s/2}^eF)-\mathcal H_j(A_s^eG,A_s^eF).
\]
When we add over the powers of two from a smallest one to a largest one, only two terms remain on the right. At the largest length a
nonnegative number is subtracted. At the smallest one the integral is at most $\mathcal H_j(G,F)$, since $H_j$ is
convex.
\end{proof}

Let now $f\ge0$ be bounded and of bounded support, and $g=d+f$. Take $h=2$ and apply the lemma
twice. First let $G=f$, $F=g$, $j=2$, and let the direction be vertical. Then for every $r$ let
$G=D_r^yf$, $F=A_r^yg$, $j=1$, and let the direction be horizontal. We obtain
\begin{equation}\label{energyest}
 \sum_{s,r}\int_{\R^2}\frac{|D_s^xD_r^yf|^2}{A_s^xA_r^yg}
 \le C\int_{\R^2}f\Bigl(1+\log^+\frac fd\Bigr)^2 ,
\end{equation}
where $s$ and $r$ run over all powers of two. Indeed, the right side of the first inequality is
$C\int f^2\Lambda(g)^2/g$, and $f\le g$.

We see where the square of the logarithm comes from: the sum over the vertical lengths costs one logarithm, and
the sum over the horizontal lengths another one.

The constant $d$ in the denominator is needed. For the characteristic function of a unit square and $d=0$ every pair of
large lengths $s$, $r$ would contribute a number of order one, and the sum would be infinite.

\bigskip

Now fix the slope. Among the parallelograms of this
slope on which the average of $f$ exceeds one we choose a family
$\mathcal S$ with two properties. The area covered by all these parallelograms is at most a
constant times the sum of the areas of the chosen ones. And the chosen
ones overlap little: on almost every vertical line the number of the
chosen parallelograms through a point is exponentially integrable over
the union of the chosen ones on this line. This is a dyadic version of
the selection of C\'ordoba and R.~Fefferman \cite[Appendix~II]{G}.

Before the selection we throw away the set where the strong maximal
function of $f$ exceeds a small number $\eta$. This set is paid for once,
for all slopes. A parallelogram which is not inside it must be thin: its
vertical side is much shorter than its horizontal length.

Instead of the rectangles we consider parallelograms. Let $\PP$ be the collection of
all parallelograms with two vertical sides and two sides of slope $2^{-j}$, $j\ge0$, or
of slope $0$, and let $M_{\PP}$ be the maximal operator over them. At the end of the
proof we return to the rectangles.

We prove the estimate for $M_{\PP}$ at level one for bounded
nonnegative $f$ of bounded support. Here $\ms$ uses all axis-parallel rectangles
and $\eta>0$ is a small absolute number. The elementary bound
\begin{equation}\label{strong}
 |\{\ms f>\eta\}|\le C_\eta\int f(1+\log^+ f)
\end{equation}
follows by applying the two one-dimensional maximal operators in
succession. Indeed, the one-dimensional estimate at level $a$ is
at most $(6/a)\int_{\{f>a/2\}}f$, by taking disjoint intervals
whose triples cover a given compact subset of the level set.
Use this estimate for the second operator and integrate the
distribution of the first above $\eta/2$.

Fix $\theta=2^{-j}$. Change $y$ to $y/\theta$ and denote the
resulting function $f(x,\theta y)$ for now by $f$.
The new parallelograms have slope one. Write $z=y-x$ and
$R=I\times J$ in the coordinates $(x,z)$, $X_R=|I|$, $V_R=|J|$.
Area is unchanged by the shear. The strong maximal operator in
\eqref{strong} is still taken in $(x,y)$. For an interval $I$ let
$aI$ mean its concentric dilate, and write $I/2$ for the middle half.
Put $f^\sharp(x,z)=f(x,x+z)$.

Consider any finite collection of original parallelograms with
average greater than one, each containing a point where $\ms f\le\eta$.
Use the three nested grids with endpoints $2^k(m+(-1)^k a/3)$,
$m\in\Z$, $a=0,1,2$. Every interval fits into the middle half of a grid
interval of length between eight and sixteen times its own. Indeed at
such a scale a centre is within one sixth of the new length of the
original midpoint, and $1/6+1/16<1/4$.

For each of our parallelograms take, in the sheared coordinates, a
containing dyadic rectangle $R=I\times J$ of greatest area satisfying
the first inequality below, with $c_0=16^{-2}$. Maximize over all nine
pairs of grids. There is a candidate by the preceding observation, and
the areas are powers of two bounded by $\|f\|_1/c_0$. We have
\begin{equation}\label{props}
 \int_{(I/2)\times J} f(x,x+z)\dd x\dd z\ge c_0 |R|,\qquad
 \int_{aI\times bJ} f(x,x+z)\dd x\dd z\le ab |R|\quad(a,b\ge1).
\end{equation}
Indeed, if the second inequality failed, enclosing $aI\times bJ$ by
the same rule would give a larger candidate. Work separately with each
pair of grids and remove repetitions.
Each rectangle contains a point where $\ms f\le\eta$, so
$c_0 X_R V_R\le \eta X_R(X_R+V_R)$ by the axis-parallel hull.
In particular $V_R\le 2\eta X_R/c_0$ when $\eta\le c_0/2$.

Take the rectangles in order of decreasing $X_R$, and for ties
in order of decreasing $V_R$. Keep $R$ if at most half of it is
covered by earlier kept rectangles. Call the family kept $\mathcal S$.
Every discarded rectangle lies, up to null sets, in the vertical
maximal enlargement at level $1/3$ of the union of $\mathcal S$.
Indeed, each earlier horizontal interval meeting its interior
contains its horizontal interval. The whole area to be estimated
is therefore at most $C\sum_{\mathcal S}|R|$.

At almost every fixed $x$, the active intervals $J$ with $x\in I$
are distinct. A later one meeting an earlier one must properly
contain it. In each $J$ its proper selected descendants cover at
most half of $J$. Consequently, for a sufficiently small fixed
$\gamma>0$,
\begin{equation}\label{tree}
 \int_{J_0}\exp\left(\gamma\sum_{J\subseteq J_0}\ind_J\right)
 \le C|J_0|
\end{equation}
for each selected $J_0$ on this line. Indeed, at depth $k$ below
$J_0$ the total length is at most $2^{-k}|J_0|$.
The assertion holds also for any initial part of the selection.
\par
Let $\beta_I$ be one on the middle half of $I$, zero off $I$, and
linear in between. Thus $|\beta_I'|\le4/|I|$ almost everywhere.
For any initial part $\mathcal A$ of $\mathcal S$ put
\[
 h_{\mathcal A}(x,z)=\gamma\sum_{R\in\mathcal A}
              \beta_I(x)\ind_J(z).
\]
In particular $\int f(x,x+z)h_{\mathcal S}(x,z)\dd x\dd z
\ge\gamma c_0\sum_{\mathcal S}|R|$.

\bigskip

The total area of the selected parallelograms is thus at most a constant
times the integral of $f$ against the count $h_{\mathcal S}$. A bound
of this integral by $C\int f$, for each slope separately, would not help:
such bounds cannot be added over infinitely many slopes. We need an
estimate that can be added. The answer
is a small multiple of the same total
area, plus the sum \eqref{energyest} taken over the
boxes whose shape belongs to this slope.

\bigskip

Put $g=d+f$ with a small constant $d>0$; it is enough to bound the integral of $g$
against the count. We do not look at the count at once. We replace it by a function $U_t$, the count seen at
the vertical scale $t$, and let $t$ decrease to zero through the powers of
two. The rectangles are also put in gradually: a rectangle enters when $t$
is a small fraction $\delta$ of its horizontal length. At the largest
scales there are no rectangles, and $U_t=0$. As $t\to0$, $U_t$ becomes the count itself.
So the integral we want is the sum of the changes of $\int gU_t$
from each scale to the next.

The function $U_t$ is made in three steps: average the exponential of the count over the
vertical distance $t$, take the logarithm, average once more. The
logarithm is there for the following reason. The count may be very
large on a very small set. But the logarithm of the averaged exponential changes by at most a
constant over a vertical distance $t$, whatever the count is.

There are two kinds of change. One comes from the new rectangles; it is
cheap, and it is estimated first. The other comes from halving the scale
with the same rectangles. It is the main step of the proof.

Now we choose the averages. We need three properties. A further averaging
must take us exactly from one scale to the next. A shift by the scale must
change the kernel by at most a bounded factor; this is why the logarithm cannot change much. And the difference of two
neighbouring averages must contain the two signs $\omega$ of the differences $D_s^x$ and $D_s^y$. Write
$k_t(z)=t^{-1}k(z/t)$ for a dilated kernel, and use the same letter for
convolution in $z$. Set
\[
 \chi=\ind_{[-1/2,1/2]},\quad \kappa=\chi*\chi=(1-|z|)_+,\quad
 \rho=\kappa*\kappa,\qquad
 b=\sum_{l\ge0}2^{-l-1}\rho_{2^l}.
\]
Thus $\rho_t$ takes four successive interval means. Its two tent factors
satisfy $\kappa'=\omega$ almost everywhere. One factor will give the
horizontal difference and the other the vertical one.

Fix a smallest dyadic length $\epsilon>0$. From now on $t$ runs over
dyadic lengths at least $\epsilon$. Form the averages from the finest scale up by
\[
 P_\epsilon=b_\epsilon,\qquad P_{2t}=b_t P_t,\quad t\ge\epsilon .
\]
The kernels $p_t$ of $P_t$ satisfy uniformly in $\epsilon$
\begin{equation}\label{averages}
 p_t(z)\asymp b_t(z)\asymp t/(t+|z|)^2 .
\end{equation}
For $b_t$ this follows by summing the geometric series, since $\rho$
is bounded, of bounded support and bounded below on $[-1/2,1/2]$.
For $p_t$ propagate the bound $p_t(z)\le M t/|z|^2$. In
$\int b_t(y)p_t(z-y)\dd y$ the part with $|y|\ge |z|/5$ is at most
$Ct/|z|^2$, the rest at most $(25/16)M t/|z|^2$. Since $25/16<2$,
a fixed large $M$ suffices. Also $p_{2t}\le\|b_t\|_\infty\le C/t$.
The upper bound puts at least half the mass of $p_t$ in $[-C't,C't]$.
Integrating $b_t(z-y)$ there against $p_t(y)$ proves the lower bound.

For $g=d+f$, $0<d\le1$, we shall telescope the integral of $g^\sharp$
against
\[
 L_t^{\mathcal A}=\log P_t e^{h_{\mathcal A}},\qquad
 U_t^{\mathcal A}=\rho_t L_t^{\mathcal A},
\]
using $U_t^{\mathcal A}$ as the test function. These integrals are finite
since $0\le L_t^{\mathcal A}\le P_t(e^{h_{\mathcal A}}-1)$.

We record two consequences of the selection. With $W_{t,J}=P_t\ind_{3J}$,
\begin{align}
 0\le L_t^{\mathcal A}-L_t^{\mathcal A\setminus\{R\}}
 &\le C\ind_I W_{t,J}\quad
      \text{if $R$ is last in $\mathcal A$},\label{insert}\\
 |\partial_x L_t^{\mathcal A}(x,z)|
 &\le C\sum_{R\in\mathcal A}\frac{\ind_I(x)}{X_R}W_{t,J}(z).
 \label{xder}
\end{align}
We differentiate in $x$ almost everywhere, holding $z$ fixed. To prove \eqref{insert}, on a line
with $x\in I$ the new $J$ is maximal among the intersecting intervals.
The change of the logarithm is at most $\gamma$ and at most
$C P_t(\ind_J e^{h_{\mathcal A}})$ since the old average is at least one.
For $z\in2J$ and $t\le |J|$, $W_{t,J}\ge c$. Otherwise the kernel
on $J$ is comparable to its mean there, and \eqref{tree} suffices.
For \eqref{xder}, partition the union at the given $x$ into maximal
vertical intervals $J_0$ of $\mathcal A$. At any point of $J_0$
the horizontal lengths of the contributing rectangles are distinct
powers of two, all at least $X_{R_0}$, where $R_0=I_0\times J_0$.
This follows from the tie rule and the order of selection.
Thus $|\partial_x h_{\mathcal A}|\le C/X_{R_0}$ there.
In the logarithmic derivative, the quotient
$P_t(\ind_{J_0} e^{h_{\mathcal A}})/P_t e^{h_{\mathcal A}}$
is at most one. Away from $2J_0$, or for $t>|J_0|$, use
\eqref{tree} as before. This proves \eqref{xder}.

For any fixed $A\ge1$ write $B_s^z$ for averaging over $[-As,As]$
in $z$. The following integral bounds explain the choice of the
enlargements in \eqref{props}. We have
\begin{align}
 \int g^\sharp(x,z)\ind_{aI}(x)B_s^z W_{t,J}(z)\dd x\dd z
     &\le C_{a,A}|R|,\qquad a\ge1,\quad s\ge t,\label{enlarged}\\
 \int g^\sharp(x,z)\ind_I(x)\rho_t W_{t,J}(z)\dd x\dd z
     &\le C(d+\eta/\delta)|R|,
 \quad t=\delta X_R,\quad V_R\le t\le X_R.\label{entry}
\end{align}
For \eqref{enlarged} put $b=\max(V_R,s)$.
The kernel after averaging is bounded by
$C_A (V_R/b)(1+|z-c_J|/b)^{-2}$, where $c_J$ is the centre of $J$.
This follows by its integral and supremum for $|z-c_J|\le (2A+4)b$
and by \eqref{averages} farther out. Sum \eqref{props} on
intervals about $c_J$ of lengths comparable to $2^k b$, $k\ge0$.
For \eqref{entry} use the same bound with $b=t$. The integral of
$f^\sharp$ on $I$ times each such interval is at most
$C\eta X_R(X_R+2^k t)$ by taking the axis-parallel hull through
the good point. The constant part contributes $3d|R|$.

Choose $\delta=2^{-m}$, $m$ a large positive integer, and
$2\eta/c_0\le\delta$. At each dyadic scale $t$ let
$\mathcal A_t$ consist of the selected rectangles with $\delta X_R\ge t$.
On decreasing the scale from $2t$ to $t$, insert the new rectangles
at scale $t$, in their original order. Equations \eqref{insert}
and \eqref{entry} bound the sum of all insertion costs, integrated
against $g^\sharp$, by $C(d+\eta/\delta)\sum_{\mathcal S}|R|$.

We come to the main step. The scale is halved, and the family
$\mathcal A=\mathcal A_{2t}$ is fixed. The change of $U$
splits into two terms; this is the identity \eqref{identity}. The first
term, $Q_tL$, is linear in $L$. The second term, $-N$, is not positive.
It comes from the inequality between the logarithm of an average and the
average of a logarithm, and it controls the oscillation of $L$ at the
scale $t$ and at all larger scales; this is \eqref{oscillation}. So we
may spend $N$: every bound for the linear term in
which the oscillation of $L$ appears can be paid for by it, provided that
the total coefficient of $N$ is less than one.

Suppress the superscript and put
\[
 L=L_t,\quad Y=\log(b_t e^L)-b_t L,\quad N=\rho_{2t}Y,\quad
 Q_t=\rho_t-\rho_{2t} b_t .
\]
Since $P_{2t}=b_tP_t$,
\begin{equation}\label{identity}
 U_t-U_{2t}=Q_t L-N,\qquad N\ge0.
\end{equation}
The subtracted term controls the oscillation of $L$. For $s=2^lt$,
$l\ge0$, let $O_s(L;x,z)$ denote the variance of $L(x,\cdot)$ on
$[z-As,z+As]$, with any fixed $A\ge1$. Then
\begin{equation}\label{oscillation}
 O_s(L;x,z)\le C_A(1+l)2^l N(x,z).
\end{equation}
Indeed, for $|z'-z|\le t$ put $a=\log b_t e^L(x,z')$. On this interval
of radius $As$, $|L(x,v)-a|\le C_A(1+l)$ by comparing
$p_t(v-\cdot)$ with $p_{2t}(z'-\cdot)$ in \eqref{averages}.
Now
\[
 Y(x,z')=\int b_t(z'-v)
       \big(e^{L(x,v)-a}-1-(L(x,v)-a)\big)\dd v.
\]
Use $e^u-1-u\ge c u^2/(1+|u|)$ and $b_t(z'-v)\ge c_A t/s^2$ there.
The mean squared distance to $a$ bounds the variance. Average in $z'$
using $\rho_{2t}(z-z')\ge c/t$ for $|z'-z|\le t$. This proof works
for any bounded positive function in place of $e^{h_{\mathcal A}}$.

\bigskip

The operator $Q_t$ acts on the variable $z=y-x$. The change of $z$ can be made in three ways. We move
$y$, we move $x$, and something is left over. We shall write the
kernel of $Q_t$ at each length $s=2^lt$ as an average over three displacements $u$, $v$, $w$.
The first two carry the signs $\omega$ and will give the difference $D_s^xD_s^yf$. The third one has integral zero
and allows us to subtract a constant from $L$.

\begin{lemma}\label{lift}
There are uniformly bounded functions $H_l$, supported on a fixed
interval $[-A,A]$ and of integral zero, such that, with $s=2^l t$,
\begin{equation}\label{liftid}
 Q_t L(x,z)=\sum_{l\ge0}2^{-l}\iiint
 \omega(u)\omega(v)H_l(w)L(x,z+s(w+u-v))\dd u\dd v\dd w.
\end{equation}
\end{lemma}

\begin{proof}[Proof of Lemma~\ref{lift}]
Let $\mathcal D$ be dilation of measures by two, preserving mass.
Halving an interval gives $\chi_2=\chi*(\delta_{-1/2}+\delta_{1/2})/2$.
Thus $\rho_2=\rho*Z$, where $Z$ is the fourth convolution power of this
two-point measure. Use $\rho=\sum_{l\ge0}2^{-l}(\rho_{2^l}-\tfrac12\rho_{2^{l+1}})$
and expand $b$ in $Q_1=\rho-\rho_2*b$. This gives
\[
 Q_1=\sum_{l\ge0}2^{-l-1}\mathcal D^l q_l,\qquad
 q_l=\rho*(2\delta_0-Z-\rho_{2^{1-l}}).
\]
Every $q_l$ is even and has integral zero. A second primitive will
have integral zero only if the second moment vanishes as well. Since
dilation multiplies this moment by four, take $q_l^*=(1-\mathcal D/4)q_l$. These new kernels still have the form
$\rho*\nu_l$, since $\mathcal D\rho=\rho*Z$. The measures $\nu_l$ have
uniformly bounded variation and support in a fixed interval. Their
moments of orders $0,1,2$ vanish, by expanding the same moments of
$\rho*\nu_l$ and using $\int\rho=1$.

We invert the correction by a geometric series. Substituting
$q_l=\sum_{j\ge0}4^{-j}\mathcal D^j q_l^*$ and collecting equal scales gives
\[
 Q_1=\sum_{l\ge0}2^{-l}\mathcal D^l(\rho*\mu_l),\qquad
 \mu_l=\tfrac12\sum_{j=0}^l 2^{-j}\nu_{l-j}.
\]
The sums converge absolutely in total variation. The second primitive
$V_l(r)=\int(r-u)_+\dd\mu_l(u)$ is uniformly bounded and compactly
supported by the first two cancellations. Its integral is zero by the
third, as is seen by integrating up to any point beyond the support.
Moving one derivative to each tent gives
$\rho*\mu_l=\omega*\omega*V_l$. This also follows twice from Fubini
and $\kappa'=\omega$. By evenness we may use positive shifts. Reflect
the second sign and take $H_l=-V_l$ to get \eqref{liftid}.
\end{proof}

\bigskip

We now apply the lemma. In the integral of $Q_tL$ against $g^\sharp$ the point $z=y-x$ is moved by $s(w+u-v)$. If
$L$ did not depend on $x$, we could take the part $s(u-v)$ of this displacement over to $g$. The point
$(x,y)$ would then move by $su$ along the horizontal and by $sv$ along the vertical, and the two signs
would give the difference of $f$ on a box with the half sides $s$, $s$. In the original coordinates
its half sides are $s$ and $2^{-j}s$.

But $L$ depends on $x$ too, because the rectangles have ends. A rectangle much
longer than $s$ does not notice a move by $s$, up to a factor $s/X_R$. A
rectangle shorter than $s$ does, and it is simply
taken out. Both corrections are counted by the number $E_{t,s}$ below. It
is small in the end, because a rectangle is present only at the scales
$t\le\delta X_R$. For
$s=2^lt$ put
\[
 E_{t,s}=\sum_{R\in\mathcal A}\min(1,s/X_R)|R|,\qquad
 e(x,z)=C_A\sum_{R\in\mathcal A}\min(1,s/X_R)\ind_{C_AI}(x)W_{t,J}(z).
\]
For $|x_1-x_2|\le As$ we have
\begin{equation}\label{moveerror}
 |L(x_1,Z)-L(x_2,Z)|\le e(x_1,Z)+e(x_2,Z).
\end{equation}
At both ends remove the rectangles of length $X_R<s$ in reverse order
by \eqref{insert}. For the rest integrate \eqref{xder} between the two
points. Since $X_R\ge s$, only a fixed dilation of $I$ is needed.
By \eqref{enlarged}, for every fixed $A$,
\begin{equation}\label{moveint}
 \int g^\sharp(x,z)\int_{-A}^A e(x,z+sw)\dd w\dd x\dd z
 \le C_A E_{t,s}.
\end{equation}
Here and below we may increase the fixed dilation constants.

Let $B_{t,l}$ be the integral against $g^\sharp$ of the triple integral
in \eqref{liftid}. Write $P=(x,y)$, $z=y-x$, $\xi=(u,v)$ and
$a(\xi)=(su,sv)$. In the original integral replace the point of
evaluation of $g$ by $P+a(\xi)$. Its intercept is $z+s(v-u)$, so
\begin{equation}\label{moveformula}
 B_{t,l}=\int \omega(u)\omega(v)H_l(w)g(P+a(\xi))
                   L(x+su,z+sw)\dd\xi\dd w\dd P .
\end{equation}
If the first argument of $L$ were $x$, the two signs would already give
the mixed difference of $f$. To remove the dependence on $u$ take the
mean with the very weight occurring in \eqref{moveformula}. Then the variance of this mean will also be
integrated against $g$, as the term $N$ which we may spend. Write
$R_\xi(w)=L(x+su,z+sw)$ and integrate over $[-1,1]^2$ with
$\dd\pi(\xi)=\dd\xi/4$. Put
\[
 F_s=\int g(P+a(\xi))\dd\pi(\xi),\qquad
 J_P(w)=\frac1{F_s}\int g(P+a(\xi)) R_\xi(w)\dd\pi(\xi).
\]
Take $[-A,A]$ containing the support of $H_l$. Replacing $R_\xi$
by $J_P$ in the integral costs at most $CE_{t,s}$. Indeed, average
\eqref{moveerror} over two copies of the square with the normalized weight
$g(P+a(\xi))/F_s$. The mean absolute deviation from $J_P$ is at most
twice the corresponding mean of $e(x+su,z+sw)$. Multiply by $F_s$,
integrate in $P,w$, and return to $P+a(\xi)$. The interval of integration
in $w$ shifts by at most two, so \eqref{moveint} applies.

The same translation estimates the variance, with no error term.
Writing $\operatorname{Var}_w$ for variance on $[-A,A]$, Jensen's inequality gives
\begin{align}
 \int F_s\operatorname{Var}_w J_P\dd P
 &\le \iint g(P+a(\xi))\operatorname{Var}_w R_\xi\dd\pi(\xi)\dd P
 \notag\\
 &\le C(1+l)2^l\mathcal N_t,\qquad
 \mathcal N_t=\int g^\sharp N .\label{oscint}
\end{align}
Indeed, the normalized weight in $J_P$ is independent of $w$, so
subtracting the mean in $w$ commutes with the weighted average.
After translation the shifted interval lies in $[-A-2,A+2]$.
Its variance is bounded by a constant times the variance on this larger
interval, so \eqref{oscillation} applies.

After the replacement, integration against the two signs gives
$4D_s^xD_s^yf$ since the constant $d$ disappears. As $\int H_l=0$,
subtract the mean of $J_P$ in $w$. Cauchy's inequality gives
\begin{equation}\label{cs}
 |B_{t,l}|\le CE_{t,s}
 +C\left(\mathcal E_s\int F_s\operatorname{Var}_w J_P\dd P\right)^{1/2},
 \qquad
 \mathcal E_s=\int\frac{|D_s^xD_s^yf|^2}{F_s}.
\end{equation}
Thus
\begin{equation}\label{pay}
 2^{-l}|B_{t,l}|\le C2^{-l} E_{t,s}
 +2^{-l/2-3}\mathcal N_t+C(1+l)2^{-l/2}\mathcal E_s .
\end{equation}
The coefficients of $\mathcal N_t$ sum to $1/(8(1-2^{-1/2}))<1$.
This is precisely what is needed in \eqref{identity}.

\bigskip

Three sums remain: over the scales $t$ for one slope, over the lengths
$s=2^lt$, and over the slopes. The first two give, for one slope, the
inequality \eqref{absorb}: the total area of the selected parallelograms
is at most a small multiple of itself plus the sum of the squares of the differences of $f$
on the boxes with the half sides $s$ and $2^{-j}s$. For different slopes these are
different boxes. So when the inequalities are added over the slopes,
every box is used at most once, and \eqref{energyest}
bounds the whole sum. This is the only place where it matters that the slopes are
the powers of two.

At each step first change the scale with $\mathcal A_{2t}$ fixed,
then insert the new rectangles. Telescope from the empty family down
to $\epsilon$, pairing throughout with $g^\sharp$. The total error
from the ends of a given rectangle, divided by its area, is bounded by
\[
 C\sum_{2t\le\delta X_R}\sum_{l\ge0}2^{-l}\min(1,2^lt/X_R)
 \le C\sum_{2t\le\delta X_R}\frac t{X_R}(1+\log(X_R/t))
 \le C\delta(1+\log(1/\delta)).
\]
For each $l$, $s=2^lt$ runs over dyadic lengths without repetition.
Hence the energy term in \eqref{pay} sums to at most $C\sum_s\mathcal E_s$.
For $\epsilon$ sufficiently small, $\mathcal A_\epsilon=\mathcal S$.
All bounds are independent of $\epsilon$. The terminal term
$U_\epsilon^{\mathcal S}=\rho_\epsilon\log b_\epsilon e^{h_{\mathcal S}}$
tends to $h_{\mathcal S}$ off the interval endpoints, since the family is
finite and the inner means converge locally uniformly there in $z$.
By Fatou's lemma and \eqref{entry},
\begin{equation}\label{absorb}
 \gamma c_0\sum_{\mathcal S}|R|
 \le C\big(d+\eta/\delta+\delta(1+\log(1/\delta))\big)\sum_{\mathcal S}|R|
        + C\sum_s\mathcal E_s.
\end{equation}
Choose $\delta$ small and then $d,\eta$ small so that the first
coefficient is less than $\gamma c_0/2$ and $2\eta/c_0\le\delta$.

Returning to the original coordinates multiplies all areas and integrals
by $\theta$. The energy $\theta\mathcal E_s$ becomes exactly the term
of \eqref{energyest} with half sides $s,\theta s$. Each pair occurs
at most once as $s$ and $\theta=2^{-j}$ vary. Thus summing over the
slopes costs at most $C_d\int\Phi(f)$ in the original
coordinates. There are only nine grid pairs. This proves the
bound for all finite collections outside $\{\ms f>\eta\}$.
Slope zero is covered by \eqref{strong}. Each point of the strict
level set has a witnessing parallelogram with the point in its
interior, by slight enlargement. A countable subcover and increasing
finite unions give the desired bound for $M_{\PP}$ by \eqref{strong}.

Consider a rectangle of long side $a$ and short side $b$ with
long side parallel to $(1,\theta)$, $0\le\theta\le1$. In the
coordinates $(x,y-\theta x)$ its extents are at most $2a$ and
$\sqrt2 b$. This gives a containing member of $\PP$ of area at most
$3ab$ for the slopes in the question. If the prescribed direction
is that of the short side, rotate the plane by a right angle and
apply the same argument. Hence $Mf$ is at most three times the sum of $M_{\PP}f$ and
of the same operator in the rotated coordinates, and the estimate for $M_{\PP}$ gives
\eqref{endpoint}. These arguments first
apply to bounded functions of bounded support. Monotone truncation
in value and support and division by $\alpha$ prove
the theorem.
\end{proof}

We shall see in Section~\ref{sec:halo} that the exponent $2$ cannot be made
smaller.

The proof gives more than the theorem states. Let $M_j$ be the maximal
operator over the parallelograms of $\PP$ of the single slope $2^{-j}$.
Apply the finite covering estimate separately to each of finitely many
slopes, add \eqref{absorb}, and pass to increasing unions as above.
Thus for bounded
$f\ge0$ of bounded support,
\[
  \sum_{j\ge0}\bigl|\{M_jf>1\}\setminus\{\ms f>\eta\}\bigr|
  \le C\int_{\R^2}\Phi(f) .
\]
Outside the set where the strong maximal function is large, the number of
the slopes for which a point belongs to the level set is integrable. For
$f=u\chi_Q$, where $Q=[-1/2,1/2]^2$, this sum is of order
$u\log^2u$. Indeed, take the disjoint sets $A_v$ from the proof of
Theorem~\ref{th:halo} below for positive slopes, with $u/16$ in place of $u$. If the
slope of $v$ is $2^{-m}$, we have $M_mf\ge2$ on $A_v$. Removing $\{\ms f>\eta\}$ from their union costs only
$O_\eta(u\log u)$ by \eqref{strong}.

\bigskip

The theorem of Nagel, Stein and Wainger \cite{NSW} follows from
Theorem~\ref{main}, and in this way it is proved without the Fourier
transform. We state it for the slopes $2^{-j}$ and then say what changes for
another lacunary sequence.

The proof is geometric: for every slope we select parallelograms, and then
we add the differences of the function over the rectangles of all sizes and
shapes.

\begin{theorem}\label{th:NSW}
The operator $M$ is bounded on $L^p(\R^2)$ for every $1<p\le\infty$. For $1<p\le2$
its norm is at most $C(p-1)^{-3}$ with an absolute constant $C$.
\end{theorem}
\begin{proof}
The operator $M$ is sublinear, and
$Mf\le\|f\|_\infty$ for bounded $f$. This is the case $p=\infty$.

Let $p<\infty$, $f\in L^p$ and $\alpha>0$. Write $f=f_1+f_2$, where
$f_1=f$ on the set $\{|f|>\alpha/2\}$ and $f_1=0$ elsewhere. Then
$|f_2|\le\alpha/2$, so that $Mf\le Mf_1+\alpha/2$ and
\[
  \{Mf>\alpha\}\subset\{Mf_1>\alpha/2\}.
\]
Theorem~\ref{main}, applied to $f_1$ at the level $\alpha/2$, gives
\[
  |\{Mf>\alpha\}|\le C\int_{\{|f|>\alpha/2\}}\Phi(2|f|/\alpha).
\]
Multiply by $p\alpha^{p-1}$ and integrate in $\alpha$. On the right change
the order of integration. For a fixed point with $|f|>0$ the integral in
$\alpha$ runs over $0<\alpha<2|f|$, and the substitution $\alpha=2|f|/w$
turns it into
\begin{equation}\label{layers}
  (2|f|)^p\int_1^\infty\Phi(w)\,w^{-p-1}\dd w
  =(2|f|)^p\int_1^\infty(1+\log w)^2\,w^{-p}\dd w .
\end{equation}
The last integral is equal to
$(p-1)^{-1}+2(p-1)^{-2}+2(p-1)^{-3}$. Hence
\[
  \int_{\R^2}(Mf)^p\le C\,p\,2^p\,(p-1)^{-3}\int_{\R^2}|f|^p,
  \qquad 1<p\le2 ,
\]
and the same computation gives a finite constant for every $p>1$.
\end{proof}

No interpolation is used here: the theorem is the integral of the inequality
of Theorem~\ref{main} over the levels. We shall see in Theorem~\ref{th:norms} that the order
$(p-1)^{-3}$ is exact.

For $p>2$ the proof becomes simpler, because the convexity inequality is not needed. A
constant has been added to $f$, so that the averages by which we divide are bounded from below, and
the sum of the squares of the differences is at most $C\int f^2$ by the orthogonality of the
Haar functions on each translated grid. The exceptional set has measure
at most $C_\eta\int f^2$ by the $L^2$ bound for the strong maximal operator.
Thus $M$ is of weak type $(2,2)$, and it remains to interpolate between this
estimate and the trivial one for $p=\infty$.

Let now $\theta_1>\theta_2>\cdots>0$ be slopes with
$\theta_{j+1}\le\lambda\theta_j$ for some $\lambda<1$. We may assume that
$\theta_1\le1$, because the slopes greater than one become less than one when $x$ and
$y$ are interchanged. The number of
them in an interval $[r,2r)$ is bounded by a number $K$ which depends
only on $\lambda$. By Lemma~\ref{pr:points} below, for a tree of depth one with the point zero at the root, the
maximal operator over the parallelograms with vertical sides and these
slopes satisfies the estimate of Theorem~\ref{main} with a constant
depending only on $\lambda$. From the parallelograms we pass to the rectangles with a side
of one of these slopes, as at the end of the proof of Theorem~\ref{main}. The proof of Theorem~\ref{th:NSW} then applies
without change.

It remains to say what the proof of Theorem~\ref{main} uses. For the
differences of $f$ it is a convexity inequality on a segment, which is added over all lengths, first
along the vertical and then along the horizontal. For one slope it is the strong maximal theorem \eqref{strong}
and the selection of C\'ordoba and Fefferman. For the passage from one scale
to the next it is averages over intervals. All of this is done on
the side of the function; the Fourier transform does not appear.

\section{Bases of finite rank}\label{sec:finite}

In this section $\mathcal B$ is an arbitrary homothecy invariant basis of
convex sets in the plane. Such a basis may contain sets of
all directions. We divide it into four parts, as in the Introduction. Every
part is replaced by its dyadic parallelograms and
has its own tree, and the rank of the basis is the largest of the ranks of these
trees.

Here is the comparison for one convex set $K$. Interchange the axes,
if necessary, so that its projection on the $x$-axis is at least as
long as that on the $y$-axis. Choose a point of the closure on each
of the two vertical supporting lines. After a translation, a dilation
and possibly a reflection the chosen points are $(0,0)$ and
$(1,\theta)$ with $0\le\theta\le1$. Let $\lambda$ be the maximum of
$|y-\theta x|$ on the closure of $K$. Both $y$ and $\theta x$ lie
in the projection of the closure on the $y$-axis, so $0<\lambda\le1$.

Choose a power of two $w$ with $\lambda/2<w\le\lambda$ and an integer
$j$ with $0\le jw<1$ and $jw\le\theta\le(j+1)w$. Let $P$ have slope
$jw$, horizontal length one and vertical side $w$. The values of
$y-jwx$ on $K$ lie in an interval of length at most $2\lambda+w<5w$.
Thus $K$ lies in a translate of $5P$.

For the other inclusion use $z=y-\theta x$, reversing its sign if
necessary. In these coordinates the closure of $K$ contains a triangle
with vertices $(0,0),(1,0),(a,\lambda)$. Over the interval
$[2a/3,2a/3+1/3]$ its height is at least $2\lambda/3$. A copy of
$P/4$ has width $1/4$ and its extent in $z$ is at most
$(w+|\theta-jw|)/4\le\lambda/2$. So a translate of $P/4$ lies inside
the triangle.

In particular there are translates $P'$ of $5P$ and $K'$ of $16K$
such that $K\subset P'$, $P\subset K'$ and
\[
 \frac1{|K|}\int_K |f|\le\frac{80^2}{|P'|}\int_{P'} |f|,
 \qquad
 \frac1{|P|}\int_P |f|\le\frac{80^2}{|K'|}\int_{K'} |f| .
\]
The two maximal operators therefore differ by bounded factors only.
For the basis of Figure~\ref{fig:onerect} this construction gives the
vertices on the main path. Other choices are possible. Throughout we
allow any choice for which translates of $P/16$ and $5P$ give the
inner and outer inclusions. The rank belongs to the chosen tree.

\begin{theorem}\label{th:finite}
Let $m\ge0$, and let $\mathcal B$ be a homothecy invariant basis of convex
sets in the plane whose rank is at most $m$. Then
\begin{equation}
  |\{M_{\mathcal B}f>\alpha\}|\le C_m\int_{\R^2}\Phi_{m+1}(|f|/\alpha),
  \qquad\alpha>0,
\end{equation}
where $\Phi_q(v)=v(1+\log^+v)^q$ for $v>0$, $\Phi_q(0)=0$, and $C_m$ depends only on $m$.
\end{theorem}

\begin{proof}
We first explain the idea for $m=2$, with the slopes
$\theta=2^{-i}+2^{-j}$, $i<j$. In rank one the coordinate $y-\theta x$ was
changed in two ways, by moving $y$ and by moving $x$. Now there are three
ways: one can move along the vertical, along the direction of slope $0$,
and along the direction of slope $2^{-i}$. To change $y-\theta x$ by the
same amount $r$ one needs a move of the length about $2^ir$ in the second
case, and a longer move, of the length $2^jr$, in the third. So we obtain a
difference of $f$ of the third order.

The squares of these differences are added with the help of Lemma~\ref{one}, one direction after another.
First we add over the vertical lengths. Then we add over the lengths along the direction of slope $0$. The ratio of the first two lengths
gives $i$. So now we know the third direction, and we add over the lengths along it. The ratio of the third length and the first one gives $j$. Each of the
three additions costs one logarithm, and together they give $L(\log L)^3$. In rank $m$ there are $m+1$
additions.

It is convenient to forget the dyadic intervals and to keep only some
points and a count. Consider a rooted tree of depth at most $n$ in which a
point $x(a)\in[0,1]$ is assigned to every vertex $a$. Different vertices
may have the same point. We say that the tree has \emph{bounded count}
with the constant $K$ if, for every vertex $a$ and every $r>0$, at most
$K$ of the direct descendants $b$ of $a$ have the following property:
there is a vertex $c$, equal to $b$ or a descendant of $b$, with
\[
  r\le|x(c)-x(a)|<2r .
\]

\begin{lemma}\label{pr:points}
Let a tree of depth at most $n$ have bounded count with the constant $K$.
Then the maximal operator over all parallelograms with vertical sides and
the slopes $x(a)$, $a$ a vertex of the tree, satisfies
\begin{equation}
  |\{Mf>\alpha\}|\le C(n,K)\int_{\R^2}\Phi_{n+1}(|f|/\alpha),
  \qquad\alpha>0 .
\end{equation}
\end{lemma}

\begin{proof}[Proof of Lemma~\ref{pr:points}]
We use induction on
$n$. For $n=0$ there is one slope, and the estimate is
\eqref{strong} after a shear. Let
$n\ge1$, and let the lemma be proved for $n-1$. The vertices of depth
at most $n-1$ form a tree with the same count. Let $M'$ be the maximal
operator over the parallelograms with the slopes of these vertices. By the
induction
\begin{equation}\label{Mprime}
  |\{M'f>\eta\}|\le C_\eta\int\Phi_n(f),\qquad f\ge0,\quad 0<\eta\le1 .
\end{equation}
It remains to consider the slopes $\theta=x(c)$ of the vertices $c$ of
depth $n$ which are not slopes of a vertex of smaller depth. In this
proof $C$ and $c>0$ are constants which depend only on $n$ and $K$.

Let $a_0,a_1,\dots,a_{n-1},c$ be the path from the root to $c$. Put
\[
  \beta_i=x(a_i),\qquad p_i=|\theta-\beta_i|>0,\qquad
  \varepsilon_i=\operatorname{sgn}(\theta-\beta_i),\qquad0\le i\le n-1 .
\]
In the proof of Theorem~\ref{main} we had one direction, the slope $0$, from which the slope $\theta$ was seen.
Now there are $n$ such directions. Which of them shall we take for the direction of the new $x$-axis? One could think of the last one.
But the distances $p_i$ need not decrease along the path, and then the last one may be bad. We take the
\emph{nearest} one. Let $p_*=p_b$ be the smallest of the numbers $p_i$; if there are several, we take the
first of them. Different slopes may have different numbers $b$. This does no harm, because the
set $\{M'f>\eta\}$, which we throw away, is the same for all of them.

In the coordinates
\[
  x,\qquad y'=\varepsilon_b\,\frac{y-\beta_bx}{p_*}
\]
the slope $\theta$ becomes one. A rectangle with sides parallel to
the axes of these coordinates is a parallelogram of slope $\beta_b$.
Therefore $M'$ takes the place of the strong maximal operator, and the measure of the set
which we throw away is estimated by \eqref{Mprime}. We repeat
the proof of Theorem~\ref{main} in these coordinates, from the selection to \eqref{pay}. The selection gives \eqref{props}
and $V_R\le2\eta X_R/c_0$ as before.

Now we need $n+1$ displacements in place of two, and we must choose their lengths. For a number
$p>0$ let $[p]$ be the largest power of two which does not exceed $p$. For a power of two $s$ put
\begin{equation}\label{lengths}
  r=[p_*]\,s,\qquad L_i=\frac r{[p_i]},\qquad0\le i\le n-1 .
\end{equation}
All these lengths are powers of two. We move by $ru$ along the vertical and by $L_iv_i$ along the direction
$(1,\beta_i)$, where $|u|,|v_i|\le1$. The choice \eqref{lengths} is made for the sake of three relations,
\begin{equation}\label{dict}
  L_i\le s,\qquad\max_iL_i=s,\qquad\frac r{L_i}\le p_i<\frac{2r}{L_i} .
\end{equation}
They are obvious. The first one shows that the abscissa changes by at most $ns$. By the second one the
lengths $L_i$ determine $s$. The third one will allow us to count the vertices: if $a_i$, $r$ and $L_i$ are
known, the distance from $\beta_i$ to $\theta$ is known up to a factor of two.

Let us see how the coordinate $z=y'-x=\varepsilon_b(y-\theta x)/p_*$ changes. Its increment is
\begin{equation}\label{increment}
  s\,\varepsilon_b\Bigl(\lambda_*u-\sum_{i=0}^{n-1}\varepsilon_i\lambda_iv_i\Bigr),\qquad
  \lambda_*=\frac r{p_*s},\quad\lambda_i=\frac{p_iL_i}{p_*s} .
\end{equation}
The numbers $\lambda_*$, $\lambda_i$ lie between $\frac12$ and $2$ and do not depend on $s$. So for a given
slope we can take them into account when we choose the averages. In place of two tents we take
$h=n+1$ tents of slightly different widths.

\begin{lemma}\label{liftn}
Take $h\ge2$ and $\frac12\le\lambda_i\le2$, $1\le i\le h$. In the construction
of $b,P_t,U_t,Q_t$ use
$\rho=\kappa_{\lambda_1}*\cdots*\kappa_{\lambda_h}$.
The bounds through \eqref{oscillation} are uniform for fixed $h$.
For any signs $\delta_i=\pm1$ we have, with $s=2^lt$,
\begin{equation}\label{liftidn}
 Q_tL(x,z)=\sum_{l\ge0}2^{-l}\int H_l(w)
 \prod_{i=1}^h\omega(\xi_i)\,
 L\Bigl(x,z+s\Bigl(w+\sum_{i=1}^h\delta_i\lambda_i\xi_i\Bigr)\Bigr)
 \dd\xi\dd w ,
\end{equation}
where $\int H_l=0$, $\|H_l\|_\infty\le C_h$ and
$\operatorname{supp} H_l\subset[-C_h,C_h]$.
\end{lemma}

\begin{proof}[Proof of Lemma~\ref{liftn}]
The support and supremum bounds for $\rho$ and its positive lower bound
on $[-1/2,1/2]$ are uniform by compactness.
As in Lemma~\ref{lift}, $\mathcal D\rho=\rho*Z$. Now each $i$
contributes to $Z$ two copies of
$(\delta_{-\lambda_i/2}+\delta_{\lambda_i/2})/2$.
To annihilate the moments of higher orders replace $q_l$ by $p(\mathcal D)q_l$ with
\[
 p(X)=\prod_{j=1}^{\lfloor h/2\rfloor}(1-X/4^j).
\]
Dilation multiplies the moment of order $k$ by $2^k$. Thus the new $q_l^*$
has zero moments through order $h$, the odd ones by symmetry. It is
again $\rho*\nu_l$ with the same cancellations for $\nu_l$, uniformly
bounded variation and uniformly bounded support. Write
$1/p(X)=\sum_{j\ge0}a_jX^j$. The coefficients are nonnegative and
$\sum 2^ja_j=1/p(2)<\infty$. Hence
$\mu_l=\tfrac12\sum_{j=0}^l 2^ja_j\nu_{l-j}$ has the same properties.
Its $h$-th primitive
\[
 V_l(r)=\int\frac{(r-u)_+^{h-1}}{(h-1)!}\dd\mu_l(u)
\]
is uniformly bounded, vanishes off a fixed interval and has integral
zero. Move one derivative to each tent. In its integral
$\kappa_{\lambda_i}'(\lambda_i \xi_i)\lambda_i=\omega(\xi_i)/\lambda_i$.
The kernel $\rho*\mu_l$ is even, also when $h$ is odd, so we may
use positive shifts. Reflect the variables with negative signs and take
$H_l=V_l\prod_i(\delta_i/\lambda_i)$.
\end{proof}

For the displacement \eqref{increment} take the widths
$\lambda_*,\lambda_0,\dots,\lambda_{n-1}$ and signs
$\delta_*=-\varepsilon_b$, $\delta_i=\varepsilon_b\varepsilon_i$.
These signs cancel the increment of $z$ in \eqref{moveformula} and
leave $z+sw$. The horizontal displacement is $\sum_i L_i v_i$, of
absolute value at most $ns$. Two such displacements differ by at most
$2ns$, which suffices for \eqref{moveerror} and \eqref{moveint}.
In \eqref{cs} average over $[-1,1]^{n+1}$ with the weight $g$ at the
displaced point. The weight is again independent of $w$. For fixed
parameters the change of variables is a translation, and in
\eqref{oscint} we need only enlarge the interval by $2(n+1)$ on
either side.

Return to the original coordinates and write $e_i=(1,\beta_i)$. The difference of $f$ and the mean of $g$
which stand in \eqref{cs} are now
\[
 T f=D_{L_{n-1}}^{e_{n-1}}\cdots D_{L_0}^{e_0}D_r^y f,\qquad
 F=A_{L_{n-1}}^{e_{n-1}}\cdots A_{L_0}^{e_0}A_r^y g .
\]
On returning to the original coordinates we multiply both the areas
and the integrals by $p_*$. The factor $2^{n+1}$ from the unnormalized
sign integrals is absorbed in $C$. Neither the number $b$ nor the
distances $p_i$ themselves occur here any more, only the
directions and the lengths, which are powers of two. Fix the support bounds first,
then $\delta$, then $d,\eta$ as in \eqref{absorb}, uniformly in the
slope. For the selected parallelograms of this slope we get
\begin{equation}\label{absorbn}
 \sum |R|\le C\sum_s\int_{\R^2}\frac{|Tf|^2}F ,
\end{equation}
where the areas are in the original coordinates.

It remains to add over the slopes. We show that
\begin{equation}\label{allslopes}
 \sum_c\sum_s\int_{\R^2}\frac{|Tf|^2}F\le C\int_{\R^2}f\Bigl(1+\log^+\frac fd\Bigr)^{n+1}.
\end{equation}
We use Lemma~\ref{one} with $h=n+1$ and go along the tree from the root. First we add over $r$. With $G=f$, $F=g$ and $j=n+1$ we get
\[
  \sum_r\mathcal H_n(D_r^yf,A_r^yg)\le C\,\mathcal H_{n+1}(f,g) .
\]
Now let the path be known up to the vertex $a_i$, and let $r,L_0,\dots,L_{i-1}$ be known. Then the functions
\[
  G=D_{L_{i-1}}^{e_{i-1}}\cdots D_{L_0}^{e_0}D_r^yf,\qquad F=A_{L_{i-1}}^{e_{i-1}}\cdots A_{L_0}^{e_0}A_r^yg
\]
are also known, and so is the next direction $e_i$. We add over \emph{all} powers of two $L$ and obtain
\[
  \sum_L\mathcal H_{n-1-i}(D_L^{e_i}G,A_L^{e_i}F)\le C\,\mathcal H_{n-i}(G,F) .
\]
For a given $L$ the path can go on only to those direct descendants of $a_i$ from which one can come to a
vertex $c$ with $r/L\le|x(c)-\beta_i|<2r/L$; this is the third relation in \eqref{dict}. By the condition of the
lemma there are at most $K$ of them. So the passage from $a_i$ to the next vertex, together with the sum
over $L_i$, multiplies the whole sum by at most $CK$, and the exponent of the logarithm decreases by one.

Keep at each step only the choices which can occur for a terminal
vertex under consideration. Every pair $(c,s)$ determines its path
and all the lengths in \eqref{lengths}. Conversely, $s=\max_iL_i$,
so no pair is counted twice. After $n$ passages the exponent is zero,
and $\mathcal H_0(Tf,F)$ is the integral in \eqref{allslopes}.
The initial $\mathcal H_{n+1}(f,g)$ is bounded by the right side
of \eqref{allslopes}. This proves the estimate. We made the
calculation for a finite part of the tree and for finitely many lengths; then they increase.

Add \eqref{absorbn} over $c$ and use \eqref{allslopes}. The right side is at most $C_d\int\Phi_{n+1}(f)$. The proof ends as for Theorem~\ref{main}.
\end{proof}

Note that nothing was required of the order of the distances $p_i$. Let, for example, $\theta=\frac12+2^{-11}$, and
let the preceding vertices have the slopes $0$, $\frac12-2^{-9}$, $\frac34$, in this order. The nearest of them is
the second one. The last one is more than a hundred times as far away.

We return to the theorem. Consider the tree of one of the four parts of $\mathcal B$, and let $q\le m$ be its rank. The rank of a vertex of a tree is the
rank of the tree formed by this vertex and all the vertices which follow it. Two
incomparable vertices of rank $q$ would give the root the rank $q+1$.
Hence the vertices of rank $q$ lie on one path. Extend it to a maximal
path, and let $\alpha$ be a point in the closures of all its intervals.
We assign $\alpha$ to the root of a new tree. The vertices which do not
belong to the path form side trees of rank at most $q-1$. Each of them
gives a direct descendant of the root, and we repeat the construction in
it. After at most $m$ steps the side trees are paths. The new tree has
depth at most $m$.

A side tree starts in a dyadic interval of length $\ell$ whose neighbour
of the same length belongs to the path. So all points obtained in this
side tree are at the distance at most $2\ell$ from $\alpha$. If one of them
is at the distance at least $r$ and less than $2r$, then $\ell\ge r/2$,
and the closed interval of the side tree meets $[\alpha-2r,\alpha+2r]$.
These intervals have disjoint interiors. Hence there are at most ten of
them, and the count is bounded by an absolute constant.

The slope of a marked vertex and the point of its path lie in one closed dyadic interval and differ by at most its
length. Over the projection to the $x$-axis this gives a discrepancy of at most one vertical side. So
a parallelogram whose slope is this point, with twice the vertical
side, suffices. The weak type estimate follows from
Lemma~\ref{pr:points}, applied to each of the four parts.
\end{proof}

It follows from this theorem that $M_{\mathcal B}$ is bounded on $L^p$ for
every $p>1$. The proof is the same as that of Theorem~\ref{th:NSW}, since
the integral
\[
  \int_1^\infty(1+\log w)^{m+1}\,w^{-p}\dd w
\]
is finite for every $p>1$. For $1<p\le2$ it is at most $C_m(p-1)^{-(m+2)}$. This gives once more, and in another way, the
first part of the theorem of Hagelstein and Stokolos.

The exponent $m+1$ cannot be made smaller. This is shown by the basis whose
slopes are the sums of at most $m$ different powers of $1/2$; see
Theorem~\ref{th:halo}.

\section{The halo conjecture of de Guzm\'an}\label{sec:halo}

De Guzm\'an introduced the halo function of a basis
\begin{equation}\label{eq:halo}
  \varphi_{\mathcal B}(u)=\sup_E\frac{|\{x:M_{\mathcal B}\chi_E(x)>1/u\}|}{|E|},
  \qquad u>1 ,
\end{equation}
where $E$ runs over the bounded measurable sets of positive measure
\cite[Chapter~VIII, pp.~178--179]{G}. For $0\le u\le1$ we put
$\varphi_{\mathcal B}(u)=u$. For characteristic functions we thus have
the weak type estimate
\begin{equation}
  |\{x:M_{\mathcal B}\chi_E(x)>\alpha\}|\le
  \varphi_{\mathcal B}\Bigl(\frac1\alpha\Bigr)|E| ,\qquad 0<\alpha<1 .
\end{equation}
For a homothecy invariant Busemann--Feller density basis the halo
conjecture of de Guzm\'an asks for the corresponding estimate for all
functions. We write it in the form
\begin{equation}\label{eq:conj}
  |\{x:M_{\mathcal B}f(x)>\alpha\}|\le C\int_{\R^2}
  \varphi_{\mathcal B}\Bigl(\frac{C|f|}\alpha\Bigr),\qquad\alpha>0 ,
\end{equation}
where $C$ depends only on the basis. De Guzm\'an puts the constant only
in front of the integral. For bases of finite rank the two estimates are
equivalent. Indeed, for every fixed $C>1$ we have
$\varphi_{\mathcal B}(Ct)\le C'\varphi_{\mathcal B}(t)$ by
\eqref{product} and Theorem~\ref{th:finite}. For these bases it follows
from \eqref{eq:conj} that the basis differentiates the integrals of the
functions $f$ for which $\varphi_{\mathcal B}(|f|)$ is locally integrable
\cite[Chapter~VIII, pp.~177--179]{G}. For convex sets the question is open,
and Hagelstein expects the conjecture to be true \cite[Section~4]{H}.

By Section~\ref{sec:HS}, every homothecy invariant density basis of convex
sets in the plane has finite rank. So for these bases the conjecture is a
question about trees of finite rank.

For a set $\Omega\subset[0,1)$ let $T(\Omega)$ be the tree of the dyadic
subintervals of $[0,1)$ which meet $\Omega$, and let $\mathcal B_\Omega$ be
the collection of all translates and dilates of the parallelograms $P_v$,
$v\in T(\Omega)$. We call the dyadic model of Figure~\ref{fig:rankone}
the basis of Str\"omberg. Here $\Omega$ consists of zero and the numbers
$2^{-j}$, $j\ge1$.

\begin{theorem}\label{th:halo}
The halo conjecture of de Guzm\'an is true for the following bases.

\textup{(a)} Every homothecy invariant basis of convex sets in the plane
whose rank is zero. The halo function is of order $u$ or $u\log u$.

\textup{(b)} The basis of Str\"omberg, and also the basis of all rectangles
with a side of slope $2^{-j}$, $j\ge0$. The halo function is of order
$u\log^2u$.

\textup{(c)} For every $m\ge1$, the basis $\mathcal B_\Omega$, where $\Omega$
consists of zero and the sums of at most $m$ different numbers $2^{-i}$,
$i\ge1$. Its rank is $m$, and the halo function is of order
$u\log^{m+1}u$.

\textup{(d)} The basis $\mathcal B_\Omega$, where $\Omega$ consists of zero
and the numbers $2^{-2^h}$, $h\ge1$, and also the basis of all parallelograms
with vertical sides and these slopes. The halo function is of order
$u\log u\log\log u$.
\end{theorem}

\begin{proof}
The order is meant for large $u$. For the upper estimates we use the
preceding theorems and, in (d), a result of the next section. In (b),
(c) and (d) a square will give the lower estimate. We first see what it
gives for an arbitrary basis $\mathcal B$ of dyadic parallelograms.

Let $Q=[-1/2,1/2]^2$ and $u\ge15$, and let $V(u)$ be the number of the marked
vertices of height at most $\log_2(u/6)$. We show that
\begin{equation}\label{h:count}
  |\{x:M_{\mathcal B}\chi_Q(x)\ge1/(8u)\}|\ge(\log2)\,u\,V(u) .
\end{equation}

\begin{figure}[H]
\centering
\begin{tikzpicture}[x=0.225cm,y=0.185cm,line join=round]
  \newcommand{\region}[3]{
    \pgfmathsetmacro{\xa}{12*2^(#1/2)}
    \pgfmathsetmacro{\xb}{12*2^((#1+1)/2)}
    \draw[#3,line width=0.4pt] plot[domain=\xa:\xb,samples=12] (\x,{#2*\x+48/\x})
      -- plot[domain=\xb:\xa,samples=12] (\x,{#2*\x-48/\x}) -- cycle;}
  \draw[->,line width=0.4pt] (-2,0)--(53,0) node[below] {$x$};
  \draw[->,line width=0.4pt] (0,-5)--(0,45) node[left] {$y$};
  \foreach \k/\j in {1/1,2/1,2/2,2/3,3/1,3/2,3/3,3/4,3/5,3/6,3/7}
    {\region{\k}{\j/2^\k}{fill=white}}
  \foreach \k/\t in {0/0,1/0,1/0.5,2/0,2/0.25,2/0.5,3/0,3/0.125,3/0.25,3/0.5}
    {\region{\k}{\t}{fill=black!30}}
  \filldraw[fill=black] (-0.5,-0.5) rectangle (0.5,0.5);
  \node[below left] at (0,-0.4) {$Q$};
  \foreach \k in {0,1,2,3} {
    \pgfmathsetmacro{\xm}{12*2^((\k+0.5)/2)}
    \node[below] at (\xm,-5) {\small $k=\k$};
  }
\end{tikzpicture}
\caption{The sets $A_v$ for the vertices of the heights $k=0,1,2,3$; here
$u=48$. All of them have the same area. The dark ones correspond to the basis
of Str\"omberg.}
\label{fig:count}
\end{figure}
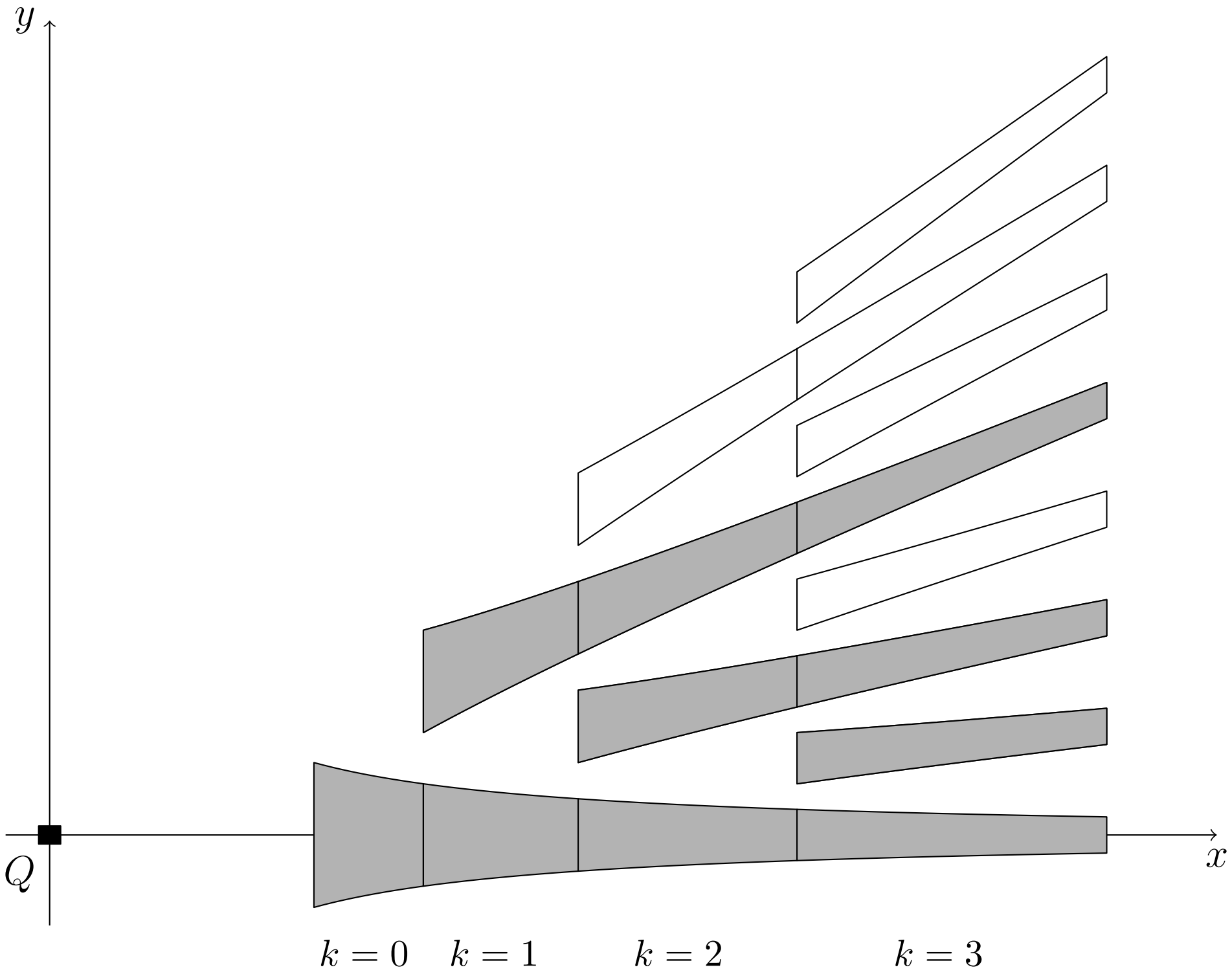

To a marked vertex $v$ of height $k\le\log_2(u/6)$ we assign the set
\begin{equation}
  A_v=\{(x,y):\ 3u2^k<x^2\le6u2^k,\ x>0,\ |y-\theta_vx|\le u/x\}
\end{equation}
(Figure~\ref{fig:count}). Its area is
\begin{equation}
  \int\frac{2u}x\,dx=2u\log\sqrt2=u\log2 .
\end{equation}

The sets $A_v$ are disjoint. For different heights they lie over different
intervals of the $x$-axis. Let $v$ and $v'$ have the same height $k$. Then
$|\theta_v-\theta_{v'}|\ge2^{-k}$, and at a common point we would have
$2^{-k}x\le2u/x$, that is, $x^2\le2u2^k$, while $x^2>3u2^k$.

It remains to show that $M_{\mathcal B}\chi_Q\ge1/(8u)$ on $A_v$. Let
$(x,y)\in A_v$ and $X=x+1$. Since $x^2\le6u2^k\le u^2$, we have $u/x\ge1$.
Consider the parallelogram which consists of the points $(x',y')$ with
\begin{equation}
  -1\le x'\le x,\qquad |y'-\theta_vx'|\le\tfrac12X2^{-k} .
\end{equation}
It is a translate of $XP_v$ and belongs to the basis. Here
$\tfrac12X2^{-k}>\tfrac12x2^{-k}>u/x\ge1$. Hence the parallelogram contains the
point $(x,y)$ and the square $Q$, on which $|y'-\theta_vx'|\le1$. Its area is
\begin{equation}
  X^22^{-k}\le6u\Bigl(1+\frac1x\Bigr)^2\le8u ,
\end{equation}
since $x^2>3u\ge45$ and $6(1+1/\sqrt{45})^2<8$. So the average of
$\chi_Q$ over it is at least $1/(8u)$.

Thus $M_{\mathcal B}\chi_Q\ge1/(8u)$ on the $V(u)$ disjoint sets $A_v$,
each of area $u\log2$. This proves \eqref{h:count}. To have a strict
inequality at the level in \eqref{eq:halo} we take $16u$ and obtain
\begin{equation}\label{h:lower}
  \varphi_{\mathcal B}(16u)\ge(\log2)\,u\,V(u) .
\end{equation}

Now we can prove the four assertions one after another. In the last three of them we use
\eqref{h:lower}.

(a) A basis of convex sets is divided into four parts, as in
Section~\ref{sec:finite}, and each part is replaced by its dyadic
parallelograms. This changes the maximal operator by
bounded factors only. In each part the marked vertices lie on one path, and
the parallelograms can be turned into the limiting direction of that
path, with a bounded change of the maximal operator. For a finite path
we take any slope in its last interval. A shear in each part gives
rectangles with sides parallel to the axes.

If there are finitely many marked vertices, the maximal operator is of weak type
$(1,1)$, and the halo function is of order $u$. Let there be infinitely many. Then the theorem of Jessen,
Marcinkiewicz and Zygmund \cite{JMZ}, in the form of Fava \cite{F}, gives the
weak type $L\log L$. In particular, the halo function is at most
$C\,u\log u$. To apply Lemma~1 of Stokolos \cite[p.~105]{St}, take a
part with infinitely many marked vertices. Choose as many heights $k_i$
as we please, with $k_{i+1}\ge k_i+2$. After the shear we can take sides
$2^i$ and $2^{i-k_i}$. The first increase and the second decrease.
These dyadic rectangles are pairwise incomparable, and a common dyadic
dilation makes all their diameters as small as we please. This is
condition (S) of Stokolos. His lemma gives the lower estimate
$c\,u\log u$, which we shall also prove in Theorem~\ref{th:jump}.
Thus the weak type estimate gives \eqref{eq:conj}.

(b) In the tree of the basis of Str\"omberg there are $k+1$ vertices
of height $k$, one for the slope $0$ and one for each slope $2^{-j}$,
$1\le j\le k$. Hence
$V(u)\ge c\,\log^2u$ for large $u$, and by \eqref{h:lower} the halo function is at least
$c\,u\log^2u$. Now let
$M$ be the maximal operator over the rectangles with a side of slope $2^{-j}$,
$j\ge0$, as in Section~\ref{sec:lac}. A
parallelogram of the basis of Str\"omberg has a slope $\theta$ equal to zero or
to $2^{-j}$. Write $X$ for its horizontal length and $V$ for its vertical
side. We have $V\le X$. Projecting onto the direction of slope $\theta$
and its normal gives a containing rectangle of area
$XV+V^2\theta/(1+\theta^2)\le3XV/2$. A long side has slope $\theta$.
For $\theta=0$ we turn the rectangle through a sufficiently small angle
to give it a slope $2^{-j}$ and enlarge it a little. Thus
$M_{\mathcal B}f\le3Mf$, and the lower estimate holds for the rectangles
as well. Theorem~\ref{main} gives the upper estimate and
\eqref{eq:conj} for both bases.

(c) The path from the root to a vertex is given by binary digits, and in this
tree at most $m$ of them are equal to one. If $i$ digits are ones,
there is room for $m-i$ more. The next $m-i$ digits give a complete
binary tree. Conversely, in a finite truncation follow the path of
unchanged order until the two children have equal orders. Take the
child with digit one. Each such step lowers the order by one and
uses one of the $m-i$ available ones. Thus the vertex has rank $m-i$ and
the basis has rank $m$. At height $k$ there are
$\sum_{i=0}^{\min(m,k)}\binom{k}{i}$ vertices. For $k\ge m$ we keep only
the last term. With $L=\lfloor\log_2(u/6)\rfloor$ we obtain
\begin{equation}
  V(u)\ge\sum_{k=m}^L\binom km=\binom{L+1}{m+1} ,
\end{equation}
and by \eqref{h:lower} the halo function is at least $c_m\,u\log^{m+1}u$ for large $u$.
Theorem~\ref{th:finite}, applied to characteristic functions, gives the upper
estimate of the same order. So for this basis Theorem~\ref{th:finite} is the estimate
\eqref{eq:conj}.

(d) At height $k\ge2$ there are $1+\lfloor\log_2k\rfloor$ vertices,
one for the slope $0$ and one for each slope $2^{-2^h}$ with $2^h\le k$. Hence
$V(u)\ge c\,\log u\log\log u$ for large $u$. By
\eqref{h:lower} the halo function is at least
$c\,u\log u\log\log u$. The slopes of the parallelograms of $\mathcal
B_\Omega$ belong to $\Omega$, so that $\mathcal B_\Omega$ is contained in the
basis of all parallelograms with vertical sides and the slopes of $\Omega$. The
upper estimate and \eqref{eq:conj} for both bases follow from
Corollary~\ref{cor:real} below. Indeed, each interval $[a,2a)$,
$a\ge1$, contains at most one power $2^h$. The proof of the upper
estimate there does not use (d).
\end{proof}

We see where the two logarithms in the basis of Str\"omberg come from.
One counts the heights and the other counts the slopes at one height.

Str\"omberg \cite[Sections~2 and~8]{Str} prescribed the angles $2^{-j}$
of the long sides of the rectangles. He obtained a lower estimate of
this order with a disc in place of the square. To see directly that both
estimates hold for these angles, put $\theta_j=\tan(2^{-j})$, $j\ge1$.
Since $\theta_{j+1}\le\theta_j/2$, the end of Section~\ref{sec:lac}
gives the upper estimate. For the lower one use the sets $A_v$ above
with the slopes $\theta_j$, $1\le j\le k$, at height $k$. By the mean
value theorem these slopes differ by at least $2^{-k}$. Thus the sets
are still disjoint and each has area $u\log2$. The parallelogram used
for each set lies in a rectangle with its long side in the prescribed
direction, as in (b). Adding one initial angle does not change the order.

Str\"omberg also foresaw that in the $m$-th generation one should expect
$m+1$ logarithms \cite[Sections~7 and~8]{Str}. By (c) the exponent
$m+1$ in Theorem~\ref{th:finite} cannot be made smaller.

The number of the marked vertices does not always give the right order. If in
one direction only the thicknesses $2^{-2^i}$ are taken, then $V(u)$ is of
order $\log\log u$, while the halo function is of order $u\log u$. In this
case the square must be replaced by the sets of Stokolos.

\bigskip

In rank zero there is nothing between $u$ and $u\log u$. The same is true for
every basis of convex sets in the plane. Moriy\'on proved that the halo function of a homothecy invariant
Busemann--Feller basis is of order $u$ if and only if the basis differentiates the integrals of all functions of $L$
\cite[Appendix~III]{G}. We show that otherwise, for convex sets in the plane, it is at least of order $u\log u$.

\begin{theorem}\label{th:jump}
Let $\mathcal B$ be a homothecy invariant basis of convex sets in the plane. If
the number of its marked vertices is finite, $\varphi_{\mathcal B}(u)$ is of order
$u$. If it is infinite,
\begin{equation}
  \varphi_{\mathcal B}(u)\ge c\,u\log u
\end{equation}
for all large $u$, where $c>0$ is an absolute constant. Hence no such basis
differentiates the integrals of all functions of the class $L(\log L)^\beta$ with
some $0<\beta<1$, unless it differentiates the integrals of all functions of $L$.
\end{theorem}

\begin{proof}
Here is the idea. For one direction the sets were constructed by Stokolos \cite{St}. They are made of
periodic conditions: a point belongs to $E$ if certain binary digits of $x$ and of $y$ are zeros. The marked
vertices may now stand far from a single path. But there are only finitely
many on each line, and we can choose a sequence for which the slopes converge.
Then we turn the limit direction into the horizontal one. We choose the periods so that every
parallelogram sees some of the conditions as fixed, and passes through whole periods of all the
others. Then the averages are computed exactly.

If the number of the marked vertices is finite, $M_{\mathcal B}$ is of weak type
$(1,1)$, and $\varphi_{\mathcal B}(u)\ge u$ always. Let the number be
infinite. Choose one of the four parts with infinitely many marked
vertices and let $\mathcal P$ be its dyadic basis. By the comparison in
Section~\ref{sec:finite},
$\varphi_{\mathcal B}(Cu)\ge\varphi_{\mathcal P}(u)$ with an absolute
$C$. We may therefore suppose that $\mathcal B$ itself consists of
dyadic parallelograms.

We first choose the parallelograms. There are finitely many vertices on every
line. So there is a sequence of marked vertices whose thicknesses tend to zero and
whose slopes converge to a number $\theta$. The map $(x,y)\mapsto(x,y-\theta x)$
does not change the halo function. After it we have parallelograms with the
thicknesses $w_i$, which are powers of two, and with the slopes $\sigma_i$, and
\begin{equation}
  \delta_i=\max(w_i,|\sigma_i|)\to0 .
\end{equation}
The $i$-th parallelogram will be taken with the horizontal length $t_i=64^{i-1}$. It is contained in a box with
the sides $t_i$ and $2t_i\delta_i$.

Let $m\ge2$. For $1\le i\le m$ put $p_i=64t_i$, and let $q_i$ be the smallest power of two which is not less than
$64t_i\delta_i$. Passing to a subsequence, we may assume that
\begin{equation}\label{j:choice}
  q_{i+1}\le w_it_i,\qquad1\le i<m .
\end{equation}
Indeed, when the $i$-th parallelogram has been chosen, the right side is a fixed positive number, and
$\delta_{i+1}$ may be as small as we please.

Now we construct the set $E$. Let $X_i$ be the set of
the points $(x,y)$ for which the fractional part of $x/p_i$ is less than $1/2$, and
$Y_i$ the set of those for which the fractional part of $y/q_i$ is less than
$1/2$. Each of these conditions means that a certain binary digit of $x$ or of $y$
is zero. By \eqref{j:choice} the $2m$ digits are different, so the conditions are independent. Let $D$
be a common multiple of all the $p_i$ and $q_i$, and let $E$ be the part of the square
$[0,D)^2$ where all the $2m$ conditions are satisfied. Then
$|E|=2^{-2m}D^2$.

For $1\le i\le m$ let $G_i$ be the part of $[0,D)^2$ where the conditions
\begin{equation}
  X_i,X_{i+1},\dots,X_m\quad\text{and}\quad Y_1,Y_2,\dots,Y_i
\end{equation}
are satisfied. There are $m+1$ of them, and $|G_i|=2^{-m-1}D^2$. The shortest of their periods are $p_i$ in $x$ and
$q_i$ in $y$. So $G_i$ consists of whole boxes with the sides $p_i/2=32t_i$ and $q_i/2\ge32t_i\delta_i$.

In every such box remove the points whose distance from a vertical side is less than $t_i$, and those whose distance
from a horizontal side is less than $t_i\delta_i$. There remain at least $(15/16)^2>3/4$ of the box. Let $G_i'$ be the remaining part of $G_i$.
If a point of $G_i'$ is the centre of a translate $R$ of the $i$-th parallelogram of length $t_i$, then $R$ lies in the same box of $G_i$.

Let us find the average of $\ind_E$ over $R$. On $R$ the conditions of
$G_i$ are satisfied. If $i<m$, the length $w_it_i$ of every vertical
section is a power of two and, by \eqref{j:choice}, a multiple of
$q_{i+1}$. This is a common period of $Y_{i+1},\dots,Y_m$. These
conditions therefore leave exactly the part $2^{-(m-i)}$ of every
section. For $i=m$ the whole section remains. If $i>1$, the projection
of $R$ to the $x$-axis has length $t_i=p_{i-1}$, a common period of
$X_1,\dots,X_{i-1}$.
The conditions on $x$ leave the part $2^{-(i-1)}$, also for $i=1$.
Hence the average is
\begin{equation}
  2^{-(m-i)}\,2^{-(i-1)}=2^{1-m} .
\end{equation}
The slope of $R$ plays no role here.

It remains to estimate the area of the union of the sets $G_i'$.
For $i>1$ a point of $G_i$ which belongs to some $G_j$ with $j<i$
satisfies the condition $X_{i-1}$, which is not among the conditions of
$G_i$. Hence $G_1\cup\dots\cup G_{i-1}$ covers at most one half of $G_i$, and at least
one quarter of $G_i$ lies in $G_i'$ and outside $G_1\cup\dots\cup G_{i-1}$. These
parts are disjoint for different $i$. So
\begin{equation}
  |\{M_{\mathcal B}\ind_E\ge2^{1-m}\}|\ge\frac m4\,2^{-m-1}D^2
  =\frac m8\,2^m|E| ,
\end{equation}
and $\varphi_{\mathcal B}(2^m)\ge m2^m/8$. Since $\varphi_{\mathcal B}(u)/u$ does
not decrease (Lemma~\ref{lm:product} below), the estimate is proved for all large
$u$.

It remains to prove the last assertion. By a theorem of de Guzm\'an
\cite[Chapter~VIII, Theorem~1.1, p.~180]{G} a homothecy invariant
Busemann--Feller density basis fails to differentiate the integrals of
all functions of $\Phi(L)$ if $\Phi$ does not decrease and
$\varphi_{\mathcal B}(u)/\Phi(u)\to\infty$ as $u\to\infty$. As in
Section~\ref{sec:HS}, we may replace the convex sets by their interiors.
Put $\Phi(t)=t(1+\log^+t)^\beta$ with $0<\beta<1$. If there are
infinitely many marked vertices, the quotient tends to infinity. And a basis which is not a density basis does not
differentiate even the integrals of all bounded functions.
\end{proof}

In the last theorem the constant was not important. If we take more care, we get an estimate without any
unknown constant.

\begin{theorem}\label{th:strong}
Let $\mathcal B$ be a homothecy invariant basis of convex sets in the plane whose eccentricities are not
bounded. Then
\begin{equation}\label{s:halo}
  \varphi_{\mathcal B}(u)\ge u(1+\log u),\qquad u>1 ,
\end{equation}
and
\begin{equation}\label{s:norm}
  \|M_{\mathcal B}\|_{L^p\to L^p}\ge\Bigl(\frac p{p-1}\Bigr)^2,\qquad1<p<\infty .
\end{equation}
\end{theorem}

\begin{proof}
Here is the idea. Replace the plane by two sequences of binary digits, one for $x$ and one for $y$. Instead of the
convex sets take the sets on which the first $i$ digits of $x$ and the first $j$ digits of $y$ are given. For such sets the
extremal examples are found by a direct computation. We shall show that a basis with
unbounded eccentricities contains, up to an error as small as we please, the averages over all these sets at once. For
this it is enough to read the digits on scales which are very far from one another.

\emph{The digits.} Consider two rows of $k$ digits, each of them $0$ or $1$, and give all the $2^{2k}$ possibilities the same weight. For a
nonnegative function $f$ of these digits let $M_kf$ be the largest of its means over the sets on which the first $i$ digits of
the first row and the first $j$ digits of the second row are fixed, $0\le i,j\le k$. We show
that for every $\ep>0$ there is a function $F$ on the unit square, equal to zero outside it, which has there the same
distribution as $f$, and such that
\begin{equation}\label{s:transfer}
  M_{\mathcal B}F\ge M_kf-3\ep\max f
\end{equation}
outside a set of measure at most $8(k+1)\ep$. In $M_kf$ we take the digits which correspond to the point.

We need one remark on convex sets. Let $a$ and $b$ be points of a convex set $K$, let $b-a=Hv$, where $v$ is a vector and $H>0$, and let
$0\le s\le H$. Then
\[
  K\cap(K+sv)\supset\Bigl(1-\frac sH\Bigr)K+\frac sH\,b .
\]
The right side lies in $K$, and if we subtract $sv$, we get
$(1-s/H)K+(s/H)a$, which also lies in $K$. Thus each of the two sets
loses at most the part $1-(1-s/H)^2\le2s/H$ of its area outside the
other. For $0\le F_1\le\beta$ the two integrals over these differences
are nonnegative. Their difference in absolute value is at most the
larger of them. Hence a shift changes the average by at most
$2\beta s/H$. Averaging over the shifts $0\le s\le h$, where
$0<h\le H$, we get an error of at most $\beta h/H$.

We choose the sets. Let their diameters be one. The eccentricities are not bounded, so there are sets in
$\mathcal B$ which are as narrow as we please. Choose a sequence of them for which the widths tend to zero and the
directions of the diameters converge. Let the limit direction be that of the $x$-axis. For every
$t>0$ we can now find in $\mathcal B$ a set whose projection to the $x$-axis has the length $t$ and whose projection to
the $y$-axis is as short as we please.

We may assume that $\ep<1/8$. Put $P_0=Q_0=1$, and choose one after another positive numbers $t_i$ and powers of two $P_i$ with
\[
  t_i\le\ep P_i,\qquad P_{i+1}\le\ep t_i,\qquad0\le i\le k .
\]
Then for $j=0,1,\dots,k$ choose the sets $K_{0j},\dots,K_{kj}$ in $\mathcal B$, such that the projection of $K_{ij}$ to
the $x$-axis has the length $t_i$, and that to the $y$-axis is at most $\ep Q_j$. Take in each of them a vertical chord, let $w_{ij}>0$ be its length, and choose
a power of two $Q_{j+1}\le\ep\min_iw_{ij}$.

Now we define $F$. On the unit square the digits of the first row are
$\lfloor2x/P_i\rfloor\bmod2$, and those of the second row are $\lfloor2y/Q_j\rfloor\bmod2$, $1\le i,j\le k$. These are
binary digits of $x$ and of $y$ on different places. So all the possibilities have the same area, and $F$, the value of $f$ on these
digits, has the same distribution as $f$.

Remove the points of the square for which the distance from $x$ to the nearest multiple of $P_i/2$ is less than $\ep P_i$ for some $i$, and those
for which the distance from $y$ to the nearest multiple of $Q_j/2$ is less than $\ep Q_j$ for some $j$, $0\le i,j\le k$. Their measure is at
most $8(k+1)\ep$. Take one of the remaining points and place each of the sets $K_{ij}$ so that the point lies inside it. On
the whole set $K_{ij}$ the first $i$ digits of $x$ and the first $j$ digits of $y$ are the same as at our point. Let $F_1$ be the function of $x$
and $y$ in the whole plane which we get if these digits are fixed and the others are computed as before. It coincides with $F$ on $K_{ij}$.

As a function of $y$, $F_1$ has the period $Q_{j+1}$, and the vertical chord is longer, $w_{ij}\ge Q_{j+1}/\ep$. By our remark we
may replace $F_1$ by its mean over a period in $y$. The error is at most
$\ep\max f$. We get a function of $x$ only, with period $P_{i+1}$. In
$K_{ij}$ there is a chord whose projection to the $x$-axis is longer
than $t_i/2\ge P_{i+1}/(2\ep)$. The chord need not be horizontal. We
move along it until the horizontal displacement is $P_{i+1}$. Averaging
over these shifts gives the mean over a period in $x$, with an error
of at most $2\ep\max f$. There remains the mean of $f$ over all the
digits which are not fixed. If no digits of a row are left, we omit
the corresponding step. Thus \eqref{s:transfer} is proved.

\emph{The halo function.} Divide the digits of each row into $m\ge2$ blocks of the same length. Let $0<a<1$ be a binary
fraction. If the blocks are long enough, we can choose among the possible values of a block exactly the part $a$. We call these values good. Let $f$ be the characteristic function of
the set where all the $2m$ blocks are good. Its measure is $a^{2m}$.

For $1\le i\le m$ let $G_i$ be the set where the first $m-i+1$ blocks of the first row and the first $i$ blocks of the second
row are good. If these blocks are fixed, $m-1$ other blocks remain, and the mean of $f$ is $a^{m-1}$. So $M_kf\ge a^{m-1}$ on all the sets
$G_i$. The measure of $G_i$ is $a^{m+1}$. If $i>1$, a point of $G_i$ belongs to one of the preceding sets if and only if one more
block of the first row is good, the block with the number $m-i+2$. So $G_i$ adds exactly the part $1-a$ of its measure, and
\begin{equation}
  \Bigl|\bigcup_iG_i\Bigr|=a^{m+1}\bigl(1+(m-1)(1-a)\bigr).
\end{equation}

Fix $u>1$ and choose $a$ with $a^{m-1}>1/u$. Keep $m,a,k$ fixed.
For $3\ep<a^{m-1}-1/u$ the level set in the plane contains the part of
$\bigcup_iG_i$ outside the exceptional set in \eqref{s:transfer}.
Letting $\ep$ tend to zero and dividing by $a^{2m}$, we get
\[
  \varphi_{\mathcal B}(u)\ge a^{1-m}\bigl(1+(m-1)(1-a)\bigr).
\]
Let $a$ decrease through binary fractions to $u^{-1/(m-1)}$. The right
side tends to $u\bigl(1+(m-1)(1-u^{-1/(m-1)})\bigr)$. When $m\to\infty$,
this tends to $u(1+\log u)$.

\emph{The norm.} Take again blocks, $m$ in each row. Let $J$ be the number of the good blocks with which the first row begins, up to the
first block which is not good, and put $v=a^{-J/p}$. The probability that $J=j$ is $a^j(1-a)$ for $j<m$, and $a^m$ for $j=m$. Hence
$\int v^p=m(1-a)+1$, and every $j<m$ gives the same contribution $1-a$. Let $J=j<m$, and fix the first $j$ blocks. The mean of $v$ is
\[
  v\,\Bigl((1-a)\sum_{r=0}^{m-j-1}a^{r/p'}+a^{(m-j)/p'}\Bigr),\qquad p'=\frac p{p-1} .
\]

Put $f$ equal to the product of $v$ on the first row and the same
function on the second. First keep $a,m,k$ fixed and let $\ep\to0$
in \eqref{s:transfer}. Since $F$ has the same distribution as $f$
on the unit square, we obtain
$\|M_{\mathcal B}\|_{L^p\to L^p}\ge\|M_k f\|_p/\|f\|_p$.
Here it matters that we let $\ep$ tend to zero first, since
$\max f=a^{-2m/p}$.

Now keep $a$ fixed and let $m\to\infty$. The factor in parentheses
tends to $(1-a)/(1-a^{1/p'})$ as $m-j\to\infty$. Each $j<m$ contributes
the same amount $1-a$ to $\int v^p$, so we may take the arithmetic mean
of the $p$-th powers of these factors. The last term, $j=m$, contributes
only $1$ to $\int v^p$. Since $M_kf$ is at least the product of the
two means, we get
\[
  \|M_{\mathcal B}\|_{L^p\to L^p}\ge
  \Bigl(\frac{1-a}{1-a^{1/p'}}\Bigr)^2 .
\]
Letting $a$ increase to one through binary fractions proves \eqref{s:norm}.
\end{proof}

The same estimates hold in $\mathbb R^n$, $n>2$, if the ratio of the
$n$-th power of the diameter to the volume is unbounded. Take sets
of diameter one whose volumes tend to zero and translate them so that
they contain the origin. A subsequence of their closures converges in
the Hausdorff metric. The limit has diameter one and lies in a
hyperplane, since otherwise the sets would contain simplices of volume
bounded away from zero. Take the $x$-axis along a diameter of the limit
and the $y$-axis normal to this hyperplane. When the projection on
the $x$-axis is scaled to length $t_i$, the diameter is eventually at
most $2t_i$ and the projection on the $y$-axis tends to zero.

On the unit cube use the same function of $x$ and $y$ and put it equal
to zero outside the cube. Omit also the strips of width $2\ep$ along
the remaining faces. The copies used above then lie in the cube. In
the estimate for a shift we now have $1-(1-s/H)^n\le ns/H$. For fixed
$n$ both the error and the measure omitted still tend to zero with $\ep$.

\bigskip

There is a second gap of the same kind as in Theorem~\ref{th:jump}. Let all thicknesses be allowed. If the number of directions
is finite, the halo function is of order $u\log u$. By (d) an infinite set of
directions may cost only $\log\log u$ more. It cannot cost less, whatever the
directions are.

\begin{theorem}\label{th:gap}
Let $\Omega$ be an infinite set of real numbers, and let $\mathcal P_\Omega$ be
the basis of all parallelograms with vertical sides and the slopes
$\theta\in\Omega$. Then
\begin{equation}
  \varphi_{\mathcal P_\Omega}(u)\ge c\,u\log u\,\log\log u
\end{equation}
for all large $u$, where $c>0$ is an absolute constant. If
$\Omega\subset[0,1)$, the same is true for the basis $\mathcal B_\Omega$.
\end{theorem}

\begin{proof}
Here is the idea. A square is not enough now, because we know nothing about
the number of the vertices of a given height. We take for $E$ a product of two
periodic sets with many gaps. For a slope $\theta$ the points of $E$ are seen
along the lines $y-\theta x=z$, and we want only few $z$ to be good. This is so
if the frequency $n$ of one of the gaps is such that $n\theta$ is again such a
frequency. For $k$ slopes we take as frequencies the products of the slopes.
There are $2^k$ of them, and each slope connects one half of them with the
other half. So $N=2^k$ frequencies serve $k=\log_2N$ slopes. The first of
these numbers becomes $\log u$, and the second becomes $\log\log u$.

We first choose the slopes. The map $(x,y)\mapsto(x,ay+bx)$, $a\ne0$,
keeps the sides vertical and replaces $\theta$ by $a\theta+b$. The
halo function does not change, since all thicknesses are allowed.
Let $k\ge1$. We can choose $a,b$ so that $a\Omega+b$ contains distinct
slopes $\theta_1,\dots,\theta_k\in(0,1)$ for which the $2^k$ products
\begin{equation}
  \rho_S=\prod_{i\in S}\theta_i,\qquad S\subset\{1,\dots,k\},\quad
  \rho_\varnothing=1,
\end{equation}
are so far apart that the larger of any two is at least $10^6$ times
the smaller.

If $\Omega$ has a finite limit point, we move it to zero, and we may assume that
there are positive slopes which tend to zero. We take each new slope less than
$10^{-6}$ times the least of the products already formed. If there is no finite
limit point, we may assume that there are positive slopes which tend to
infinity. Among them choose $s_1>10^6$ and then
$s_{i+1}>10^6s_1\cdots s_i$. Put $\theta_i=s_i/A$ with
$A>10^6s_1\cdots s_k$. Two products with the same number
of factors are compared by the largest index which belongs to one of them only.
If the numbers of factors are different, the ratio is at least
$A/(s_1\cdots s_k)>10^6$.

Now we construct the set $E$. Put $N=2^k$ and $\ep=2^{-10}$.
Let $T$ be a positive integer with
$T|\theta_i-\theta_j|\ge2$ for $i\ne j$. By Dirichlet's theorem on simultaneous
approximation there are arbitrarily large integers $q$ such that the distance
from $q\rho_S$ to the nearest integer is less than $\ep/(10T)$ for every $S$.
Let $n_S$ be this nearest integer multiplied by $T$. If $q$ is large, the
numbers $n_S$ are positive and the larger of any two is at least
$10^5$ times the smaller. Since $|n_S-Tq\rho_S|<\ep/10$ and
$\theta_i<1$, we have
\begin{equation}\label{g:link}
  |n_S\theta_i-n_{S\cup\{i\}}|<\ep/5,\qquad i\notin S .
\end{equation}

Let $\{t\}$ be the fractional part of $t$, and let $X$ be the set of the real
numbers $x$ with $\{n_Sx\}<\ep$ for every $S$. This set has the period $1/T$.
We denote by $|X|$ its measure on one unit interval. Then
\begin{equation}\label{g:dense}
  |X|\ge(\ep/2)^N .
\end{equation}
Indeed, take the frequencies in increasing order. An interval of length
$\ep/n$, allowed by the frequency $n$, contains at least $\ep n'/n-2$
whole periods of the next frequency $n'$. Keep in each whole period the
interval of length $\ep/n'$ allowed by $n'$. Since $n'/n\ge10^5$, at
least the part $\ep/2$ of the former interval remains.

Conversely, consider the $z$ for which the distance from $n_Sz$ to the integers
is at most $2\ep$ for every $S$ of some collection of $v$ sets. The measure of
these $z$ on a unit interval is at most $(8\ep)^v$. Indeed, an interval of
length $4\ep/n$ meets at most $4\ep n'/n+2$ of the intervals of length
$4\ep/n'$ which belong to the next frequency, and their total length is at most
$8\ep\cdot4\ep/n$.

Consider one slope. For $\theta=\theta_i$ put
\begin{equation}
  F_i(z)=\int_0^1\ind_X(x)\,\ind_X(z+\theta_ix)\dd x .
\end{equation}
This function has the period $1/T$ and the mean $p=|X|^2$. Let $F_i(z)>0$. Then
there is an $x\in[0,1]$ with $x\in X$ and $z+\theta_ix\in X$. If $i\notin S$,
then by \eqref{g:link} the number $n_S\theta_ix$ differs from $n_{S\cup\{i\}}x$
by less than $\ep/5$, so that the distance from $n_Sz$ to the integers is at
most $2\ep$. There are $N/2$ such sets $S$. Hence $F_i$ is positive only on a set
of measure at most $(8\ep)^{N/2}=2^{-7N/2}$ on a unit interval.

Let $\ell$ be an integer with $N\le\ell\le2N$. Divide the line into
intervals of length $1/T$, bisect them
again and again, and stop at the first interval on which the mean of $F_i$ is
greater than $2^\ell p$. Outside the stopped intervals $F_i\le2^\ell p$ almost
everywhere. So this part of a unit interval carries at most
$2^\ell p\,2^{-7N/2}\le p/2$ of the integral. On a stopped interval the mean is
at most $2^{\ell+1}p$. Therefore the union $Z_{i,\ell}$ of the stopped intervals
has the period $1/T$, and its measure on a unit interval satisfies
\begin{equation}\label{g:stop}
  2^{-\ell-2}\le|Z_{i,\ell}|\le2^{-\ell} .
\end{equation}

Now we find the points where the averages are large. Put $H=2^{2N+3}$ and
\begin{equation}
  E=(X\cap[0,1])\times(X\cap[-H,2H]),\qquad|E|=3Hp .
\end{equation}
Consider the strip $2^{\ell-1}<x<2^\ell$, $0<y<H$, and in it the set
$G_{i,\ell}$ of the points with $y-\theta_ix\in Z_{i,\ell}$
(Figure~\ref{fig:strips}). For such a point let $J$ be the stopped interval which
contains $y-\theta_ix$. The parallelogram
\begin{equation}
  0<x'<2^\ell,\qquad y'-\theta_ix'\in J
\end{equation}
contains the point. The part of it with $x'<1$ lies in $[0,1]\times[-H,2H]$, and
the average of $\ind_E$ over the whole parallelogram is $2^{-\ell}$ times the
mean of $F_i$ on $J$, that is, greater than $p$.

\begin{figure}[!ht]
\centering
\begin{tikzpicture}[x=0.95cm,y=1.05cm,line cap=round,line join=round]
  \draw[->,line width=0.4pt] (-0.4,0)--(11.6,0) node[below] {$x$};
  \draw[->,line width=0.4pt] (0,-1.2)--(0,3.9) node[left] {$y$};
  \filldraw[fill=black!14,line width=0.4pt] (0,0.5)--(10,1.8)--(10,2.1)--(0,0.8)--cycle;
  \foreach \x in {0.1,0.42,0.74} \foreach \y in {-0.95,-0.65,...,3.4}
    \fill (\x,\y) rectangle ++(0.13,0.1);
  \draw[densely dotted,line width=0.5pt] (1,-1.1)--(1,3.6);
  \draw[line width=0.6pt] (5,0) rectangle (10,3);
  \node[below right=1pt] at (1,0) {$1$};
  \node[below] at (5,0) {$2^{\ell-1}$}; \node[below] at (10,0) {$2^{\ell}$};
  \node[right] at (10,3) {$H$};
  \fill (8.2,1.72) circle (1.6pt);
  \node[left] at (0,0.65) {$J$};
  \node[above] at (3,3.0) {$E$}; \draw[line width=0.4pt] (2.8,3.2)--(0.95,2.9);
\end{tikzpicture}
\caption{The set $E$ lies over $0\le x\le1$. The mean of $F_i$ on
$J$ is greater than $2^\ell p$. The parallelogram of length $2^\ell$
which starts from $J$ reaches the strip $2^{\ell-1}<x<2^\ell$.}
\label{fig:strips}
\end{figure}
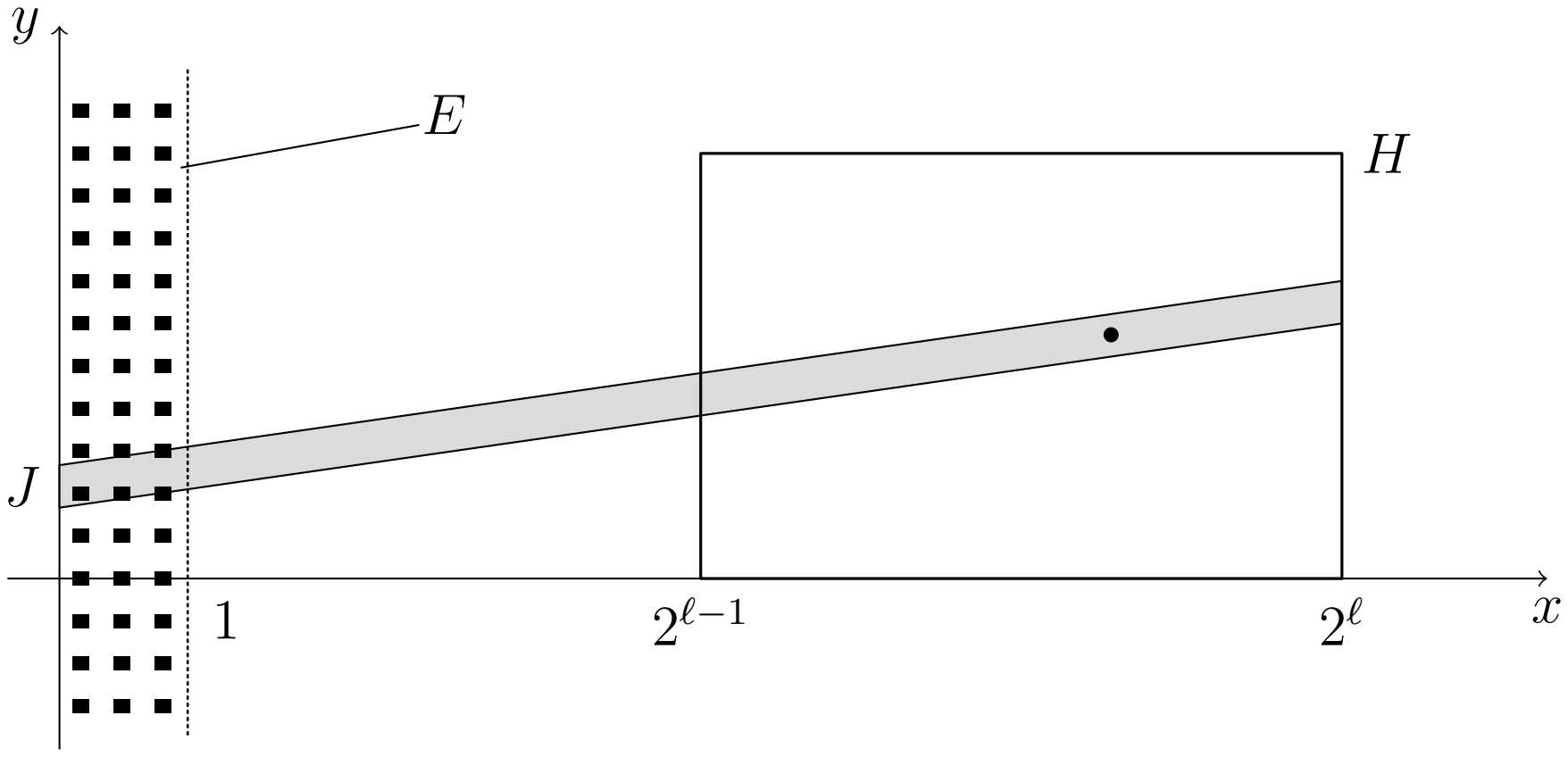

It remains to find the area of the union of the sets $G_{i,\ell}$. For given
$x$ the variable $y$ runs over whole periods. So $G_{i,\ell}$ occupies in the
strip the part $|Z_{i,\ell}|$, and by \eqref{g:stop} its area is at least
$2^{\ell-1}H2^{-\ell-2}=H/8$. For two slopes $\theta_i$, $\theta_j$ fix
$z=y-\theta_ix$ modulo one. When $x$ runs through $(2^{\ell-1},2^\ell)$, the
difference $(\theta_i-\theta_j)x$ runs over at least one whole period, since
$T|\theta_i-\theta_j|\ge2$. Hence the intersection occupies at most the part
$2|Z_{i,\ell}||Z_{j,\ell}|$ of the strip. As $k2^{-N}$ is small for large $k$,
the intersections take away at most half of the sum of the areas, and the union
over $i$ has area at least $kH/16$. The strips with different $\ell$ are
disjoint, and there are more than $N$ of them. Thus
\begin{equation}
  |\{M_{\mathcal P_{a\Omega+b}}\ind_E>p\}|\ge\tfrac1{16}NkH
      =\frac{Nk}{48p}\,|E| .
\end{equation}
The halo functions of $\mathcal P_{a\Omega+b}$ and $\mathcal P_\Omega$
are the same. By \eqref{g:dense}, $1/p\le2^{22N}$. Given a large $u$, take the
largest $N=2^k$ with $2^{22N}\le u$. Then $N>(\log_2u)/44$.
By Lemma~\ref{lm:product} below, $\varphi(u)/u$ does not decrease.
Its value at $1/p$ is at least $Nk/48$, and hence so is its value at
$u$. Since $k=\log_2N$, this proves the first assertion.

Let now $\Omega\subset[0,1)$. It has a finite limit point, so in the
choice of slopes we used only a translation and possibly a reflection
of the set of slopes. Apply the inverse map to $E$ and to the witnessing
parallelograms. Since $|a|=1$, their horizontal lengths and vertical side
lengths are unchanged, and their slopes $\sigma_i=(\theta_i-b)/a$
belong to $\Omega$.

Put $X=2^\ell$ and $w=|J|/X\le1$. Choose $j$ with
$w\le2^{-j}<2w$ and take the vertex $v$ of height $j$ for which
$\sigma_i\in I_v$. Now $v$ belongs to $T(\Omega)$. On our parallelogram
$y-\theta_vx$ varies by at most $(w+2^{-j})X\le2\cdot2^{-j}X$. Hence a
translate of $2XP_v$ contains it. The ratio of the areas is
$4\cdot2^{-j}/w<8$, so we have only to replace the level $p$ by $p/8$.
This proves the assertion for $\mathcal B_\Omega$.
\end{proof}

The same construction gives more if the sums of the slopes are also allowed. Let
all thicknesses be taken for all the sums of $n$ different members of a sequence
of positive numbers which tends to zero. Then
\begin{equation}
  \varphi(u)\ge c_n\,u\log u\,(\log\log u)^n
\end{equation}
for large $u$. Put $\ep_n=2^{-3\cdot2^n}/(12n)$. Choose
$\theta_1,\dots,\theta_k$ from the sequence as above, with the ratio
of the larger of any two products to the smaller at least $100/\ep_n$.
The $\binom kn$ sums $\theta_J=\sum_{i\in J}\theta_i$, $|J|=n$, are
distinct, since the first term at which two sums differ exceeds the sum
of all the following terms. All the sums are less than one. Choose $T$
so that $T|\theta_J-\theta_{J'}|\ge2$ for distinct sums, and only then
apply Dirichlet's theorem with $\ep_n$ in place of $\ep$.

For $S$ disjoint from $J$, \eqref{g:link} gives
$|n_S\theta_J-\sum_{i\in J}n_{S\cup\{i\}}|<n\ep_n/5$.
Thus where the function corresponding to $F_i$ is positive, the distance
from $n_Sz$ to the integers is at most $3n\ep_n$. There are $N/2^n$
such sets $S$. The part of a unit interval left by these conditions
is at most $(12n\ep_n)^{N/2^n}=2^{-3N}$. Even for $\ell=2N$ the
unstopped part carries at most $2^{-N}p$ of the integral. The same
argument now gives $\binom kn$ slopes in each strip, since
$\binom{k}{n}2^{-N}\to0$ for fixed $n$. As $1/p\le(2/\ep_n)^{2N}$,
the same choice of $N$ with $22$ replaced by
$2\log_2(2/\ep_n)$ proves the estimate.

For every basis of finite rank the conjecture is true up to a very slowly
growing factor. Put $L(t)=1+\log^+t$ and $L_3(t)=L(L(L(t)))$, with
$L(0)=1$. Thus $L_3(t)$ grows as $\log\log\log t$.

\begin{theorem}\label{th:triple}
Let $\mathcal B$ be a homothecy invariant basis of convex sets in the plane whose
rank is at most $m$. Then
\begin{equation}
  |\{M_{\mathcal B}f>\alpha\}|\le C_m\int_{\R^2}
  \varphi_{\mathcal B}\Bigl(\frac{|f|}\alpha\Bigr)
  L_3\Bigl(\frac{|f|}\alpha\Bigr)^{m+2},\qquad\alpha>0 .
\end{equation}
\end{theorem}

\begin{proof}
Put $h(t)=\varphi_{\mathcal B}(t)/t$ for $t>0$ and $h(0)=1$.
For a function bounded by $T$ we shall see that the cost of the weak
type estimate at level one is $h(T)$ times its integral. This suggests
grouping the values of $f$ for which $h(f)$ is of the same size.

There is one difficulty. The maximal function of the sum can exceed
one where each of the maximal functions of the summands is small.
We must therefore estimate each layer at small levels too. This is
why we shall take the value of $h$ at a somewhat larger argument.
Up to height $t$ we need at most $C_m(1+\log\log t)$ layers for
large $t$. Taking the logarithm of this number gives the third logarithm.

We first compare the halo function at different levels. Hagelstein
and Stokolos \cite{HST} passed from one level to all the others by
iteration. We need an inequality for a product. In the following
lemma the rank may be infinite and the halo function may take the
value $+\infty$.

\begin{lemma}\label{lm:product}
The function $h$ does not decrease. For $T>1$
\begin{equation}\label{purify}
  |\{M_{\mathcal B}g>1\}|\le h(T)\int g,\qquad 0\le g\le T .
\end{equation}
With an absolute constant $C$
\begin{equation}\label{product}
  h(uv)\le C\,h(u)\,h(Cv),\qquad u,v>1 .
\end{equation}
\end{lemma}

\begin{proof}[Proof of Lemma~\ref{lm:product}]
We may take the interiors of the sets of the basis. Suppose first
that $g$ has bounded support and $0\le g\le T$. Cover a compact subset
of $\{M_{\mathcal B}g>1\}$ by finitely many sets $K$ of the basis on
which the average of $g$ is greater than one. They divide the plane
into finitely many pieces. In each piece choose, within the support
of $g$, a subset of measure $1/T$ times the integral of $g$ over the
piece. Their union $E$ is bounded, $T|E|=\int g$ and
$\int_K T\ind_E=\int_K g$ for every chosen $K$. Thus the average of
$\ind_E$ on each $K$ exceeds $1/T$. This proves \eqref{purify}.
Truncation gives the general case.

For $1<s<T$ apply \eqref{purify} to $g=s\ind_E$. We get
$\varphi_{\mathcal B}(s)\le s\,h(T)$, that is, $h(s)\le h(T)$.
Also $h(T)\ge1$. Indeed, take a copy $E$ of a member $K$ of the basis
inside $K$ and let $|E|/|K|$ decrease to $1/T$ from above.

To prove \eqref{product}, take a bounded measurable set $E$ and put
$H_u=\{M_{\mathcal B}\ind_E>1/u\}$. Suppose that the average of
$\ind_E$ over a set $K\in\mathcal B$ is greater than $1/(uv)$. After
an affine map we may assume that $K$ contains the unit disc and lies in the disc
of radius $b$ with the centre zero, where $b$ is absolute. At almost every point
$z\in E\cap K$ there is a largest $r>0$ such that the average of $\ind_E$ over
$z+rK$ is at least $\min(2/u,(1+1/u)/2)$. Indeed, the average is
continuous in $r$, tends to one as $r\downarrow0$ and tends to zero
as $r\to\infty$. Since the chosen level exceeds $1/u$, all these
copies lie in $H_u$. If $r>2b$ for one of them, it contains $K$, and
$K\subset H_u$.

Otherwise all the copies lie in $K^*=(2b^2+b+1)K$. Cover at least
half the measure of $E\cap K$ by finitely many copies, and
choose disjoint ones among them, in the order of decreasing $r$. The copies
$z+4brK$ of the chosen ones cover all the others. Since $r$ was the largest, the
average of $\ind_E$ over $z+4brK$ is at most $2/u$. Hence
\begin{equation}
  |H_u\cap K^*|\ge\sum |z+rK|\ge\frac{u}{64b^2}|E\cap K|
     >\frac{|K|}{64b^2v}.
\end{equation}
Thus the average of $\ind_{H_u}$ over $K^*$ is greater than
$1/(Cv)$ with an absolute $C$. In the first case we have this
estimate on $K$ itself. Hence the points where
$M_{\mathcal B}\ind_E>1/(uv)$ belong to the set where
$M_{\mathcal B}\ind_{H_u}>1/(Cv)$.
If $H_u$ is unbounded, apply the definition of the halo function to
$H_u\cap[-R,R]^2$ and let $R\to\infty$. We obtain
$\varphi_{\mathcal B}(uv)\le\varphi_{\mathcal B}(u)\varphi_{\mathcal B}(Cv)$.
Division by $uv$ gives \eqref{product}.
\end{proof}

We return to the theorem. Let $\alpha=1$, and let $f\ge0$ be bounded and of bounded support. By
Theorem~\ref{th:finite}
\begin{equation}\label{hrank}
  h(t)\le C_mL(t)^{m+1} .
\end{equation}
The constants in the rest of the proof depend only on $m$.
By \eqref{product} and \eqref{hrank}, for each fixed $A>1$ we have
$h(At)\le C_{m,A}h(t)$. Put
\[
  w(t)=1+\log h(t),\qquad t>0,\qquad w(0)=1 .
\]
This function does not decrease, and by \eqref{hrank} $w(t)\le CL(L(t))$. We prove a little more than the
theorem states, namely
\begin{equation}\label{local}
  |\{M_{\mathcal B}f>1\}|\le C\int_{\R^2}f\,h\bigl(f\,w(f)^2\bigr)\bigl(1+\log w(f)\bigr) .
\end{equation}
The theorem follows from this. Indeed, by \eqref{product} and \eqref{hrank}
\begin{equation}\label{hw}
  h\bigl(t\,w(t)^2\bigr)\le C\,h(t)\bigl(1+\log w(t)\bigr)^{m+1},
\end{equation}
and $1+\log w(t)\le CL_3(t)$.

We now use the layers determined by $h(fw(f)^2)$. For $j\ge0$ let
$f_j$ be equal to $f$ where $f>0$ and
\[
  2^j\le h\bigl(f\,w(f)^2\bigr)<2^{j+1},
\]
and to zero elsewhere. Taking logarithms in \eqref{hw}, we get
$j+1\le Cw(f)$ where $f_j>0$. As $w(t)\le CL(L(t))$, this gives the
bound on the number of layers mentioned above. Omit the layers of
measure zero. Put $T_j=\max(2,\|f_j\|_\infty)$ and
$\ep_j=1/(16(j+1)^2)$. Then
\begin{equation}\label{layer}
  h(T_j/\ep_j)\le C2^j .
\end{equation}
If $T_j>2$, choose a point of the layer where $f>T_j/2$. There
$T_j/\ep_j\le32f(j+1)^2\le C f w(f)^2$. Hence
$h(T_j/\ep_j)\le C'h(fw(f)^2)\le C'2^{j+1}$. If $T_j=2$, then
$j+1\le C w(2)$ and \eqref{layer} follows from \eqref{hrank}. This
is where we use the factor $w(f)^2$ in the choice of the layers.

Put $g_j=M_{\mathcal B}f_j$. For $\ep_j\le s\le1$ we have, by
\eqref{purify} for the function $f_j/s$ and by \eqref{layer},
\begin{equation}
  |\{g_j>s\}|\le\frac{h(T_j/s)}s\int f_j
  \le\frac{C2^j}s\int f_j .
\end{equation}

The sets $\{g_j>1\}$ have together the measure at most $C\sum_j2^j\int f_j$.
Remove them. If $M_{\mathcal B}f>1$ at one of the remaining points, then
$\sum_jg_j>1$ there. The terms with $g_j\le\ep_j$
give together less than $1/4$. So the sum of the other terms is greater
than $3/4$. For each layer we have
\begin{equation}
  \begin{split}
    \int_{\{\ep_j<g_j\le1\}}g_j
    &\le \ep_j|\{g_j>\ep_j\}|+\int_{\ep_j}^1|\{g_j>s\}|\,\dd s\\
    &\le C2^j\Bigl(1+\log\frac1{\ep_j}\Bigr)\int f_j
     \le C'2^j(1+\log(j+1))\int f_j .
  \end{split}
\end{equation}
Here $2^j\le h(fw(f)^2)$ and $1+\log(j+1)\le C(1+\log w(f))$ where $f_j>0$. It remains to add over $j$. This gives
\eqref{local}. Truncation gives the theorem for all $f$.
\end{proof}

We see from \eqref{local} how the power $m+2$ arises. Adding the
layers costs one factor $1+\log w$. Comparing $h(tw(t)^2)$ with
$h(t)$ in \eqref{hw} costs another $m+1$ such factors. If
$h(tw(t)^2)\le C h(t)$ for large $t$, the conjecture holds up to
the first power of the triple logarithm.

For arbitrary bases of finite rank the conjecture remains open. Take, for
example, the slopes $0$ and $2^{-h^2}$, $h\ge1$. At the height $k$ there are
now $1+\lfloor\sqrt k\rfloor$ vertices, and \eqref{h:lower} gives
the lower estimate $c\,u\log^{3/2}u$. From above we have only
$C\,u\log^2u$, by Theorem~\ref{th:finite}. We do not know the order of the halo
function of this basis. We shall see in the next section that the order would be
$u\log^{3/2}u$, and the conjecture would be true, if for any two sets of $N$
integers at most $CN^{3/2}$ of the $N^2$ differences were squares.

\section{Slopes given by a set of integers}\label{sec:integers}

Let $\Gamma$ be a nonempty set of positive integers. In this section we consider
the slopes $2^{-m}$ with $m\in\Gamma$, and in rank $n$ the sums of at most $n$
powers of $1/2$, the largest of which has its exponent in $\Gamma$. When $\Gamma$
consists of all positive integers, we obtain the dyadic model of Section~\ref{sec:halo}.
For $\Gamma=\{2^h\}$ the first terms are $2^{-2^h}$. We shall see how the halo
function depends on $\Gamma$.

For the upper estimate we count differences of integers. For finite sets $A$, $B$
of integers let
\[
  \nu_m(A,B)
\]
be the number of $a\in A$ with $a+m\in B$. For an integer $N\ge1$ put
\[
  I(N)=\max_{|A|,|B|\le N}\sum_{m\in\Gamma}\nu_m(A,B),
\]
and let $Q(N)$ be the largest number of elements of $\Gamma$ in an arithmetic
progression of $N$ terms. So $I(N)$ is the largest number of pairs of elements of
two sets of $N$ integers whose difference belongs to $\Gamma$.
It is clear that $N\le I(N)\le N^2$. If the sets are divided into $k$ parts, we
see that $I(kN)\le k^2I(N)$, and in the same way $Q(kN)\le kQ(N)$. If $\Gamma$ is
shifted, $I$ does not change. Put $N(t)=\lceil1+\log^+t\rceil$ for $t>0$.

Let $\Omega_{n,\Gamma}$ consist of zero and the numbers
\[
  2^{-m_1}+\dots+2^{-m_s},\qquad1\le s\le n,\quad m_1<\dots<m_s,\quad
  m_1\in\Gamma ,
\]
where $m_2,\dots,m_s$ are arbitrary integers. Let $\mathcal B_{n,\Gamma}$ be the basis
$\mathcal B_\Omega$ of Section~\ref{sec:halo}, and $\mathcal P_{n,\Gamma}$ the
basis of all parallelograms with vertical sides and the slopes
of $\Omega=\Omega_{n,\Gamma}$. In particular, $\mathcal B_{n,\Gamma}$ contains the
parallelogram of the slope $2^{-m_1}+\dots+2^{-m_s}$ and the thickness $2^{-k}$ for
every $k\ge m_s$. For a basis $\mathcal B$ we write again
$h_{\mathcal B}(u)=\varphi_{\mathcal B}(u)/u$.

\begin{theorem}\label{th:integers}
Let $\mathcal B$ be one of the bases $\mathcal B_{n,\Gamma}$,
$\mathcal P_{n,\Gamma}$. With $N=N(u)$
\begin{equation}\label{i:two}
  c_nN^nQ(N)\le h_{\mathcal B}(u)\le C_nN^{n-1}I(N),\qquad u\ge2 .
\end{equation}
Moreover, for all functions, with $t=|f|/\alpha$,
\begin{equation}\label{i:up}
  |\{M_{\mathcal B}f>\alpha\}|\le C_n\int_{\R^2}t\,N(t)^{n-1}I(N(t)),
  \qquad\alpha>0 ,
\end{equation}
where the integrand is zero for $t=0$. If $I(N)\le CNQ(N)$ for all $N$, the halo
conjecture is true for $\mathcal B$.
\end{theorem}

\begin{proof}
Here is the idea. In the proof of Theorem~\ref{main} the slope $2^{-m}$ gives the differences of $f$ on the boxes for which the
ratio of the sides is $2^m$. If only $m\in\Gamma$ are allowed, only a part of the boxes remains. On the dyadic boxes
the difference in both variables is close to the product of two simple differences, one in $x$ and one in $y$. Fix a point and look at the boxes which contain
it. To the simple differences there correspond two lists of numbers, one for the horizontal generations and one for the vertical ones, and
their sums are of the order of one logarithm. The products which remain are those for which the difference of the
two generations belongs to $\Gamma$. When the numbers of the two lists are zeros and ones, we simply count pairs of integers. So the
number $I(N)$ appears.

For the estimate from below we take for $E$ a product of two periodic sets with gaps, as in Theorem~\ref{th:gap}. Now the
gaps are given by binary digits, and an arithmetic progression makes it possible for the same digits to serve many slopes.

We begin with the estimates from above. Let $0\le f\le R$ be of bounded support, $g=d+f$, $0<d\le R$, $\dd\mu=g\dd x\dd y$ and
$L=2+\log(1+R/d)$. Take two dyadic grids, one on each axis, allowing translations.
Number the finer generations by larger integers and take at first a finite interval
of generations on each axis. Let $X_i$, $Y_j$ be the signs of the two halves of the intervals of the generations $i$ in $x$ and $j$ in $y$. On a box $Q$ of the generations $i$, $j$ let
$a_{ij}$, $b_{ij}$, $e_{ij}$ be the means of $X_i$, of $Y_j$ and of $X_iY_j$ with respect to the measure $\mu$. If the box has the centre $P$ and the
half sides $s$, $r$, then $|e_{ij}|=|D_s^xD_r^yf(P)|/A_s^xA_r^yg(P)$. Put
\[
  U=\sum_i\max_ja_{ij}^2+\sum_j\max_ib_{ij}^2,\qquad
  T_m=\sum_{j-i=m+c}a_{ij}^2b_{ij}^2,
\]
where $c$ is a fixed integer. At every point we take the boxes which contain it. We first show that
\begin{equation}\label{i:entropy}
  \int\Bigl(U+\sum_{i,j}|e_{ij}-a_{ij}b_{ij}|^2\Bigr)\dd\mu\le CL\int f .
\end{equation}

Write $G(v)=v\log(v/d)$ for $v\ge d$.
When a box is bisected, the increase of the integral of $G$ of
the mean of $g$ is the mass of the box times the relative entropy of the two
probabilities of the halves with respect to $(\frac12,\frac12)$. This controls
the mass times the square of the mean of the sign. Indeed, for probability
vectors $p,q$ with positive entries
\[
 \sum p_k\log(p_k/q_k)\ge \tfrac12\sum(p_k-q_k)^2
\]
by the second derivative of $v\log v$ on $(0,1]$.
Add the increases in $x$ at the finest generation in $y$.
The sum telescopes and is at most $\int G(g)\le CL\int f$.
For fixed $i$ the $a_{ij}$ form a martingale with respect to $\mu$ as $j$ increases.
By Doob's inequality the integral of $\max_j a_{ij}^2$ is at most four times the
last second moment. This gives the first half of $U$. For the other half interchange the coordinates.

When a box is divided into four, take the difference of
the four integrals of $G$ in both variables. Divided by the mass of the box it is equal to
\[
  \sum p_{kl}\log\frac{p_{kl}}{p_{k\cdot}p_{\cdot l}},
\]
where $p_{kl}$ are the four probabilities and $p_{k\cdot}$, $p_{\cdot l}$ their sums over the rows and the columns. The numbers
$p_{kl}-p_{k\cdot}p_{\cdot l}$ are equal to $\pm(e_{ij}-a_{ij}b_{ij})/4$.
Thus the relative entropy is at least $(e_{ij}-a_{ij}b_{ij})^2/8$.
On adding in both variables we are left with four terms. Each of the two
integrals which we subtract is at least the integral at the coarsest pair of
generations, by convexity. So the sum is at most the integral at the finest
pair, hence at most $\int G(g)$. This proves \eqref{i:entropy}.

So one logarithm pays for the lists and for the replacement of $e_{ij}$ by the product. It remains to add the products
over the diagonals $j-i\in\Gamma+c$. For Theorem~\ref{th:native} we shall need a sharper estimate, in which
only the diagonals with large sums $T_m$ are taken into account. The proof is the same, and we give it at once. For $s\ge0$ put
\[
  \psi_s(T)=\bigl(\sqrt T-\sqrt s\bigr)_+^2 .
\]
This function does not decrease, and it is convex. Let $B\ge1$, and
\begin{equation}\label{i:Ps}
  I_s(N)=N+\max_{|A|,|A'|\le BN}\ \sum_{\substack{m\in\Gamma\\\nu_m(A,A')>s}}\nu_m(A,A') .
\end{equation}
For $s=0$ this is at most $C_B\,I(N)$, because the sets can be divided into parts.

\begin{lemma}\label{lm:pair}
Let $L\le C_0N$. If $B$ is sufficiently large, depending on $C_0$, then for all $s\ge0$
\begin{equation}\label{clip}
  \int\sum_{m\in\Gamma}\psi_s(T_m)\dd\mu\le C\,I_s(N)\int f ,
\end{equation}
where $C$ depends only on $C_0$ and $B$, and not on $s$, on the grids and on $c$. In particular
\begin{equation}\label{pairs}
  \int\sum_{j-i\in\Gamma+c}e_{ij}^2\dd\mu\le C(C_0)\,I(N)\int f .
\end{equation}
\end{lemma}

\begin{proof}[Proof of Lemma~\ref{lm:pair}]
Denote the left side of \eqref{clip} by $J(f)$. Let $B_0$ be a large constant and $B\ge B_0+2$. We consider separately the points where $U\le B_0N$ and the others.

\emph{The points where $U\le B_0N$.} At such a point
\begin{equation}\label{i:pointwise}
  \sum_{m\in\Gamma}\psi_s(T_m)\le C\,\frac{I_s(N)}N\,U .
\end{equation}
Indeed, let $A_i=\max_j a_{ij}^2$ and $B_j=\max_i b_{ij}^2$. Then
\[
  \sum_{m\in\Gamma}\psi_s(T_m)
  \le\sum_{m\in\Gamma}\psi_s\Bigl(\sum_{j-i=m+c} A_iB_j\Bigr).
\]
The right side is convex in each list when the other is fixed. Each entry
lies in $[0,1]$ and each list has sum at most $q=\lceil U\rceil$. Since $q$
is an integer, the extreme points of each of these two sets of lists have
only zeros and ones. So the maximum on the right is attained for two such
lists. Take the indices $i$ with $A_i=1$ and the indices $j-c$ with $B_j=1$.
The inner sum now counts pairs with difference $m$.

If $U\ge N$, then $q\le BN$ and \eqref{i:Ps} gives \eqref{i:pointwise}, since
$\psi_s(\nu)\le\nu$ and $\psi_s(\nu)=0$ for $\nu\le s$. If $1\le U<N$,
take $\lfloor N/q\rfloor$ copies of both sets, moved by common translations
far from one another. Each multiplicity increases by a factor of at least
$\lfloor N/q\rfloor\ge N/(4U)$, and all multiplicities greater than $s$
are still counted. For $U<1$ the left side is at most $\sum_m T_m\le U^2\le U$.
This proves \eqref{i:pointwise}. By \eqref{i:entropy} the integral over these
points is at most $C\,I_s(N)\int f$.

\emph{The points where $U>B_0N$.} Let $S$ be the set of these points.
By \eqref{i:entropy}, $\mu(S)\le(CC_0/B_0)\int f\le\frac18\int f$
if $B_0$ is large enough. On $S$ we pass to a function with a smaller integral. Put
\[
  f_*=\tfrac12g\ind_S,\qquad\dd\mu_*=(d+f_*)\dd x\dd y,\qquad
  q=\frac{d\mu_*}{d\mu}=\frac dg+\tfrac12\ind_S .
\]
Since we have taken only finitely many generations, $S$ is bounded.
We have $0\le f_*\le R$, $\int f_*\le\frac1{16}\int f$, $0<q\le\frac32$,
and $q\ge\frac12$ on $S$. We denote by a star the means with respect to $\mu_*$. Let
\[
 V_{ij}=|a_{ij}-a_{ij}^*|^2b_{ij}^2+|b_{ij}-b_{ij}^*|^2a_{ij}^2 .
\]
We show that
\begin{equation}\label{i:cost}
  \int_S\sum_{i,j}V_{ij}\dd\mu\le CN\int f .
\end{equation}
Fix $j$. When a box $Q$ is bisected in $x$, the integral with respect to $\mu$ of $q\log q$, where $q$ is replaced by its means over the boxes,
increases by $\mu_*(Q)$ times the relative entropy of the two probabilities of the
halves, with respect to $\mu_*$ and to $\mu$. This is at least
$c\,\mu_*(Q)|a_{ij}-a_{ij}^*|^2$. Since $q\log q$ is bounded, the sum of
$\mu_*(Q)|a_{ij}-a_{ij}^*|^2$ over a box $Q_0$ and its descendants in $x$
is at most $C\mu(Q_0)$. Take the maximal boxes $Q_0$ on which $|b_{ij}|>v$,
still with $j$ fixed. These boxes are disjoint and cover $\{\max_i|b_{ij}|>v\}$.
Thus
\[
  \int\sum_i |a_{ij}-a_{ij}^*|^2\ind_{\{|b_{ij}|>v\}}\dd\mu_*
  \le C\mu\{\max_i|b_{ij}|>v\}.
\]
Integrate with $2v\dd v$ over $v>0$. On the left this gives the factor
$b_{ij}^2$, on the right the integral of $\max_i b_{ij}^2$. Add over $j$
and use $\dd\mu\le2\dd\mu_*$ on $S$. Interchanging the coordinates gives
the other term of $V_{ij}$, and \eqref{i:entropy} proves \eqref{i:cost}.

Now we compare the products. For any numbers
\[
  \bigl(|ab|-|a^*b^*|\bigr)_+\le|a-a^*||b|+|b-b^*||a| .
\]
To see this, replace $|a^*|$ by the smaller of the numbers $|a|$, $|a^*|$, and $|b^*|$ in the same way. The sums $T_m$ are sums of squares
over a diagonal. By the triangle inequality
\[
  \sqrt{T_m}\le\sqrt{T_m^*}+\Bigl(2\sum_{j-i=m+c}V_{ij}\Bigr)^{1/2} .
\]
Subtract $\sqrt s$, take the positive part and square. It is important that $s$ has not changed. We obtain
\[
  \psi_s(T_m)\le2\psi_s(T_m^*)+4\sum_{j-i=m+c}V_{ij} .
\]
Integrate over $S$ and add over $m$. By \eqref{i:cost}
\[
  \int_S\sum_{m\in\Gamma}\psi_s(T_m)\dd\mu\le4J(f_*)+CN\int f .
\]
So $J(f)\le4J(f_*)+C\,I_s(N)\int f$. For fixed finite intervals of generations
the supremum of $J(f)/\int f$ over the functions with $\int f>0$ is finite.
Indeed, $\psi_s(T_m)\le T_m$, and $\sum_m T_m$ is at most $U$ times the
number of vertical generations, so we can use \eqref{i:entropy}.
Since $\int f_*\le\frac1{16}\int f$, the first term after division by
$\int f$ is at most one quarter of this supremum. Taking the supremum
and moving this term to the left proves \eqref{clip}.

For $s=0$ we have $\psi_0(T)=T$. To get \eqref{pairs} it remains to use $e^2\le2a^2b^2+2(e-ab)^2$ and \eqref{i:entropy}.
\end{proof}

To pass to all boxes, take finitely many dyadic lengths on each axis.
Average \eqref{pairs} over translations of the same pair of grids by a vector
ranging over a box of the largest lengths. At each smaller scale this box
contains a whole number of periods in each variable. Thus the sum of the
areas of the boxes times the values of a function at their centres becomes
the integral of the function. The difference of the generations is unchanged.
Letting the number of lengths increase, we obtain for $0\le f\le R$ and $L\le C_0N$
\begin{equation}\label{i:smooth}
  \sum_{s/r\in2^{\Gamma+c}}\int_{\R^2}\frac{|D_s^xD_r^yf|^2}{A_s^xA_r^yg}
  \le C(C_0)I(N)\int f .
\end{equation}

Now we prove \eqref{i:up} and the right side of \eqref{i:two}. It is enough to consider $\mathcal P_{n,\Gamma}$. Indeed, every vertex of
$T(\Omega_{n,\Gamma})$ has a slope of $\Omega_{n,\Gamma}$, because if in a sum of
powers of $1/2$ the last terms are omitted, the sum, if not zero, still begins with the same term.

Let the tree of points of Section~\ref{sec:finite} be as follows. To the root we
assign zero. The direct descendants of a vertex are obtained by adding one more
power of $1/2$, with a larger exponent. If the next exponent is $m$, the distance from the point of the
vertex to all the points which follow is at least $2^{-m}$ and less than $2^{1-m}$. So the tree has
bounded count with an absolute constant.

By homogeneity and monotone convergence we may take $\alpha=1$ and $f$
nonnegative, bounded and of bounded support. For the vertices of depth at most $n-1$
we have \eqref{Mprime}, with the bound $C\int\Phi_n(f)\le C\int fN(f)^n$.
This suffices since $I(N)\ge N$. For the slopes with exactly $n$ terms
we repeat the proof of Lemma~\ref{pr:points} up to \eqref{absorbn}.
Here $\beta_0=0$ and $2^{-m_1}\le p_0=\theta<2^{1-m_1}$. Thus the first two
lengths in \eqref{lengths} satisfy $L_0/r=2^{m_1}$ with $m_1\in\Gamma$.

Let $f_0$ be the part of $f$ where $0<f<e^2$, and $f_i$ the part where
$e^{2^i}\le f<e^{2^{i+1}}$, $i\ge1$. Take for $f_i$ the background
$d_i=2^{-i-1}d$. Let $F^{(i)}$ be the same successive means
as in $F$, applied to $d_i+f_i$. Then $F\ge\sum_iF^{(i)}$, and by Cauchy's inequality
\[
  \frac{|Tf|^2}F\le\sum_{i\ge0}\frac{|Tf_i|^2}{F^{(i)}} .
\]
So we divide the function after the selection and before adding the squares.
Keep $r,L_0$ fixed. Their ratio determines the first step of the path.
Adding over the remaining $n-1$ steps as in \eqref{allslopes} costs the
factor $C_n$ and the weight $\Lambda^{n-1}$, now with $d_i$ in place of $d$.
All the means of $d_i+f_i$ are between $d_i$ and $d_i+e^{2^{i+1}}$, and
\[
  2+\log(1+e^{2^{i+1}}/d_i)\le C_d\,2^i .
\]
Thus $\Lambda^{n-1}\le C_n2^{i(n-1)}$. The first two differences are
$D_{L_0}^xD_r^yf_i$, so we can add their squares by \eqref{i:smooth} with
$c=0$ and $N=2^i$. The contribution of $f_i$ is at most
$C_n2^{i(n-1)}I(2^i)\int f_i$. Since $N(f)\ge2^i$ where
$f_i>0$, summation gives \eqref{i:up}. Take $f=u\ind_E$ to obtain
the right side of \eqref{i:two}.

For the estimate from below we use the product of two periodic sets with gaps,
stopped intervals and strips of widths $2^\ell$, as in Theorem~\ref{th:gap}.
There the frequencies were products of the slopes. Here they are powers of
two, and the same binary digits serve all the slopes.

\begin{lemma}\label{pr:lower}
For every $n$ there are $C$ and $c>0$ with the following property. Let $P$ be an arithmetic
progression of $N$ integers. Then
\begin{equation}
  h_{\mathcal B_{n,\Gamma}}(2^{CN})\ge c\,N^n\,|P\cap\Gamma| .
\end{equation}
\end{lemma}

\begin{proof}[Proof of Lemma~\ref{pr:lower}]
We may assume that $P\cap\Gamma$ is not empty and that $N$ is large. Let
$\ep=2^{-p}$ with an integer $p$, depending only on $n$, such that
$2(n+2)\ep\le2^{-8}$, and let $d_0=p+12$. Two numbers are in one class if
their difference is divisible by $d_0$.

We first choose the slopes. Take the class which contains the most elements of
$P\cap\Gamma$, and let $V$ be the set of these elements. Let $Y$ be the largest
of the intersections of $P$ with the classes, and $q=|Y|$. So $|V|\ge|P\cap\Gamma|/d_0$,
$q\ge N/d_0$. Move $Y$ to the right, so that it lies to the right of $V$ and in
the class of $V$. We obtain a set $V'$. Let $\Theta$ be the set of the slopes
\[
  \theta=2^{-m_1}+\dots+2^{-m_n},\qquad m_1\in V,\quad
  m_2<\dots<m_n\text{ in }V' .
\]
There are at least $cN^{n-1}|P\cap\Gamma|$ of them.

Now we choose the digits. Move $Y$ once more, so far to the right that all its
elements are larger than those of $V\cup V'$ by more than two. We obtain
$B=\{b_1<\dots<b_q\}$. Let $A$ be the set of the differences of the elements of
$B$ and of $V\cup V'$. It lies in two translates of the set of the differences of
$P$, so that $|A|\le4N$. The distances between the elements of $A$, and between
those of $B$, are at least $d_0$. Put
\[
  X=\{x\mid \{2^ax\}<\ep\text{ for }a\in A\},\qquad
  X'=\{y\mid \{2^by\}<\ep\text{ for }b\in B\} .
\]
After each of the places of $A$ in the binary expansion of $x$ there are $p$
zeros, and the same is true for $y$ and $B$. These blocks of digits do not
overlap. Hence the product of the densities of $X$ and $X'$ is
$p_0=\ep^{|A|+q}$.

What matters is that \emph{every} $b\in B$ serves \emph{every} slope of
$\Theta$. Let $x\in X$, $y\in X'$ and $z=y-\theta x$. Since
$2^b\theta x=\sum_\nu2^{b-m_\nu}x$ and all $b-m_\nu$ belong to $A$, the distance
from $2^bz$ to the integers is at most $(n+1)\ep$ for every $b\in B$. For
$\theta\in\Theta$ put
\[
  F_\theta(z)=\int_0^1\ind_X(x)\ind_{X'}(z+\theta x)\dd x .
\]
The mean of this function is $p_0$, and its period is $2^{-b_1}$.

We need intervals of the lengths $2^{-b_j}$ whose ends
are far from the points where $F_\theta>0$. Take the grid with the ends
$\frac13+k2^{-b_j}$, $k\in\Z$. These grids are nested. In the units $2^{-b_j}$ the distance from every end to the nearest integer is
$\frac13$. So an interval of this grid contains one integer in these units, together with its neighbourhood of radius
$(n+1)\ep$. Let $J$ be an interval of the
grid $j$, and let $J'\subset J$ have the length $2^{-c}|J|$ with an integer
$c\ge0$. If $j<q$, assume $c\le b_{j+1}-b_j$. Then
\begin{equation}\label{i:jump}
  \int_{J'}F_\theta\le2\ep^{-1}2^{-c}\int_JF_\theta .
\end{equation}
Indeed, fix $x\in X$ and put $y=z+\theta x$. If $y\in X'$, the number $2^{b_j}z$
differs from the integer
$\lfloor2^{b_j}y\rfloor-\sum_\nu\lfloor2^{b_j-m_\nu}x\rfloor$ by at most
$(n+1)\ep$. Thus, if there is any contribution for $z\in J$, the unique
integer in $2^{b_j}J$ determines $\lfloor2^{b_j}y\rfloor$. This settles all
the earlier conditions on $y$. Conversely, with this integer part, any
continuation beginning with $p$ zeros gives $z\in J$, since
$(n+1)\ep<1/3$.

For $j<q$ put $D_j=2^{b_{j+1}-b_j}$. The first $p$ of the next $\log_2D_j$
digits are zero, so we have $\ep D_j$ intervals of length $|J|/D_j$.
All the later conditions leave the same measure in each of them.
The interval $J'$ meets at most $2^{-c}D_j+1\le2\cdot2^{-c}D_j$ of them
in sets of positive measure.
For $j=q$ take $D_q=2^{\max(c,p)}$ and argue in the same way.
Integration in $x$ gives \eqref{i:jump}.

Consider the intervals $J$ of the last grid with $\int_J F_\theta>0$.
Throughout each such interval the distance from $2^{b_j}z$ to the integers
is at most $(n+2)\ep$ for $j=1,\dots,q-1$, since $2^{b_j-b_q}\le2^{-d_0}$.
For a given $j$ this condition depends, apart from endpoints, only on the
next $p$ binary digits of $z$ after place $b_j$. It holds on a fraction
$2(n+2)\ep\le2^{-8}$ of a unit interval. The blocks of digits are disjoint,
so the union of these $J$ has measure at most $2^{-8(q-1)}$ per unit interval.

Let $q\le\ell\le2q$. Go through the grids $j=1,2,\dots,q$ and stop at the first
interval on which the mean of $F_\theta$ is greater than $2^\ell p_0$.
On a unit interval beginning at a grid point of the first grid the
unstopped intervals of the last grid carry at most
$2^\ell p_02^{-8(q-1)}\le p_0/2$. The mean on the first grid is $p_0$.
Applying \eqref{i:jump} to a stopped interval and its parent on the preceding
grid bounds the stopped mean by $2\ep^{-1}2^\ell p_0$. Thus the stopped
intervals have total length at least $(\ep/4)2^{-\ell}$ per unit interval.
Divide every stopped interval of the grid $j$ into $2^c$ equal parts,
where $c=c(\theta,j,\ell)$ is an integer
allowed in \eqref{i:jump}, and keep the parts on which the mean is greater than
$2^{\ell-1}p_0$. They carry at least half of the integral over the stopped
interval, and by \eqref{i:jump} they occupy at least the part $\ep/4$ of it. The
union $Z_{\theta,\ell}$ of all these parts has the period $2^{-b_1}$, and on a
unit interval
\[
  \tfrac1{16}\ep^22^{-\ell}\le|Z_{\theta,\ell}|\le2^{-\ell} .
\]
For this lemma it is enough to take $c=0$.

Now we take the strips. As before, put $H=2^{2q+3}$ and
\[
  E=(X\cap[0,1])\times(X'\cap[-H,2H]),\qquad|E|=3Hp_0 ,
\]
and consider in the strip $2^{\ell-1}<x<2^\ell$, $0<y<H$ the points with
$y-\theta x\in Z_{\theta,\ell}$. For such a point take the interval $J'$ of
$y-\theta x$. The parallelogram $0<x'<2^\ell$, $y'-\theta x'\in J'$
contains the point, and the average of $\ind_E$ over it is greater than
$2^{-\ell}2^{\ell-1}p_0=p_0/2$. Its vertex has the height
\begin{equation}\label{i:height}
  k=b_j+\ell+c(\theta,j,\ell)>m_n ,
\end{equation}
so that it belongs to $\mathcal B_{n,\Gamma}$.

On a unit square with integral vertices the numbers $2^{b_1}(y-\theta x)$ and
$2^{b_1}(y-\theta'x)$ modulo one are independent and uniformly distributed if
$\theta\ne\theta'$. Indeed, $2^{b_1}\theta$ and $2^{b_1}\theta'$ are different
integers. Thus the matrix of the map has integer entries and nonzero determinant.
It maps the torus onto itself and preserves normalized Haar measure.
Hence the intersection of the sets of two slopes occupies in the strip the part
$|Z_{\theta,\ell}||Z_{\theta',\ell}|$. As $|\Theta|2^{-q}$ is small for large $N$,
the intersections take away at most half of the sum of the areas. So in each of
the $q+1$ strips we have the area at least $c_nH|\Theta|$, and
\begin{equation}\label{i:count}
  h_{\mathcal B_{n,\Gamma}}(2/p_0)\ge c_n\,q\,|\Theta|\ge c_n'N^n|P\cap\Gamma| .
\end{equation}
It remains to note that $2/p_0\le2^{CN}$.
\end{proof}

We return to the theorem. Let $u$ be large, $N=N(u)$, and let a progression of $N$ terms contain $Q(N)$
elements of $\Gamma$. Divide it into a bounded number of progressions with at most
$N'=\lfloor\log_2u/C\rfloor$ terms, where $C$ is the constant of
Lemma~\ref{pr:lower}. One of them contains at least $cQ(N)$ elements of
$\Gamma$. Extend it, if necessary, to $N'$ terms. As $h$ does not decrease, we obtain the
left side of \eqref{i:two}. For bounded $u$ use $h\ge1$. Since
$\mathcal B_{n,\Gamma}\subset\mathcal P_{n,\Gamma}$, the estimate is true for both
bases.

If $I(N)\le CNQ(N)$, the two sides of \eqref{i:two} are of the same order. The
function in \eqref{i:up} at most doubles, up to a constant factor, when $t$ is
doubled, and it is comparable with $\varphi_{\mathcal B}(t)$. So \eqref{i:up} gives
\eqref{eq:conj}.
\end{proof}

For example, let $n=1$ and let $\Gamma$ be the set of the squares. The sets
$A=B=\{1,\dots,N\}$ have about $\frac23N^{3/2}$ pairs with a square difference,
and $Q(N)\ge c\sqrt N$. So if $I(N)\le CN^{3/2}$, the theorem gives the order
$u\log^{3/2}u$ for the halo function and the halo conjecture.

We can now say when the estimate of Theorem~\ref{th:gap} is exact. The slopes need
not be powers of two.

\begin{corollary}\label{cor:real}
Let the nonzero slopes of an infinite set $\Omega$ satisfy $|\theta|\le1/2$, and
let a constant $\kappa$ be such that for every integer $a\ge1$ there are at most
$\kappa$ slopes with
\begin{equation}
  a\le\lfloor\log_2(1/|\theta|)\rfloor<2a .
\end{equation}
Then the halo function of $\mathcal P_\Omega$ is of order $u\log u\log\log u$, and
the halo conjecture is true. The same holds for $\mathcal B_\Omega$ if
$\Omega\subset[0,1)$.
\end{corollary}

For example, the slopes $2^{-2^h}$, $h\ge1$, satisfy this condition with
$\kappa=1$. This proves assertion (d) of Theorem~\ref{th:halo}.

\begin{proof}
The lower estimate is Theorem~\ref{th:gap}. For the upper estimate let $\Gamma$
consist of the integers $m=\lfloor\log_2(1/|\theta|)\rfloor$ for the nonzero
slopes of $\Omega$. Take the positive and the negative slopes separately,
reflecting the latter in the horizontal axis. In Lemma~\ref{pr:points} we
take $n=1$ and put zero at the root. This also takes care of the slope zero
if it belongs to $\Omega$. The ratio $L_0/r$ is $2^m$ or $2^{m+1}$, and
each pair of lengths occurs at most $2\kappa$ times. Applying \eqref{i:smooth}
with $c=0$ and $c=1$ in the proof of \eqref{i:up} gives the weak type estimate
with the function $t\,I(N(t))$. We show that
\begin{equation}\label{i:lac}
  I(N)\le C\kappa N\log(2N) .
\end{equation}

Let $A$ and $B$ have at most $N$ elements each, and $V=A\cup B$. Consider a pair $a\in A$, $b\in B$ with $b-a=m\in\Gamma$. Compare the numbers of the points of
$V$ at the distance at most $m/4$ from $a$ and at the distance at most $m/4$ from $b$, and assign the pair to that of the two points, call it $z$, for which this number is not
larger. The two neighbourhoods are disjoint, and both lie at the distance at most $2m$ from $z$. Hence
\begin{equation}\label{i:double}
  \#\{v\in V\mid |v-z|\le2m\}\ge2\,\#\{v\in V\mid |v-z|\le m/4\} .
\end{equation}

Fix $z$. Divide the pairs assigned to it according to the integer $k$ with
$2^k\le m<2^{k+1}$. For one $k$ there are at most $\kappa$ numbers $m$, and the
other point is $z+m$ or $z-m$. This gives at most $2\kappa$ pairs. Take the
indices $k$ with a given remainder modulo four. If $k'\ge k+4$, and $m$, $m'$ are the corresponding
differences, then $m'/4\ge2m$. So by \eqref{i:double} the number of the points of $V$ near $z$ is at least doubled when we pass from one $k$ to the next one. There are at most $2N$ points in $V$,
and we have at most $\log_2(2N)+1$ different $k$ with this remainder. So at most $C\kappa\log(2N)$ pairs are assigned to $z$, and \eqref{i:lac} is proved.

The function $t\,I(N(t))$ is thus at most $C\kappa\,tL(t)L(L(t))$, which is
comparable with $\varphi(t)$, and we have \eqref{eq:conj}. For
$\mathcal B_\Omega$ choose for every vertex $v\in T(\Omega)$ a slope of $\Omega$ in
its interval. A parallelogram of this slope with twice the vertical side contains
$P_v$ up to a translation, and the upper estimate follows from that for
$\mathcal P_\Omega$.
\end{proof}

In the next theorem the halo functions are fractional powers of the logarithm.

\begin{theorem}\label{th:exponents}
For every $0<s\le1$ there is a set $\Gamma$ of positive integers such that
\begin{equation}\label{e:both}
  I(N)\le C_sN^{1+s},\qquad Q(N)\ge c_sN^s,\qquad N\ge1 .
\end{equation}
Hence for every $n\ge1$ the halo functions of $\mathcal B_{n,\Gamma}$ and
$\mathcal P_{n,\Gamma}$ are of order $u(\log u)^{n+s}$, and the halo conjecture is
true for these bases.
\end{theorem}

\begin{proof}
The second assertion follows from the first one by Theorem~\ref{th:integers}. So
only \eqref{e:both} has to be proved, and this is a question about integers. For $s=1$ we take all positive integers. Let $s<1$.

For a set $S$ of integers we denote by $I_S(N)$ the number $I(N)$ formed with $S$ in
place of $\Gamma$. First we construct, for every large $N$, a set $S$ of about
$N^s$ integers of the interval $[0,N)$ with $I_S(M)\le C_sM^{1+s}$ for all $M$, the
constant being the same for all $N$. Then we put such sets together.

Let first $s=1/g$ with an integer $g\ge2$. Here there is an explicit construction.
By Bertrand's postulate we can take a prime $p_1$ with
$N^{1/g}/(2g)<p_1\le N^{1/g}/g$. For large $N$ we have $p_1>g$.
Let $S$ consist of the numbers
\[
  \sum_{\nu=1}^g(x^\nu\bmod p_1)(gp_1)^{\nu-1},\qquad0\le x<p_1 .
\]
When we add $g$ such numbers, each digit sum is at most $g(p_1-1)<gp_1$.
So the sum determines the power sums of the $x$'s modulo $p_1$ up to degree
$g$. Since $p_1>g$, Newton's identities give all the elementary symmetric
functions modulo $p_1$. Thus we know the monic polynomial with these roots
over the field of $p_1$ elements and hence the $g$ summands up to order,
with repetitions allowed.

From this property it follows that
\begin{equation}\label{t:I}
  I_S(M)\le C_gM^{1+1/g} .
\end{equation}
Indeed, let $A$ and $B$ have at most $M$ elements each. Take them as the two
sides of a bipartite graph, keeping their common elements separate. Join
$a\in A$ and $b\in B$ by an edge with the label $b-a$ if $b-a\in S$. Two edges with a common
vertex have different labels. Let there be $P>0$ edges. Remove, one after
another, the vertices of degree less than $P/(2M)$. Less than $P$ edges disappear.
So there remains a graph in which all the degrees are at least
$\delta\ge P/(2M)$. If $\delta\le g$, then $P\le2gM$. Otherwise, from a fixed
vertex there are at least $(\delta-g)^g$ walks of $g$ edges with different
labels. If two such walks have the same end, their labels
$m_1,\dots,m_g$ and $m_1',\dots,m_g'$ satisfy
\[
  \sum_{i=1}^g(-1)^{i-1}m_i=\sum_{i=1}^g(-1)^{i-1}m_i'.
\]
Move the negative terms to the other side. The two multisets of $g$ summands
are equal. A label in an odd position on the first walk cannot occur
in an even position on that walk. It must therefore occur in an odd position
on the second walk. The same holds with odd and even interchanged. A starting vertex and the ordered labels determine the walk,
so at most $g!$ walks have the same end. Thus $(\delta-g)^g\le g!\,M$.

If $1/s$ is not an integer, we take $S$ at random. Join
$a\in A$ with $b\in B$ if $b-a\in S$, and call $b-a$ the label of this edge. If there
are many edges, there are very many walks of several edges. We choose a few vertices
at random and consider the walks which begin and end at the chosen vertices. They
still have many different labels. But the ends of a walk and all its labels except
one determine the remaining label, and a few vertices cannot determine many
elements of a random set.

Fix an integer $k\ge1$ with $1/(k+1)<s<1/k$, and put
\[
  \delta=1-ks>0,\qquad p=N^{s-1}.
\]
Let $S$ contain every integer of $[0,N)$ with probability $p$, independently of the
others. Its mean number of elements is $N^s$, and the variance is not larger. So
$\frac12N^s\le|S|\le2N^s$ with probability tending to one as $N\to\infty$.

For a set $U$ of residues modulo $N$ let $H(U)$ be the set of those $z\in S$ for
which
\begin{equation}\label{e:H}
  z\equiv v-u\pm z_2\pm\dots\pm z_k\pmod N
\end{equation}
with some $u,v\in U$, some signs, and some $z_2,\dots,z_k\in S$ which are different
from one another and from $z$. For $k=1$ there are no $z_i$. The residues $u$ and $v$
may be equal.

\begin{lemma}\label{lm:test}
With probability tending to one as $N\to\infty$, for all sets $U$ of $\ell\ge1$
residues simultaneously,
\begin{align}
  |H(U)|&\le C_s(\ell\log N+\ell^2N^{-\delta}),\label{e:long}\\
  |H(U)|&\le C_s\ell,\qquad\text{if }\ell\le N^{\delta/2}.\label{e:short}
\end{align}
\end{lemma}

\begin{proof}[Proof of Lemma~\ref{lm:test}]
Both $z$ and the $z_i$ in \eqref{e:H} belong to $S$. To separate them,
divide $S$ at random into two parts $S'$ and $S''$, assigning each element
independently to either part with probability $1/2$. Let
$Y(U)$ be the number of those $z\in S'$ for which \eqref{e:H} holds with all the
$z_i$ in $S''$.

Fix $S''$. We may assume that $|S''|\le2N^s$. For the integers outside $S''$ the
events $z\in S'$ are independent and have the probability $p/(2-p)\le p$. For a given
$U$ of $\ell$ residues the right side of \eqref{e:H} takes at most
$\ell^2(4N^s)^{k-1}$ values. So $Y(U)$ is a sum of independent random variables
with the values $0$ and $1$, and its mean value is at most
\[
  \mu=\ell^2(4N^s)^{k-1}p=4^{k-1}\ell^2N^{-\delta} .
\]
The mean value of $e^{Y(U)}$ is at most $e^{(e-1)\mu}$. Hence
$Y(U)>3\mu+4\ell\log N$ with probability at most $N^{-4\ell}$.

If $\ell\le N^{\delta/2}$, then $\mu\le4^{k-1}\ell N^{-\delta/2}$. The probability
that $Y(U)\ge q$ is at most $\mu^q/q!\le(e\mu/q)^q$. For $q=C\ell$ with an integer
$C>12/\delta$ and for large $N$ this is again at most $N^{-4\ell}$. There are at most
$N^\ell$ sets $U$ of $\ell$ residues. The probability that either estimate
fails for some $U$ is therefore at most
\[
  \mathbb P\{|S''|>2N^s\}+2\sum_{\ell\ge1}N^{-3\ell},
\]
which tends to zero.

Now fix a set $S$ for which one of the estimates for $H(U)$ fails with
the constant just obtained multiplied by $2^{k+1}$. Choose one such $U$
before dividing $S$, and fix one representation \eqref{e:H} for each
$z\in H(U)$. Its $k$ distinct labels fall in the prescribed parts with
probability $2^{-k}$. Hence the expected fraction of these representations
counted by $Y(U)$ is $2^{-k}$. Since the fraction is at most one, it is
at least $2^{-k-1}$ with probability at least $2^{-k-1}$. In this case
$Y(U)$ violates its estimate. Thus the probability of such $S$ tends to zero.
\end{proof}

\begin{lemma}\label{lm:block}
For every $0<s<1$ and every large $N$ there is a set $S$ of integers of the interval
$[0,N)$ with at least $c_sN^s$ and at most $C_sN^s$ elements such that
\begin{equation}\label{e:block}
  I_S(M)\le C_sM^{1+s},\qquad M\ge1 .
\end{equation}
The constants do not depend on $N$.
\end{lemma}

\begin{proof}[Proof of Lemma~\ref{lm:block}]
For $s=1/g$ we have such a set already, by \eqref{t:I}. So let $1/(k+1)<s<1/k$, and let $S$ be a set which
satisfies Lemma~\ref{lm:test} and has at least $\frac12N^s$ and at most $2N^s$
elements.

Let $A$ and $B$ have at most $M$ elements each, and let there be $P$ pairs $a\in A$,
$b\in B$ with $b-a\in S$. For a given $a$ there are at most $|S|$ such pairs. If
$M\ge N$, this gives $P\le2MN^s\le2M^{1+s}$. Let $M<N$. Put $D=P/M$. We have to prove
that $D\le C_sM^s$, and we may assume that $D\ge16k$.

As before, take separate copies of $A$ and $B$ as the two sides of the
graph and label each edge by $b-a$. The labels at a vertex are distinct.
Let $\Delta=\lceil D\rceil$. Divide the edges at each vertex $v$ into
$\lceil\deg(v)/\Delta\rceil$ groups of at most $\Delta$ edges each.
Replace $v$ by one copy for each group, keeping the same integer on all
its copies. There are now at most $M+P/\Delta\le2M$ vertices on each side.
Remove, one after another, the vertices of degree less than $D/8$.
Together with them at most $4M\cdot D/8=P/2$ edges
disappear. In the remaining graph every degree is at least $D/8$ and at most
$\Delta\le2D$.

Consider the walks of $k$ edges with different labels beginning on the
$A$ side. A walk may return to a vertex. Let $W$ be their number. There
are at least $P/2$ choices for the first edge and at least $D/8-k\ge D/16$
for each of the others. Hence $W\ge c_sMD^k$. For a walk with labels
$z_1,\dots,z_k$ let $x,y$ be the integers on its first and last vertices.
Then
\begin{equation}\label{e:walk}
  y-x=\sum_{i=1}^k(-1)^{i-1}z_i .
\end{equation}
Every label therefore belongs to $H(U)$ for $U$ consisting of the residues
of $x$ and $y$. For a label with the minus sign we interchange $x$ and $y$
in \eqref{e:H}. By \eqref{e:short} there are at most $C_s$ possible labels.
The first vertex and the ordered labels determine the walk. Thus at most
$C_s$ walks have the same two end vertices in the graph after splitting,
and $W\le C_sM^2$. It follows that
\begin{equation}\label{e:basic}
  D^k\le C_sM .
\end{equation}
This gives only $D\le C_sM^{1/k}$. We need a better estimate.

Now we choose the ends of the walks. Let
\[
  q=(MD^{k-1})^{-1/2},\qquad J=Mq=\sqrt{M/D^{k-1}} .
\]
By \eqref{e:basic}, $J\ge c_s$. For $k=1$ we have $J=\sqrt M$.
Choose each possible first vertex with probability $q$ and each possible
last vertex with probability $q$, all independently. For even $k$ both choices
are made on the $A$ side. They are independent even when the first and last
vertices coincide. Count the walks whose two ends are chosen.

Let $w_z$ be the number of the walks with the first label $z$, and $X_z$ the number of
the counted ones among them. If the first vertex is given, there are at most
$\Delta^{k-1}$ walks with the first label $z$. The same bound holds for
a given last vertex. Indeed, going backwards, the last edge to be taken is
determined by $z$. Thus $w_z\le2M\Delta^{k-1}$ and
\[
  q^2w_z\le C_s,\qquad
  q\Delta^{k-1}\le C_s\sqrt{D^{k-1}/M}\le C_s
\]
by \eqref{e:basic}. We have $\mathbb E X_z=q^2w_z$. In the second moment
we count separately pairs of walks agreeing at both ends, at just one end,
or at neither end, comparing first vertices with first and last with last.
Since there are at most $C_s$ walks with given ends, we get
\[
  \mathbb E X_z^2\le C_sq^2w_z+2q^3w_z\Delta^{k-1}+q^4w_z^2\le C_sq^2w_z .
\]
By the Cauchy--Schwarz inequality $X_z>0$ with probability at least $c_sq^2w_z$.

Let $U$ be the set of the residues of all the chosen vertices. By \eqref{e:walk} all
the first labels of the counted walks belong to $H(U)$. Since $\sum_z w_z=W$,
we obtain
\begin{equation}\label{e:gain}
  c_sD\le c'_sq^2W\le\mathbb E|H(U)| .
\end{equation}
The number of vertices chosen, counting both choices separately,
has mean and variance at most $4J$.
Passing to residues and omitting repetitions can only decrease this number.
Hence $\mathbb E|U|\le4J$ and $\mathbb E|U|^2\le16J^2+4J\le C_sJ^2$.

It remains to consider two cases. Let first $M\le N^{\delta/4}$. Then
$|U|\le4M\le N^{\delta/2}$ for large $N$, and \eqref{e:short} and \eqref{e:gain} give
$D\le C_sJ$, that is, $D^{k+1}\le C_sM$. Since $s>1/(k+1)$, this is enough.

Let now $M>N^{\delta/4}$. Then $\log N\le(4/\delta)\log M$, and by \eqref{e:long}
\[
  D\le C_s(J\log M+J^2N^{-\delta}) .
\]
If the first term is the larger one, then $D^{k+1}\le C_sM\log^2 M\le
C_s M^{(k+1)s}$ since $(k+1)s>1$. If the second one is larger, then
\[
  D^k\le C_sMN^{-\delta}\le C_sM^{1-\delta}=C_sM^{ks} .
\]
In all cases $D\le C_sM^s$.
\end{proof}

Now we put the sets together. We take one set for every power of two and multiply it
by a large number $d$. If these numbers increase very fast, the differences which
come from different sets do not interfere.

Let $N$ run through the powers of two, beginning with a large one, and let $S_N$ be the set which we have constructed for $N$. Put
\begin{equation}\label{e:blocks}
  \Gamma_N=d_N(N+S_N),\qquad\Gamma=\bigcup_N\Gamma_N .
\end{equation}
The integers $d_N$ are chosen one after another, so that $d_N$ is greater than $4N$
and than $4N$ times the largest element of the preceding blocks. Then the blocks are disjoint. We note that $d_N$ may be taken as large as we please.

If $N\le M<2N$, the set $\Gamma_N$ lies in the progression $d_N(N+i)$,
$0\le i<M$. Hence $Q(M)\ge c_sM^s$. For the remaining small $M$ we have $Q(M)\ge1$,
and it is enough to decrease the constant.

Let $A$ and $B$ have at most $M$ elements each. We count the pairs $a\in A$, $b\in B$
with $b-a\in\Gamma$. The blocks with $N<M$ give at most
\[
  M\sum_{N<M}|\Gamma_N|\le C_sM\sum_{N<M}N^s\le C_sM^{1+s}
\]
pairs. For the others join $a$ with $b$ if $b-a\in\Gamma_N$ for
some $N\ge M$. Here we use the ordinary union $A\cup B$ as the vertex set.
An integer which belongs to both sets gives just one vertex. We show by
induction on the number of blocks represented among the edges that any
subgraph with $v$ vertices has at most $C'v^{1+s}$ edges. We have $v\le2M$.

Let $N$ be the largest of these blocks. Remove its edges. The remaining graph consists of connected parts. Let $v_i$ be the numbers of their vertices, and $R$ the largest of these numbers. By the assumption
the remaining edges are at most $C'\sum_iv_i^{1+s}$.

It is essential that two different vertices $x$, $y$ of one connected part are not congruent modulo $d_N$. Indeed, they are joined by a path
of less than $2M\le2N$ edges from the smaller blocks. So $0<|x-y|<d_N$.

Every removed edge joins two vertices congruent modulo $d_N$. In a residue
class with $f\ge2$ vertices subtract the common residue and divide by $d_N$.
The removed edges now give pairs with difference in $N+S_N$, at most
$C_sf^{1+s}$ by \eqref{e:block} and translation invariance. At most one
vertex of this class lies in a fixed largest component. Thus the class
contributes at most $2C_sv^s(f-1)$ edges and all the classes together at
most $2C_sv^s(v-R)$. On the other hand, since $1-x^s\ge s(1-x)$ for
$0\le x\le1$, we have
\begin{equation}\label{e:concave}
  v^{1+s}-\sum_iv_i^{1+s}\ge v(v^s-R^s)\ge s\,v^s(v-R) .
\end{equation}
Hence with $C'=2C_s/s$ the assertion is true for the whole graph. With $v\le2M$ this proves \eqref{e:both}.
\end{proof}

The same proof gives functions which are not exact powers.

\begin{corollary}\label{cor:growth}
Let $k\ge1$ be an integer and $\frac1{k+1}<a\le b<\frac1k$. Let $W$ be a positive nondecreasing function on $[1,\infty)$, for which
\[
  c\Bigl(\frac yx\Bigr)^a\le\frac{W(y)}{W(x)}\le C\Bigl(\frac yx\Bigr)^b,\qquad1\le x\le y .
\]
Then there is a set $\Gamma$ with $I(N)\le C'NW(N)$ and $Q(N)\ge c'W(N)$. For every $n\ge1$ the halo functions of $\mathcal B_{n,\Gamma}$ and
$\mathcal P_{n,\Gamma}$ are of order $u(\log u)^nW(\log u)$, and the halo conjecture is true for these bases.
\end{corollary}

For example, the order may be $u(\log u)^{n+s}(\log\log u)^\beta$ with any real $\beta$, if $0<s<1$ and $1/s$ is not an integer.

\begin{proof}
For large $N$ define $s_N$ by $N^{s_N}=W(N)$. The bounds on $W(N)/W(1)$
put these exponents in a fixed closed interval inside $(\frac1{k+1},\frac1k)$.
Thus both $\delta=1-ks_N$ and $(k+1)s_N-1$ are bounded away from zero.
In Lemmas~\ref{lm:test} and~\ref{lm:block} we can take $p=W(N)/N$
with the same constants for all $N$. Put $D=I_{S_N}(M)/M$. For $M\ge N$
we have $D\le|S_N|\le CW(N)\le CW(M)$. For $M<N$ the proof of
Lemma~\ref{lm:block} gives one of two estimates,
\[
  D^{k+1}\le CM(1+\log M)^2\qquad\text{or}\qquad D^k\le CMN^{-\delta}=C\,\frac MN\,W(N)^k .
\]
By the first one $D\le CM^a\le CW(M)$, since $a>\frac1{k+1}$. By the second one $D\le C(M/N)^{1/k-b}W(M)\le CW(M)$, since $b<\frac1k$.

We put the sets $S_N$ together as before. The contribution from the
powers of two below $M$ is at most
\[
  CM\sum_{N<M} W(N)
   \le C'MW(M)\sum_{N<M}(N/M)^a\le C''MW(M).
\]
For the other blocks we replace $v^s$ by
\[
  \widetilde W(v)=v^a\sup_{1\le t\le v}W(t)\,t^{-a},
\]
which is comparable with $W(v)$, and for which $\widetilde W(v)/v^a$ does not decrease. Then
\[
  v\widetilde W(v)-\sum_iv_i\widetilde W(v_i)\ge v\widetilde W(v)\Bigl(1-\Bigl(\frac Rv\Bigr)^a\Bigr)\ge a\,\widetilde W(v)(v-R),
\]
and this replaces \eqref{e:concave}. The halo functions are given by Theorem~\ref{th:integers}.
\end{proof}

To obtain many logarithms it suffices to mark one vertex on each of a
sequence of vertical lines. These lines may be as far apart as we please.

\begin{theorem}\label{th:thin}
Let $n\ge1$ be an integer, let $0<s\le1$, and let a sequence of numbers $G_1,G_2,\dots$ be
given. There is a basis of rank $n$ with the following properties. On every vertical
line there is at most one marked vertex. If $k_1<k_2<\dots$ are the numbers of
the lines with a marked vertex, then $k_{i+1}-k_i\ge G_i$ for all $i$. The halo
function is of order $u(\log u)^{n+s}$, and the halo conjecture is true.
\end{theorem}

\begin{proof}
Here is the idea. In the proof of Lemma~\ref{pr:lower} only finitely many vertices are used for every $N$, and their heights
depend on the numbers $c$, which are still at our disposal. We choose these numbers so that all the heights are different and
far from one another. There is enough room for this, because the digits can be placed as far from one another as we please.

Take the blocks $\Gamma_N=d_N(N+S_N)$ from the proof of
Theorem~\ref{th:exponents}. For $s=1$ take all the integers of $[0,N)$
for $S_N$. Consider one block and write $d=d_N$. Let $m_1$ run through
$\Gamma_N$, and let $m_2<\dots<m_n$ run through $d(2N+i)$, $0\le i<N$.
For the set $\Theta$ of slopes $2^{-m_1}+\dots+2^{-m_n}$ we have
\[
  |\Theta|=|S_N|\binom{N}{n-1}\ge c_{n,s}N^{n-1+s}.
\]
Put $b_j=b_0+dj$, $1\le j\le N$, and let $B$ consist of these numbers.
Let $A$ be the set of all differences $b_j-m_\nu$. Then $|A|\le3N$.
We shall take $d\ge d_0$ and $b_1>\max m_\nu+2$, where the maximum is
over all the exponents in the block. Thus we can repeat the construction
of Lemma~\ref{pr:lower} with $q=N$.

The marked vertices will be those of the heights \eqref{i:height}, with the slope
$\theta\in\Theta$. The number $J$ of the triples $(\theta,j,\ell)$ is known before
$d$ is chosen. Number the triples beginning with zero. Take an integer
$G\ge1$ larger than all the $G_i$ needed for this block, including the gap
from the preceding block. Put
\[
  c(\theta,j,\ell)=(2N+G+1)\cdot(\text{the number of the triple}),
\]
and choose $d=d_N$ subject to the growth conditions following \eqref{e:blocks}
and to $d>2\bigl((2N+G+1)J+2N+p\bigr)$. Then $c<d$ as required in
\eqref{i:jump}. For a fixed $j$, two different triples give heights differing
by more than $G$, since $N\le\ell\le2N$. For different $j$ the numbers $b_j$
differ by at least $d$ and the corrections $\ell+c$ lie between zero and
$d/2$. Thus the heights differ by more than $d/2>G$. Finally choose $b_0$
so large that $b_1>\max m_\nu+2$ and every new height exceeds every earlier
one by more than $G$. This gives the required separation.

The marked vertices belong to $\mathcal B_{n,\Gamma}$, and the rank is at most $n$.
By \eqref{i:up} and \eqref{e:both} we have the weak type with the function
$t(1+\log^+t)^{n+s}$. As in \eqref{i:count}, for each $N$
\[
  h(2^{CN})\ge cN|\Theta|\ge c'_{n,s}N^{n+s} .
\]
Since $h$ does not decrease and successive values of $N$ differ by a factor
of two, $h(u)\ge c_{n,s}(\log u)^{n+s}$ for all large $u$.
If the rank were less than $n$, Theorem~\ref{th:finite} would give
$h(u)\le C(1+\log^+u)^n$, which contradicts the last estimate. So the rank is $n$. The
halo conjecture follows as before.
\end{proof}

For $s=1$ this is the order $u(\log u)^{n+1}$, the largest one in rank $n$.

Now we return to the bases of all rectangles.

\begin{corollary}\label{cor:alpha}
Let $\alpha>1$. There is a set of directions such that the basis of all rectangles
with a side in one of these directions differentiates the integrals of the functions
of $L(\log L)^\alpha$, and for every $\beta<\alpha$ does not differentiate the
integrals of all functions of $L(\log L)^\beta$.
\end{corollary}

\begin{proof}
Write $\alpha=n+s$ with an integer $n\ge1$ and $0<s\le1$. Take the set $\Gamma$ of
Theorem~\ref{th:exponents} and the directions with the slopes of $\Omega_{n,\Gamma}$. By \eqref{i:up} the maximal operator over the
parallelograms of these slopes, of all thicknesses, is of weak type with the function
$t(1+\log^+t)^\alpha$. Every rectangle lies in such a parallelogram of comparable
area, if necessary after a rotation by a right angle, as at the end of the proof of
Theorem~\ref{main}. So the same estimate holds for the rectangles. The
differentiation follows from it in the usual way, by approximation with continuous
functions \cite[Chapter~III, Section~3]{G}.

On the other hand, the halo function of $\mathcal B_{n,\Gamma}$ is at least
$c\,u(\log u)^\alpha$ for large $u$. As in the proof of Theorem~\ref{th:halo}(b), this
is true for the rectangles as well. It remains to apply the theorem of de Guzm\'an which we used in the proof of
Theorem~\ref{th:jump}, with $\Phi(t)=t(1+\log^+t)^\beta$ and $0\le\beta<\alpha$.
For $\beta<0$ the failure of differentiation for $\beta=0$ suffices, since
$L\subset L(\log L)^\beta$.
\end{proof}

The value $\alpha=1$ is possible only for finitely many directions.
Indeed, given infinitely many directions, we can rotate the axes and keep
an infinite set of slopes $\Omega\subset[0,1)$. For $v\in T(\Omega)$ at
height $k$ take $\theta\in I_v\cap\Omega$ and put $w=2^{-k}$.
The slope of $P_v$ differs from $\theta$ by at most $w$. Thus $P_v$ lies
in a parallelogram of slope $\theta$ with horizontal projection of length
one and vertical side $2w$. Projecting onto the direction of slope $\theta$
and its perpendicular, we obtain a rectangle of area
\[
  2w+\frac{4w^2\theta}{1+\theta^2}\le4w .
\]
So the lower estimate of Theorem~\ref{th:gap} for $\mathcal B_\Omega$
holds also for the rectangles. By the same theorem of de Guzm\'an they
cannot differentiate the integrals of all functions of $L\log L$.

We return to rank one and let $\Gamma$ be arbitrary. Theorem~\ref{th:integers}
gives $\varphi_{\mathcal B}(u)\le C uI(N(u))$. How much do the differences
which occur only a few times contribute to the halo function?
After the proof of Theorem~\ref{th:native} we give an example in which
$\varphi_{\mathcal B}(u)/(uI(N(u)))$ tends to zero
(Corollary~\ref{cor:decimal}). We shall count only the differences which
occur sufficiently often. For $a>0$ put
\begin{equation}\label{n:P}
  \Pi_a(N)=N+\max\sum_{m\in\Delta}\nu_m(A,B),
\end{equation}
where the maximum is over the sets $A$, $B$ of at most $N$ integers and over the finite sets $\Delta\subset\Gamma$ such that
\[
  \nu_m(A,B)\ge a\log\Bigl(2+\frac{|\Delta|}N\Bigr)\quad\text{for every }m\in\Delta .
\]
We write $\Pi$ for $\Pi_1$. The more differences we take, the more times each
of them must occur. The function $\Pi_a$ does not decrease.

\begin{theorem}\label{th:native}
Let $\mathcal B$ be one of the bases $\mathcal B_{1,\Gamma}$,
$\mathcal P_{1,\Gamma}$, and $h=h_{\mathcal B}$. There are absolute
constants $C\ge1$ and $c>0$, with $C$ an integer, such that for every $\Gamma$ and
every integer $N\ge1$
\begin{equation}\label{n:window}
  c\,\Pi(N)\le h(2^{CN}),\qquad h(2^N)\le C\,\Pi(CN) .
\end{equation}
For all functions, with $t=|f|/\alpha$,
\begin{equation}\label{n:up}
  |\{M_{\mathcal B}f>\alpha\}|\le
  C\int_{\R^2}t\,\Pi\bigl(CN(t)\bigr),\qquad\alpha>0 ,
\end{equation}
where the integrand is zero for $t=0$. The three conditions
\begin{align}
  h(u^2)&\le C'h(u)\quad\text{for all large }u,\label{n:regular}\\
  \Pi(2N)&\le C'\Pi(N)\quad\text{for all }N,\label{n:double}\\
  \Pi_{1/8}(N)&\le C'\Pi(N)\quad\text{for all }N\label{n:eighth}
\end{align}
are equivalent. Here $C'$ may depend on $\Gamma$ and need not be the same in
the three conditions. If they hold, $h(2^N)$ is of order $\Pi(N)$, and
the halo conjecture is true for $\mathcal B$.
\end{theorem}

\begin{proof}
Here is the idea. We put $D(N)=I(N)/N$. We show that the differences which occur
at least $C\log(2+D(N))$ times do enter the halo function, and that the others
are not needed in the estimate from above. The first is a construction. It is similar to that of Lemma~\ref{pr:lower}, but now the slopes may be too many for one
strip, and we distribute them among several strips. For the second we repeat the proof of Theorem~\ref{main} with another function in place of the exponential
of the count. Its logarithm is large as soon as a point is covered at least once. This helps us to pay for the differences which occur rarely.

We begin with the construction.

\begin{lemma}\label{lm:often}
Let $|A|,|B|\le N$, and let $\Delta\subset\Gamma$ be finite and not empty. With
absolute constants $C_1,C_2,c_1>0$
\begin{equation}
  h_{\mathcal B_{1,\Gamma}}(2^{C_1N})\ge c_1\sum\nu_m(A,B),
\end{equation}
where the sum is over the $m\in\Delta$ with
$\nu_m(A,B)\ge C_2\log(2+|\Delta|/N)$.
\end{lemma}

\begin{proof}[Proof of Lemma~\ref{lm:often}]
As in Lemma~\ref{pr:lower} we use a set given by binary digits, stopped
intervals and strips. This time there may be too many slopes for one strip.
We use several more digits of $y$ to distribute the slopes among different
strips. For a given slope some of these digits are prescribed by the intercept.
The others determine what part of the line lies in $E$.

Put
\[
  W=64\lceil1+|\Delta|/N\rceil,\qquad a_0=\lceil8\log_2W\rceil .
\]
Since $W\le64(2+|\Delta|/N)$, we may choose an absolute $C_2$ so large
that $C_2\log(2+|\Delta|/N)\ge8a_0$. We count only
the $m$ with $\nu_m\ge8a_0$. If there are none, there is nothing to prove.
Divide $A$ and $B$ into residue classes modulo four. For each such $m$ the class
of $a$ determines that of $a+m$. So one pair of classes contains at least a
quarter of the pairs with difference $m$. Assign $m$ to this pair of classes.
Of the sixteen pairs of classes take the one with the largest sum of $\nu_m$
over the $m$ assigned to it. Denote the set of these $m$ by $\Delta_*$.
From now on $A$ and $B$ are the two classes chosen, and $\nu_m'$ counts
the pairs in them. Thus $\nu_m'\ge\nu_m/4\ge2a_0$ for $m\in\Delta_*$.

Number all the elements of $\Delta$ in increasing order. For $r=0,\dots,W-1$
choose the elements whose numbers are congruent to $r$ modulo $W$.
The choice may be empty. Denote the chosen elements by $\beta$ and their
number by $G$. Then $G\le\lceil|\Delta|/W\rceil\le N$. From $\Delta_*$
omit the $m$ at a distance less than five from some $\beta$. Each $m$ is
omitted for at most nine values of $r$. So for some $r$ the omitted $m$
account for at most $9/W$ of the sum of $\nu'_m$ over $\Delta_*$.
Fix this $r$ and use only the remaining $m$ in what follows. Their sum
of $\nu'_m$ is at least half the previous one. Let $\sigma_m$ be the number
of the $\beta<m$. At most $W$ of our $m$ have the same $\sigma_m$.
This holds also for the empty choice, since then $|\Delta|<W$.

Let $T$ be an integer, $T>\max\Delta+4N+10$. Move $A$ and $B$ by the same integer so that
they lie to the right of $T$. Let $X$ be the set of the $x$ with four zeros after
each place of $A$, and $X'$ the set of the $y$ with four zeros after each place of
$B$. Let $p_0$ be the product of their densities. Let $X''$ be the part of $X'$
where the digits with the numbers $\beta+1$, that is, the first digits after the
places $\beta$, are also zeros. Put $p=2^{-G}p_0$.

First we do not look at the places $\beta$. For $\theta=2^{-m}$ let
\[
  F_m(z)=\int_0^1\ind_X(x)\ind_{X'}(z+\theta x)\dd x .
\]
This function has the mean $p_0$ and the period $2^{-T}$. If $a\in A$ and
$a+m\in B$, then $F_m(z)>0$ implies that $2^{a+m}z$ differs from an
integer by less than $1/16$. The four digits of $z$ after this place are
$0000$ or $1111$. The blocks of four digits do not overlap. Hence the dyadic
intervals four digits beyond the last of these places on which the integral of
$F_m$ is positive have total length at most $8^{-\nu'_m}$ in a unit interval.
Let $a_0\le\ell\le\nu'_m$. Begin with intervals of length $2^{-T}$, bisect
and stop when the mean of $F_m$ exceeds $2^\ell p_0$. On the last grid
the intervals where we have not stopped carry at most
$2^\ell p_0\,8^{-\nu'_m}\le p_0/2$. The mean on each stopped interval
is at most $2^{\ell+1}p_0$. Thus the union $Z_{m,\ell}$ of these intervals
has period $2^{-T}$, and its measure in a unit interval lies between
$2^{-\ell-2}$ and $2^{-\ell}$.

Now we take the places $\beta$ into account. Let $W_m$ consist of the dyadic
intervals of length $2^{-m}$ on which the digits of $z+t$ in the places
$\beta+1$ with $\beta<m$ are zero for every $0\le t\le2^{-m}$.
For $t=0$ these conditions leave the part $2^{-\sigma_m}$ of a unit interval.
We lose a cell only if adding one to its number changes one of the prescribed
digits. For this to happen, all the digits following the last prescribed one,
up to the $m$-th, must be ones. There are at least four of them. So we lose
at most $1/16$ of the cells, and none if $\sigma_m=0$. In particular the
measure of $W_m$ on a unit interval is between $\tfrac12\,2^{-\sigma_m}$
and $2^{-\sigma_m}$.

For $z\in W_m$ and $0<x<1$ the number $y=z+2^{-m}x$ satisfies the conditions
at the places $\beta<m$. As $y$ runs over an interval of length $2^{-m}$,
the fractional part of $2^my$ runs once through $[0,1)$, up to endpoints.
So the conditions at the places $\beta>m$ hold for the part $2^{\sigma_m-G}$
of the $x$. These $x$ form at most $2^{\max\Delta-m}+2$ intervals.
The integrand in $F_m(z)$ has period $2^{m-T}$ in $x$. Discarding incomplete
periods at the ends of the intervals costs at most
$2(2^{\max\Delta-m}+2)2^{m-T}<2^{-G-1}$ in length. Hence
\begin{equation}\label{n:late}
  \int_0^1\ind_X(x)\ind_{X''}(z+2^{-m}x)\dd x\ge
  \tfrac12\,2^{\sigma_m-G}F_m(z),\qquad z\in W_m .
\end{equation}

Put $H=2^{2N+3}$ and $E=(X\cap[0,1])\times(X''\cap[-H,2H])$, so that $|E|=3Hp$. We
assign to the pair $(m,\ell)$ the strip
\[
  2^{t-1}<x<2^t,\quad0<y<H,\qquad t=\sigma_m+\ell ,
\]
and in it the points with $y-2^{-m}x\in W_m\cap Z_{m,\ell}$. The stopped intervals
are shorter than $2^{-m}$, so that each of them, if it has an inner point in $W_m$, lies in $W_m$.
By \eqref{n:late} the average of $\ind_E$ over the parallelogram
$0<x'<2^t$, $y'-2^{-m}x'\in J$, where $J$ is the stopped interval, is greater than
\[
  2^{-t}\cdot\tfrac12\,2^{\sigma_m-G}\cdot2^\ell p_0=\tfrac p2 .
\]
The height of its vertex is greater than $m$, so that it belongs to
$\mathcal B_{1,\Gamma}$. Since $W_m$ consists of whole periods of
$Z_{m,\ell}$, the area of our set is at least
$H\,2^{t-1}\cdot\tfrac12\,2^{-\sigma_m}\cdot2^{-\ell-2}=H/16$.

We estimate the intersections. Let two pairs $(m,\ell)\ne(m',\ell')$ belong to
one strip. Then $m\ne m'$. Let $\sigma_m\ge\sigma_{m'}$, and so $\ell\le\ell'$. Keep the conditions
$z\in W_m$, $z\in Z_{m,\ell}$ for $z=y-2^{-m}x$ and the condition
$z'\in Z_{m',\ell'}$ for $z'=y-2^{-m'}x$. For fixed $x$ the interval of
integration in $z$ is $(-2^{-m}x,H-2^{-m}x)$. We may replace it by $[0,H)$,
since the integrand has period one in $z$ and $H$ is an integer.
Now interchange the integrations. For fixed $z$ the number
$z'=z+(2^{-m}-2^{-m'})x$ runs over a whole number of periods, since
$2^T(2^{-m}-2^{-m'})$ is a nonzero integer and the width of the strip is
an integer. So the area of the intersection is at most
\[
  H\,2^{t-1}2^{-\sigma_m}2^{-\ell}2^{-\ell'}\le H\,2^{-\max(\ell,\ell')} .
\]
For a given $\ell'$ in this strip $\sigma_{m'}$ is known, and there are at most
$W$ of the $m'$. Hence the intersections of one set with the others have together
the area at most
\[
  HW\sum_{j\ge a_0}2^{-\max(\ell,j)}\le2HW2^{-a_0}\le2HW^{-7} .
\]
Indeed, for $d=\ell-a_0\ge0$ we have $(d+2)2^{-d}\le2$.
The loss is less than $H/32$. So the union in all the strips has area at
least $cH$ times the number of pairs $(m,\ell)$. For each remaining $m$
there are at least $\nu_m'/2$ choices of $\ell$, since $\nu_m'\ge2a_0$.
Thus the number of pairs $(m,\ell)$ is at least $1/256$ of the sum in
the lemma. As $|E|=3Hp$ and
$2/p\le2^{10N}$, the assertion follows.
\end{proof}

To get the first inequality in \eqref{n:window}, let $A$, $B$, $\Delta$
give the maximum in $\Pi(N)$. If $\Delta$ is nonempty, use
$k=\lceil C_2\rceil$ disjoint copies of each set, with the same translations
for both sets. For each $m\in\Delta$ the number of pairs is multiplied
at least by $k$. So the condition of Lemma~\ref{lm:often} holds with
$kN$ in place of $N$. The term $N$ is obtained from a single difference
$m\in\Gamma$ with $N$ pairs, if $N$ is large. For bounded $N$ use $h\ge1$.
Since $\mathcal B_{1,\Gamma}\subset\mathcal P_{1,\Gamma}$, the inequality
holds for both bases.

Now we show how the numbers which will appear in the estimate from above are expressed by $\Pi$. Let $B\ge1$ and $a_0>0$ be fixed, and let
$s\ge a_0\log(2+D(N))$. Then for the number \eqref{i:Ps}
\begin{equation}\label{n:hcost}
  I_s(N)\le \Pi(CN),\qquad
  \frac{I(N)}{\log(2+D(N))}\le C\,\Pi(3N) ,
\end{equation}
where $C$ depends on $B$ and $a_0$ only.

To prove the first inequality take for $\Delta$ the differences $m$ of the sum \eqref{i:Ps}. There are at
most $\lceil B\rceil^2I(N)$ of them. Take $r\ge1/a_0$ copies of the two sets. Now every $m\in\Delta$ occurs at least $\log(2+D(N))$ times, and
$|\Delta|/(CN)\le D(N)$ if $C\ge\lceil B\rceil^2$. If also $C\ge r\lceil B\rceil$, the condition in the definition of $\Pi(CN)$ is satisfied.

To prove the second inequality take $A$, $B$ of at most $N$ integers each
with $I(N)$ pairs, and put $v=\lceil\log(2+D(N))\rceil$. Divide each set into
$v$ parts, as equal as possible. Two parts $A'$, $B'$ retain at least
$I(N)/v^2$ pairs. Put $\Delta=\Gamma\cap(B'-A')$. Take $v$ disjoint copies
of $A'$ and $B'$, using the same translations for both sets. Each union has
at most $N+v\le3N$ elements. Each $m\in\Delta$ now occurs at least
$v\nu_m(A',B')$ times. We need only these differences. Since
$|\Delta|\le I(N)$, we have $\log(2+|\Delta|/(3N))\le v$. Hence
\[
  \Pi(3N)\ge v\sum_{m\in\Delta}\nu_m(A',B')\ge I(N)/v .
\]

Now we pass to the estimate from above. Let $\kappa>0$ be small and $K_0\ge10$ large, both to be chosen later as absolute
constants. Put
\begin{equation}\label{n:K}
  K=K_0+\kappa\lfloor\log_2D(N)\rfloor .
\end{equation}
Unless otherwise stated, the constants below may depend on
$\kappa$ and $K_0$. We return to the notation of Lemma~\ref{lm:pair}.
Let $C_0,\tau>0$ be given, $e^{-C_0N}\le d\le1$ and $0\le f\le R=e^{C_0N}$
with $f$ of bounded support. Since
$L=2+\log(1+R/d)\le(2C_0+3)N$, choose $B$ in Lemma~\ref{lm:pair}
for the constant $2C_0+3$. Put $s=\tau K/2$ and
\[
  I^{**}(N)=I_{\tau K/2}(N)+\frac{I(N)}{\log(2+D(N))} .
\]
Since $s\ge a_0\log(2+D(N))$ with some $a_0>0$, it follows from \eqref{n:hcost} that
\begin{equation}\label{n:cost}
  I^{**}(N)\le C\,\Pi(CN) .
\end{equation}
Moreover $(T-2s)_+\le2\psi_s(T)$, since for $T\ge2s$ the right side exceeds
the left by $(\sqrt T-2\sqrt s)^2$. So Lemma~\ref{lm:pair} gives
\begin{equation}\label{n:tail}
  \int\sum_{m\in\Gamma}(T_m-\tau K)_+\dd\mu\le C\,I^{**}(N)\int f ,
\end{equation}
uniformly in the grids and in $c$. This is the place where it was important that the number $s$ is the same on both sides of \eqref{clip}.

In the sequel the measure will be different for different slopes. Let
$B_m$, $m\in\Gamma$, be bounded measurable sets, only finitely many of them
nonempty. We consider only the corresponding $m$. Let $0<\xi<1$ and
\[
  d\nu_m=(\xi+\ind_{B_m})\dd\mu .
\]
Denote by $e_Q^m$ the mean of the product of the two signs on $Q$ with respect to
$\nu_m$, and by $e_Q$ that with respect to $\mu$. If $Q$ runs over the boxes with
$j-i=m+c$, then
\begin{equation}\label{n:switch}
  \sum_Q\nu_m(Q)|e_Q^m-e_Q|^2\le C\Bigl(1+\log\frac1\xi\Bigr)\mu(B_m) .
\end{equation}
with an absolute $C$. Indeed, for fixed $m$ and $c$ the boxes form one filtration. When $i$ and
$j$ increase by one together, every box is divided into four. Let
$q=\nu_m(Q)/\mu(Q)$ on each box of one generation. The integral of $q\log(q/\xi)$
increases on $Q$ by $\nu_m(Q)$ times the relative entropy of the two sets of four
probabilities, which is at least $c\,\nu_m(Q)|e_Q^m-e_Q|^2$. All these integrals
are nonnegative, since $q\ge\xi$, and they are at most the integral of
$(\xi+\ind_{B_m})\log((\xi+\ind_{B_m})/\xi)$, which vanishes outside $B_m$.

Let $f,d,N$ be as in \eqref{n:tail}, let $\xi=e^{-\gamma K}$ with a fixed
$\gamma>0$, and let $v_m=(\xi+\ind_{B_m})(d+f)$ be the density of $\nu_m$. Put
\[
  \mathcal E_m(v_m)=\sum_s\int_{\R^2}\frac{|T_{s,r}v_m|^2}{(v_m)_{s,r}},
  \qquad r=2^{-m}s ,
\]
where $s$ runs over the powers of two, $T_{s,r}=D_s^xD_r^y$ and
$(v_m)_{s,r}=A_s^xA_r^yv_m$. Then
\begin{equation}\label{n:weighted}
  \sum_m\mathcal E_m(v_m)\le C'I^{**}(N)\int f
  +C(1+\gamma K+\tau K)\sum_m\mu(B_m) .
\end{equation}
Here $C'$ depends on $\tau,\gamma,\kappa,K_0,C_0$, and $C$ is absolute.

To prove this we pass to the dyadic boxes by the translation of the grids, as in \eqref{i:smooth}, for each $m$
with its own density $v_m$, but with the same grids for all $m$. The mixed
difference of $v_m$ on $Q$ divided by the mean of $v_m$ is $e_Q^m$. By
\eqref{n:switch} we may replace $e_Q^m$ by $e_Q$. This gives the term
$C(1+\gamma K)\sum\mu(B_m)$. It remains to estimate
\[
  \sum_m\int_{\R^2}\Bigl(\sum_{\substack{Q\\j-i=m+c}}e_Q^2\ind_Q\Bigr)
  (\xi+\ind_{B_m})\dd\mu .
\]
The terms with $\xi$ give at most $C\xi I(N)\int f$ by Lemma~\ref{lm:pair}, and
$\xi\log(2+D(N))$ is bounded. On $B_m$ replace $e_Q$ by the product of the
means of the two signs. The error costs $CN\int f$ by \eqref{i:entropy}, and the products give at most
\[
  2\int\sum_m(T_m-\tau K)_+\dd\mu+2\tau K\sum_m\mu(B_m) .
\]
Now apply \eqref{n:tail}. The coefficient of $\sum_m\mu(B_m)$ in
\eqref{n:weighted} is independent of $C_0$ and $B$.

We return to the proof of Theorem~\ref{th:native}. The second term in
\eqref{n:weighted} contains the mass of each $B_m$ multiplied by
$C(1+\gamma K+\tau K)$. To absorb it we need the same mass on the left,
multiplied by $K$. In the proof of Theorem~\ref{main} we used the exponential
of the count. We shall change this function so that its logarithm gives us
the count as before and, in addition, $K$ wherever the count is at least
one. The change costs a factor $e^K$ only in the terms which contain the
small parameter $\delta$.

Let $\alpha=1$, and let $f\ge0$ be bounded and of bounded support. Divide $f$ into
the parts $f_i$ as in the proof of \eqref{i:up}, and put $N_i=2^i$. We unite the
parts with the same
$j=\lfloor\log_2D(N_i)\rfloor$ into one group. Put
\[
  K_j=K_0+\kappa j,\quad\delta_j=2^{-\lceil bK_j\rceil},\quad
  d_i=2^{-i-1}\delta_j^2,\quad f^{(j)}=\sum f_i ,
\]
where we need only the finitely many $i$ with $f_i\ne0$, and each sum is over
the $i$ of the group $j$. The constant $b>0$ will be chosen below. Remove
all the sets $\{\ms f^{(j)}>\delta_j^2\}$. By \eqref{strong}, applied to
$f^{(j)}/\delta_j^2$,
their measure is at most
\[
  C\sum_j\delta_j^{-2}\sum_i(1+|\log\delta_j|+N_i)\int f_i
  \le C\sum_iI^{**}(N_i)\int f_i ,
\]
provided $2b\kappa<1$. Indeed,
$\delta_j^{-2}\le C2^{2b\kappa j}\le C'2^j/(1+j)$ and $j\le i$, since
$1\le D(N_i)\le N_i$. Thus $1+|\log\delta_j|+N_i\le C N_i$, and
$2^jN_i/(1+j)\le C I(N_i)/\log(2+D(N_i))$.
Every parallelogram meeting the complement of the removed sets contains
a point where $\ms f^{(j)}\le\delta_j^2$ for all $j$. At this point
$\ms f\le\sum_j\delta_j^2$, which we can make as small as we please.
The removed sets take care of the slope zero.

Take a finite collection of parallelograms with average greater than one,
each containing such a point. For each slope $\theta=2^{-m}$ replace $y$
by $y/\theta$ and then put $z=y-x$ as in Section~\ref{sec:lac}.
Write $v^\sharp(x,z)=v(x,\theta(x+z))$ for a function $v$ on the original
plane. Make the selection of that section. For one pair of grids we have
the rectangles $R=I\times J$ with the properties \eqref{props}. Denote by $Y_m$ the
sum of their areas in the normalized coordinates, and by $Y=\sum_m\theta Y_m$ the sum of all
areas in the original ones. We must estimate $Y$.

Fix a group $j$ and write $K$, $\delta$ for $K_j$, $\delta_j$. Leave out the
rectangles with $V_R>\delta X_R$. By the axis-parallel hull through a good
point the integral of $(f^{(j)})^\sharp$ over each of them is at most
$\delta^2 X_R(X_R+V_R)\le2\delta|R|$, and their sum is at most $2\delta Y_m$.
Keep the other rectangles in their original order. On almost every vertical line
the part of a selected interval covered by its descendants can only decrease.
Thus \eqref{tree} still holds for every initial part of this family.
Let $B_m$ be the union of the sets $(I/2)\times J$ for the remaining rectangles.
We use the same letter for this set in the original plane. Put
\[
  v_{mi}=(\xi+\ind_{B_m})(d_i+f_i),\qquad\xi=e^{-\gamma K},\qquad
  v=\sum_iv_{mi} ,
\]
where $i$ belongs to the group. Then $v\le2(\delta^2+f^{(j)})$.

For an initial part $\mathcal A$ of the remaining selection let
\begin{equation}\label{n:CA}
  n_{\mathcal A}=\sum_{R\in\mathcal A}\beta_I(x)\ind_J(z),\qquad
  C_{\mathcal A}=1+b_K\bigl(e^{\sigma n_{\mathcal A}}-1\bigr),\qquad
  b_K=\frac{e^K}{1-e^{-\sigma}} ,
\end{equation}
where $\sigma$ is the constant $\gamma$ of Section~\ref{sec:lac}. This function takes the place of the exponential of the count. Where there are no rectangles, it is equal to one. Since
$b_K\ge1$, we always have $\log C_{\mathcal A}\ge\sigma n_{\mathcal A}$. And if $n_{\mathcal A}\ge1$, then
\[
  C_{\mathcal A}\ge b_Ke^{\sigma n_{\mathcal A}}\bigl(1-e^{-\sigma n_{\mathcal A}}\bigr)\ge e^{K+\sigma n_{\mathcal A}} .
\]
Let $\mathcal S$ be the whole remaining
family. On $B_m$ we have $n_{\mathcal S}\ge1$. Hence, with $d^{(j)}=\sum_id_i$,
\begin{equation}\label{n:twolog}
  \sigma\sum_{R\in\mathcal S}\int_{(I/2)\times J}(f^{(j)})^\sharp
  +K\int_{B_m}(d^{(j)}+f^{(j)})^\sharp
  \le\int v^\sharp\log C_{\mathcal S} .
\end{equation}
The first term counts a point as many times as it belongs to a set
$(I/2)\times J$. The second counts each point of $B_m$ just once.

Put
$L_t^{\mathcal A}=\log P_tC_{\mathcal A}$ and repeat the argument of
Section~\ref{sec:lac}, with $v$ in place of $g$ and with the potential
$\rho_t L_t^{\mathcal A}$. A rectangle enters when $t=\delta X_R$.
With $\mathcal E_m$ in the original coordinates we claim
\begin{equation}\label{n:inserted}
  \int v^\sharp\log C_{\mathcal S}\le
  Ce^K\delta\Bigl(1+\log\frac1\delta\Bigr)Y_m
  +C\theta^{-1}\mathcal E_m(v) ,
\end{equation}
where $C$ is absolute.

Let us see what changes in the proof. Since $P_t1=1$, we have
\[
  L_t^{\mathcal A}=\chi_K\bigl(\log P_te^{\sigma n_{\mathcal A}}\bigr),\qquad\chi_K(r)=\log\bigl(1+b_K(e^r-1)\bigr),
\]
and for $r\ge0$ we have
\[
  0\le\chi_K'(r)=\frac{b_K e^r}{1+b_K(e^r-1)}\le b_K .
\]
So \eqref{insert} and \eqref{xder} hold with the factor $b_K\le Ce^K$
on the right. In \eqref{entry} we
have now $\ms f^{(j)}\le\delta^2$ at the good point, and the integral is at most
$C(\delta^2+\delta^2/\delta)|R|\le C'\delta|R|$. The estimate \eqref{enlarged}
holds with $v$, because $v\le2(1+f)$. So the insertions and all the errors
$E_{t,s}$ receive the factor $e^K$, and their sum is at most the first term of
\eqref{n:inserted}.

For the variance we compare the kernels directly in $P_tC_{\mathcal A}$.
The proof of \eqref{oscillation} works for any bounded positive function and uses
no derivative of $\chi_K$. Thus \eqref{identity} and \eqref{oscillation}
hold with $C_{\mathcal A}$ without any new factor. In the weighted mean
$J_P$ use $v$ in place of $g$.
Only the replacement by this mean involves \eqref{moveerror} and
costs the additional factor $e^K$. The variance estimate
\eqref{oscint} is unchanged. Hence the coefficients of $\mathcal N_t$
and of the energy in \eqref{pay} are unchanged. The half sides $s,s$
in normalized coordinates become $s,2^{-m}s$ in the original plane.
Since $\dd x\dd z$ is $\theta^{-1}$ times the original element of area,
we obtain \eqref{n:inserted}.

Multiply \eqref{n:twolog} and \eqref{n:inserted} by $\theta$. The second
term on the left of \eqref{n:twolog} becomes
$K\sum_i\int_{B_m}(d_i+f_i)$ in the original plane.
By Cauchy's inequality $\mathcal E_m(v)\le\sum_i\mathcal E_m(v_{mi})$.
For each $i$ add over $m$ by \eqref{n:weighted}, with $f_i$, $d_i$, $N_i$.
The second terms of \eqref{n:weighted} give together at most
\[
  C(1+\gamma K+\tau K)\sum_m\int_{B_m}(d^{(j)}+f^{(j)}) ,
\]
where $C$ is absolute. First choose $\gamma$ and $\tau$ so small that
$C(\gamma+\tau)\le1/4$, then $K_0$ so large that $C\le K_0/4$.
The coefficient is now at most $K/2$ and the sum is absorbed by the second
term on the left of \eqref{n:twolog}, summed over the slopes.

The other errors, with the rectangles which were left out, are at most
\[
  CY\sum_{j\ge0}e^{K_j}\delta_j\Bigl(1+\log\frac1{\delta_j}\Bigr) .
\]
Choose $b$ with $b\log2>1$ and then $0<\kappa<1/(2b)$.
The summands are at most $C_b(1+K_j)e^{-(b\log2-1)K_j}$.
As $K_j=K_0+\kappa j$, we can increase $K_0$ so that the error is less
than $\sigma c_0Y/2$. This is why we grouped the $f_i$. There may be many
$i$ with the same $j$, and we pay for the error only once for this group.
Now choose $C_0$ so that $d_i\ge e^{-C_0N_i}$ and $f_i\le e^{C_0N_i}$
for all $i$. This is possible since $j\le i$. Finally choose $B$ in
Lemma~\ref{lm:pair} for $2C_0+3$. All these constants are absolute.

Add the resulting inequalities over the groups and restore the omitted
rectangles at the cost included above.
By \eqref{props} the first terms on the left now give at least
$\sigma c_0Y$. Hence by \eqref{n:cost}
\[
  Y\le C\sum_iI^{**}(N_i)\int f_i\le C'\sum_i\Pi(CN_i)\int f_i .
\]
Since $N_i=2^i\le1+\log^+f$ where $f_i>0$, the last sum is bounded by the
right side of \eqref{n:up}. Sum over the nine pairs of grids. The discarded
rectangles are covered as in Section~\ref{sec:lac}, and the removed sets
have already been estimated. Passing from finite collections to the whole
level set and then truncating $f$ gives \eqref{n:up} for $\mathcal P_{1,\Gamma}$,
and hence for $\mathcal B_{1,\Gamma}$. Taking $f=2^N\ind_E$ and using
$N(2^N)\le 2N$ we obtain the second inequality in \eqref{n:window}.

It remains to prove the last assertions. Let \eqref{n:regular} be satisfied. Then by \eqref{n:window}
\[
  \Pi(2N)\le C\,h(2^{2CN})\le C''h(2^{\lfloor N/C\rfloor})\le C'\Pi(N)
\]
for large $N$. Indeed, a bounded number of doublings of $\lfloor N/C\rfloor$
suffices to reach or exceed $2CN$. For bounded $N$ we increase the constant.
Conversely, let \eqref{n:double} hold and $2^N\le u<2^{N+1}$ with $N$ large.
By a bounded number of doublings in \eqref{n:double} we now get
\[
  h(u^2)\le h(2^{2N+2})\le C\,\Pi\bigl(C(2N+2)\bigr)\le C''\Pi(\lfloor N/C\rfloor)\le C'h(2^N)\le C'h(u) .
\]
Under either condition, \eqref{n:window} and \eqref{n:double} give
$h(2^N)$ of order $\Pi(N)$.

We compare \eqref{n:double} and \eqref{n:eighth}. Let $A$, $B$, $\Delta$
give the maximum in $\Pi(2N)$. Divide each set into two parts with at most
$N$ elements. Assign each $m\in\Delta$ to a pair of parts in which at least
$\nu_m/4$ pairs remain. Choose one of the four pairs of parts for which
the sum of the original $\nu_m$ over the assigned $m$ is at least a quarter
of the whole sum. Let $\Delta'$ consist of the $m$ assigned to it.
Since $(2+x)^2\ge2+2x$, we have
$\log(2+|\Delta'|/N)\le2\log(2+|\Delta|/(2N))$.
So each $m\in\Delta'$ still occurs at least $\frac18\log(2+|\Delta'|/N)$
times. We have kept at least a sixteenth of the sum, and hence
\[
  \Pi(2N)\le16\,\Pi_{1/8}(N) .
\]
Conversely, take eight disjoint copies of each set giving the maximum in
$\Pi_{1/8}(N)$, with the same translations for both sets. Keep the original
$\Delta$. Each of its differences now occurs at least $\log(2+|\Delta|/N)$
times. Thus $8\Pi_{1/8}(N)\le\Pi(8N)$, and the two inequalities prove the
equivalence of \eqref{n:double} and \eqref{n:eighth}.

If the conditions are satisfied, $\Pi(CN(t))\le C'h(t)$ for large $t$, and for bounded
$t$ the left side is bounded. So by \eqref{n:up} $M_{\mathcal B}$ is of weak type with the
function $\varphi_{\mathcal B}$, and this is \eqref{eq:conj}.
\end{proof}

The condition \eqref{n:regular} is satisfied, for example, if the halo function is
of order $u(\log u)^a(\log\log u)^b$. So, if the halo function of such a
basis is regular, one need not know it in order to say that the conjecture is
true. And the conditions \eqref{n:double} and \eqref{n:eighth} concern only the integers. We do not know whether they hold for all $\Gamma$. In particular, we do not know this
for the squares.

\bigskip

How much can the condition on multiplicities in \eqref{n:P} cost?
Consider the two sets
\[
 A=\{-10^i:1\le i\le N\},\qquad B=\{10^j:N<j\le 2N\}.
\]
All $N^2$ differences are sums of two distinct powers of ten, and
each occurs just once. Can we still count a fixed fraction of all the pairs if we choose
$A$ and $B$ so that the differences occur sufficiently often?

\begin{corollary}\label{cor:decimal}
Let $\Gamma=\{10^i+10^j:1\le i<j\}$, where $i,j$ are integers. Then
\begin{equation}\label{dec:counts}
 I(N)=N^2,\qquad \Pi(N)\asymp\frac{N^2}{\log(2+N)} .
\end{equation}
For both $\mathcal B_{1,\Gamma}$ and $\mathcal P_{1,\Gamma}$ the halo
conjecture holds and
\begin{equation}\label{dec:halo}
 \varphi_{\mathcal B}(u)\asymp
          \frac{u(\log u)^2}{\log\log u}\qquad (u\to\infty).
\end{equation}
\end{corollary}

\begin{proof}
The example above gives $I(N)=N^2$. To get the lower estimate for
$\Pi(N)$, put $v=\lceil\log(2+N)\rceil$, $q=\lfloor N/v\rfloor$.
Take the same two sets with $q$ in place of $N$ and translate them
together by $v$ widely separated integers. In the two unions each
of the $q^2$ original differences occurs at least $v$ times. Since
$v\ge\log(2+q^2/N)$, we get $\Pi(N)\ge vq^2\ge cN^2/\log(2+N)$
for large $N$.

Now take any two sets $A,B$ of at most $N$ integers each.
Join $a\in A$ to $b\in B$ if $b-a\in\Gamma$, and call $b-a$ the
label of the edge. We shall bound the number $S$ of edges with
labels in a given finite set $\Delta\subset\Gamma$ of size $M$.

Suppose two different vertices $a,a'$ on the left have a common
neighbour $b$. Write
\[
 a'-a=(b-a)-(b-a').
\]
On the right we have two sums of two distinct powers of ten.
After cancellation the powers and their signs are uniquely determined
by $a'-a$. Indeed, in comparing two such expressions the largest
power on which they differ exceeds twice the sum of all the smaller
powers. If nothing cancels, $b-a$ is determined, and so is $b$.

What if one power cancels? Then $a'-a=10^i-10^j$ determines $i,j$,
and every common neighbour has the form $t+10^k$, where
$t=a+10^i=a'+10^j$. This leads us to consider, for each integer $t$,
\[
 U=\{10^i:i\ge1\},\qquad A_t=A\cap(t-U),\qquad B_t=B\cap(t+U).
\]
Write $a_t=|A_t|$, $b_t=|B_t|$. The two edges to any such common
neighbour belong to $A_t\times B_t$.

For each $t$ with $b_t>N^{3/4}$ remove all edges in $A_t\times B_t$.
A pair of different elements of $B$ lies in at most one $B_t$, by
uniqueness of the representation of their difference. Thus
$\sum_t\binom{b_t}{2}\le\binom N2$, and the number $r$ of the selected
values of $t$ is at most $C\sqrt N$. Any two of the sets $B_t$ have
at most one point in common, and the same holds for the $A_t$.
Summing only over the selected $t$, we get
\[
 \sum_t a_t\le N+\binom r2\le CN,\qquad \sum_t b_t\le CN .
\]
Indeed, each occurrence of a point after the first is accounted for
by a pair of sets containing it. Within $A_t\times B_t$ each label
occurs at most twice, once for each order of the two summands.
Hence the number of removed edges with labels in $\Delta$ is at most
\[
 \sum_t\min(a_tb_t,2M)\le\sqrt{2M}\sum_t\sqrt{a_tb_t}
 \le CN\sqrt M .
\]

In the remaining graph two different vertices on the left have at most
$N^{3/4}$ common neighbours, by the two cases considered above. Let $P$
be the number of remaining edges and $d_b$ the degree of $b$. Counting
pairs of neighbours of each $b$ gives
\[
 P^2\le N\sum_b d_b^2
 \le N\left(P+2\binom N2 N^{3/4}\right).
\]
Thus $P\le CN^{15/8}$ and $S\le C(N\sqrt M+N^{15/8})$.

Let now $\Delta$ satisfy the condition in \eqref{n:P} with $a=1$.
For $M\le N^{3/2}$ the last bound suffices. For $M>N^{3/2}$ we have
$S\ge M\log N/2$. Consequently
\[
 S\le CN\sqrt{2S/\log N}+CN^{15/8}
 \le \tfrac12 S+C'\frac{N^2}{\log N}
\]
for large $N$. This proves \eqref{dec:counts}. In particular
$\Pi(2N)\le C\Pi(N)$. Theorem~\ref{th:native} now gives
\eqref{dec:halo} and the halo conjecture for both bases.
\end{proof}

We have estimated the norm of the maximal operator on $L^p$ from above by integrating the weak type estimates. Let us show that for many of our bases this
gives the exact order of the norm when $p$ tends to one. By $\|M_{\mathcal B}\|_p$ we denote the norm on $L^p(\R^2)$. It is convenient to put $p=1+1/T$ and to let $T\to\infty$.

\begin{theorem}\label{th:norms}
Let $p=1+1/T$, where $T\ge2$.

\textup{(a)} Let $\mathcal B$ be one of the bases $\mathcal B_{n,\Gamma}$, $\mathcal P_{n,\Gamma}$. Then for integers $T$
\begin{equation}\label{p:two}
  c_n\,T^{n+1}Q(T)\le\|M_{\mathcal B}\|_p^p\le C_n\,T^nI(T) .
\end{equation}

\textup{(b)} For the basis $\mathcal P_\Omega$ with any infinite set of slopes $\Omega$
\[
  \|M_{\mathcal P_\Omega}\|_p^p\ge c\,T^2\log T ,
\]
and for the sets $\Omega$ of Corollary~\ref{cor:real} this order is exact. If the number of slopes is finite and $\Omega$ is not empty, the order is $T^2$.

\textup{(c)} Let $\mathcal B$ be one of the bases $\mathcal B_{1,\Gamma}$, $\mathcal P_{1,\Gamma}$, and $h=h_{\mathcal B}$. The conditions of Theorem~\ref{th:native} are satisfied if and
only if
\begin{equation}\label{p:regular}
  \|M_{\mathcal B}\|_p^p\ \text{ is of order }\ T\,h(e^T)\quad\text{as }T\to\infty .
\end{equation}

\textup{(d)} For the bases constructed in the proof of Theorem~\ref{th:thin}
the norm is of order $(p-1)^{-(n+s+1)}$ as $p\to1$.
\end{theorem}

In (a), (b) and (d), taking the $p$-th root of a quantity between two fixed
powers of $T$ does not change its order, since $(\log T)/T$ is bounded.
So for the basis of Str\"omberg the order of the norm is $(p-1)^{-3}$, and for the slopes which are
sums of at most $m$ different powers of $1/2$ it is $(p-1)^{-(m+2)}$. For the bases of Theorem~\ref{th:exponents} it is $(p-1)^{-(n+s+1)}$, and for the slopes $2^{-2^h}$
it is $(p-1)^{-2}\log\frac1{p-1}$.

\begin{proof}
For $q\ge p$ Jensen's inequality gives
$(M_{\mathcal B}f)^{q/p}\le M_{\mathcal B}(|f|^{q/p})$, and hence
$\|M_{\mathcal B}\|_q^q\le\|M_{\mathcal B}\|_p^p$. So the orders found for
integers $T$ hold for all $T$. For bounded $T$ the lower estimates follow
from $\|M_{\mathcal B}\|_p\ge1$.

The estimates from above are obtained as in Theorem~\ref{th:NSW}. If the operator is of weak type with the function $t\,h_1(t)$, then the computation which led to \eqref{layers}, with $w=e^v$, gives
\begin{equation}\label{p:up}
  \|M_{\mathcal B}\|_p^p\le C\int_0^\infty e^{-v/T}\,h_1(e^v)\dd v .
\end{equation}
In (a) we have $h_1(e^v)=C_nN^{n-1}I(N)$ with $N=\lceil1+v\rceil$, and since $I(kT)\le k^2I(T)$, the integral is at most $C_nT^nI(T)$. In (b) we use \eqref{i:lac}, and for finitely many slopes
the strong maximal theorem.

For the estimates from below the halo function alone may give a different
set $E$ at each level. In our constructions one set $E$ serves about $T$
levels. The parallelograms begin in the strip $0<x<1$ which contains $E$.
If we make them $2^i$ times longer, the average becomes $2^i$ times smaller,
but the parallelograms fill a strip which is $2^i$ times wider.

Suppose that for one set $E$ and all integers $0\le i\le cT$, with
$\lambda_i=2^{-i}\lambda_0$ and $\lambda_0\ge2^{-CT}$, we have
\begin{equation}\label{p:levels}
  |\{M_{\mathcal B}\ind_E>\lambda_i\}|\ge A\,\frac{|E|}{\lambda_i} .
\end{equation}
Multiply by $p\lambda^{p-1}$ and integrate over the disjoint intervals
$\lambda_i/2<\lambda\le\lambda_i$. Since $\lambda_i^{p-1}=\lambda_i^{1/T}\ge2^{-C-c}$,
\begin{equation}\label{p:many}
  \frac{\|M_{\mathcal B}\ind_E\|_p^p}{|E|}\ge(1-2^{-p})\,A\sum_i\lambda_i^{p-1}\ge c'TA .
\end{equation}

(a) For large $T$ take $N=T$ in Lemma~\ref{pr:lower} and choose a progression
containing $Q(T)$ elements of $\Gamma$. Let $q\le\ell\le\frac32q$ and
$0\le i\le\frac12q$. Keep the intervals $J'$ chosen there with $c=0$.
Replace $2^\ell$ by $2^{\ell+i}$ in the length of the parallelogram and
move the strip to $2^{\ell+i-1}<x<2^{\ell+i}$. The average is greater than
$2^{-i}p_0/2$. The height increases by $i$, and the vertex is still marked. Since $\ell+i\le2q$, the same $H$ suffices for all $i$.

For each $\ell$ the set of points satisfying $y-\theta x\in Z_{\theta,\ell}$
for some $\theta\in\Theta$ has period one in $x$, since
$2^{b_1}\theta$ is an integer for every $\theta\in\Theta$.
The widths of the strips are integers. Thus for fixed $i$ the area of
the union is exactly $2^i$ times the former area. We have \eqref{p:levels}
with $\lambda_0=p_0/2$ and $A\ge c_nq|\Theta|\ge c_n'T^nQ(T)$.
This proves \eqref{p:two}.

(b) Take in Theorem~\ref{th:gap} the largest $N=2^k\le T$.
Write $p_0$ for the density denoted there by $p$.
For $N\le\ell\le\frac32 N$, $0\le i\le\frac12 N$ use the same stopped
intervals as in that proof. Increase the length of the parallelograms and
the width of the strips as in (a). Again $\ell+i\le2N$. For two different slopes
$\theta$, $\theta'$ the difference $(\theta-\theta')x$ runs over at least
one period as before, so the relative loss from the intersections has
the same bound. We obtain \eqref{p:levels} with $\lambda_0=p_0$ and
$A\ge cNk\ge c'T\log T$. The changes of coordinates used there preserve
the norm. For finitely many slopes the lower estimate follows from
Theorem~\ref{th:strong}.

(c) We show first that for every $a>0$ and large $T$
\begin{equation}\label{p:low}
  \|M_{\mathcal B}\|_p^p\ge c_a\,T\,h(e^{aT}) .
\end{equation}
By \eqref{n:window}, $h(e^{aT})\le C\,\Pi(N)$ for some integer
$T\le N\le C_a T$. Use in Lemma~\ref{lm:often} the sets from the proof of
the first inequality in \eqref{n:window}. Replace $H$ there by
$H'=2^{\lceil T\rceil}H$ once for all. Thus $H'$ is an integer and the
same factor $H'$ enters both the area of $E$ and that of each strip.

For every integer $0\le i\le\lfloor T\rfloor$ take the parallelogram of
length $2^{t+i}$ and the strip with number $t+i$. Keep $W_m$ and
$Z_{m,\ell}$ unchanged. For fixed $i$ two pairs belong to the same strip
under the same condition as before. Both the lower bound for each area and
the upper bound for the intersections are multiplied by $2^i$, so the
relative loss is unchanged. The averages are divided by $2^i$.
This gives \eqref{p:levels} with $A\ge c\,\Pi(N)$. If the term $N$ in
$\Pi(N)$ is the larger one, we use a single difference with $N$ pairs.
In either case $\lambda_0\ge2^{-CN}\ge2^{-C_a'T}$. Now \eqref{p:many}
proves \eqref{p:low}.

Let \eqref{n:regular} be satisfied. Then the operator is of weak type with $\varphi_{\mathcal B}$, and in \eqref{p:up} $h_1=h$. For $v\le T$ the integrand is at most $h(e^T)$. For $2^jT\le v\le2^{j+1}T$ we have $h(e^v)\le C^{j+1}h(e^T)$,
while $e^{-v/T}\le e^{-2^j}$. So the integral is at most $C\,T\,h(e^T)$, and with \eqref{p:low} for $a=1$ this gives \eqref{p:regular}. Conversely, if \eqref{p:regular} is true, then by \eqref{p:low} with $a=2$
\[
  T\,h(e^{2T})\le C\,\|M_{\mathcal B}\|_p^p\le C'T\,h(e^T) ,
\]
and this is \eqref{n:regular}.

(d) Here the parallelograms cannot be made longer at will, because the vertex must remain marked. But the marked vertices are sufficient. Let $N$ be the largest power of two with $N\le T$, and take the block with this number, $N\le\ell\le\frac32N$ and
$0\le i\le\frac12N$. Stop at the value $2^\ell p_0$ as in Lemma~\ref{pr:lower}, but divide the stopped intervals of the grid $j$ into $2^c$ parts with
\[
  c=c(\theta,j,\ell+i) .
\]
This is allowed since \eqref{i:jump} holds for every $c\le d$.
Keep the parts on which the mean exceeds $2^{\ell-1}p_0$. Over each such
part the parallelogram of length $2^{\ell+i}$ has height
$b_j+(\ell+i)+c(\theta,j,\ell+i)$. Its vertex is marked since
$N\le\ell+i\le2N$. The average of $\ind_E$ is greater than $2^{-i}p_0/2$.
The union of the parts may depend on $i$, but $E$ is the same for all $i$.
The estimates of the measures and, for fixed $i$, of the intersections
are unchanged. Thus \eqref{p:levels} holds with
$A\ge c_nN|\Theta|\ge c'_{n,s}T^{n+s}$, and \eqref{p:many} gives the
lower estimate. The upper estimate follows from \eqref{p:up}, since the
basis is contained in $\mathcal B_{n,\Gamma}$.
\end{proof}

For example, for the two bases in Corollary~\ref{cor:decimal},
\eqref{p:regular} and \eqref{dec:halo} give
\begin{equation}\label{dec:norm}
 \|M_{\mathcal B}\|_p^p\asymp\frac{T^3}{\log T},\qquad
 p=1+1/T,\quad T\to\infty .
\end{equation}
The norm itself has the same order.

\subsection*{Acknowledgements}
The author is deeply grateful to Alexander Stokolos for many helpful
discussions on the differentiation of integrals and on harmonic analysis.
The author is also grateful to Paul Hagelstein for many helpful
discussions and for the invitation to give a talk at Baylor University.

The author used mathematical software to test conjectures, and various
language models to search the literature, to look for ideas of proofs, to
simplify the proofs and to improve the exposition. The author takes full
responsibility for the accuracy and completeness of the text.

\end{document}